%% file: main.tex
\documentclass[11pt,twoside]{article} 
\usepackage[
  a4paper,
  top=0.9in,
  bottom=0.9in,
  left=0.9in,
  right=0.9in
]{geometry}

\usepackage{amsmath,mleftright,mathtools}
\DeclareMathAlphabet\mathbfcal{OMS}{cmsy}{b}{n}

\usepackage{amsfonts,amssymb}
\usepackage{comment}
\usepackage[font=small]{caption}  
 \usepackage{hhline}
\usepackage{amsmath}
\allowdisplaybreaks

\usepackage{listings}
\usepackage{verbatim}
\usepackage{makecell}
\usepackage{tabu}
\usepackage{graphicx} 
\usepackage{enumitem} 
\usepackage{mathrsfs}
\usepackage{setspace} 
\usepackage{mathtools}
\usepackage{titletoc} 
\usepackage[dvipsnames]{xcolor}
\usepackage{threeparttable}
\usepackage{url}  
\usepackage{etoc}
 \usepackage{filecontents}

 \usepackage[
    linktoc=page,
    colorlinks=true,
    linkcolor=blue,
    citecolor=blue,
    urlcolor=ForestGreen
]{hyperref}

\usepackage{listings}
\input{preamble}

\usepackage[utf8]{inputenc}
\usepackage[T1]{fontenc}
\usepackage{lmodern} 
\usepackage[numbers,square,sort]{natbib}
\newif\ifshowyyedits
\showyyeditstrue

\newif\ifshowjcedits
\showjceditstrue

\usepackage{amsthm}
\usepackage{xcolor, tikz}

\theoremstyle{plain}
\newtheorem*{informaltheorem}{Theorem}
 
\usepackage{bm}

\newif\ifjrnotes
\jrnotestrue   

\ifjrnotes
  \newcommand{\jrnote}[2][red]{%
    {\sffamily\color{#1}(JR: #2)}%
  }
\else
  \newcommand{\jrnote}[2][red]{}
\fi

\newif\ifyynotes
\yynotestrue   

\ifyynotes 
  \newcommand{\yynote}[1]{%
    {\color{blue}(YY: #1)}%
  }
\else
  \newcommand{\yynote}[1]{}
\fi

\title{Sharp Partial Recovery Guarantees in High-Dimensional Gaussian Mixture Models with a Growing Number of Components\,\thanks{Part of the work was done when JC was a Novikov Postdoctoral Fellow in Mathematics at University of Maryland.}}      
\author{Junren Chen\,\thanks{Department of Statistics, Columbia University. (Email:  \texttt{jc6315@columbia.edu})} \and Yun Yang\,\thanks{Department of Mathematics, University of Maryland. (Email: \texttt{yy84@umd.edu})}} 
\date{\vspace{-2em}}

\begin{document}

\etocdepthtag.toc{main}

\maketitle
\begin{abstract}
We study partial recovery in isotropic Gaussian mixture models with unknown, possibly unequal cluster sizes and a number of components $K$ that may grow with the sample size $n$. For a semidefinite programming (SDP) relaxation of $k$-means, we establish an instance-dependent exponential upper bound on the misclassification
rate, whose exponent depends on the pairwise distances between cluster centers and the harmonic mean of the corresponding cluster sizes, accounting for uncertainty in estimating
the centers. We derive minimax lower bounds with matching exponents over classes of such models with approximately specified, possibly unequal cluster sizes and a lower bound on the minimum distance between cluster centers. To our knowledge, these are the first sharp minimax partial recovery guarantees for high-dimensional Gaussian mixtures that allow $K$ to grow with $n$ and account for individual cluster sizes. Our analysis further yields an exact recovery guarantee that refines prior results and allows $K\le c\log n$ for a sufficiently small constant $c$, approaching the computational limit suggested by recent low-degree lower bounds in certain regimes. A main technical contribution is a primal-dual analysis for SDP-based estimators that extends the classical analysis for exact recovery to partial recovery.  Specifically, by modifying the dual certificate for exact recovery, we express the
primal-dual gap at the true clustering matrix in terms of individual
classification margins, enabling us to establish sharp bounds on the
misclassification error. Numerical experiments illustrate our theoretical results and show that the SDP estimator outperforms spectral clustering and two iterative refinements in the high-dimensional settings considered. 
\end{abstract}

\section{Introduction}
\label{sec:introduction}
Gaussian mixture models (GMMs) are one of the most basic models in statistics, machine learning and data science. Let $G_1,\ldots,G_K$ be a fixed, unknown partition of $[n]$, where $K\ge2$ and
$n_k:=|G_k|\ge1$, and let $z_i^\star:=k$ for $i\in G_k$.
For some fixed unknown centers $\bmu_1,\ldots,\bmu_K\in\R^p$, $p\ge1$, we observe
independent vectors
\begin{equation}
 \bX_i=\bmu_{z_i^\star}+\bvarepsilon_i,\qquad
 \bvarepsilon_i\stackrel{\mathrm{iid}}\sim N(\bzero,\sigma^2\bI_p),
 \qquad i\in[n]:=\{1,2,\ldots,n\},\quad \sigma>0.
 \label{eq:model}
\end{equation}
Note that the block sizes are unknown and may be unequal. Throughout the paper, we use bold letters to denote vectors and matrices, and use regular letters for scalars.

We study the problem of \emph{clustering} in Gaussian mixture models, where the goal
is to recover the underlying labels of the samples. Specifically, for an estimated labeling $\widehat{\bz}\in[K]^n$ and a true labeling
$\bz\in[K]^n$, we use the normalized \emph{permutation-invariant}  Hamming loss
\begin{equation}
 \err(\widehat{\bz},\bz)
 :=\frac1n\min_{\pi\in\mathfrak S_K}
       \sum_{i=1}^n 1\{\pi(\widehat z_i)\ne z_i\},
 \label{eq:loss}
\end{equation}
where $\mathfrak S_K$ is the set of permutations of $[K]$. In general, 
an upper bound on $\err(\widehat{\bz},\bz)$ is referred to as a partial recovery guarantee, which allows a small fraction of the observations to be misclassified. In contrast, an exact recovery guarantee ensures that
 $\err(\widehat{\bz},\bz^\star)=0$, meaning that samples from the same clusters are grouped together exactly. Recovery guarantees
for clustering algorithms and their statistical sharpness have received
substantial attention
\citep{fei2018hidden,giraud2019partial,chen2021cutoff,ndaoud2022sharp}.

The main aim of this paper is to analyze the  semidefinite relaxation of \citet{peng2007approximating}, in the formulation studied by \citet{chen2021cutoff}, and establish sharp partial recovery guarantees and derive minimax lower bounds with matching constant in the exponent. We first summarize our main results and technical contributions, and then discuss related work.

\subsection{Main Contributions}

We first state informal versions of our main results. For clarity, the following informal statements assume a fixed
number of components and comparable cluster sizes.
The formal results allow $K$ to grow with the sample size,
and the upper bound also accommodates more general size
imbalance. 

\begin{informaltheorem}[Informal version of Theorem~\ref{thm:upper} under fixed $K$]
Let $\widehat{\bz}_{\mathrm{SDP}}$ be obtained from any 
optimizer of \eqref{up-eq:sdp} with feasible set \eqref{up-eq:feasible-set} followed by some rounding procedure obeying
\eqref{up-eq:rounding}, and define
\begin{equation}
 \rho_*:=\min_{k<\ell}
 \frac{\Delta_{k\ell}^2}
 {2\sigma\sqrt{\Delta_{k\ell}^2+
        \sigma^2p\bigl(\frac{1}{n_k}+\frac{1}{n_\ell}\bigr)}},
 \qquad \Delta_{k\ell}:=\norm{\bmu_k-\bmu_\ell}.
 \label{eq:intro-pair-signal}
\end{equation}
Write $\Delta_{\max}:=\max_{k<\ell}\Delta_{k\ell}$ and $\Delta_{\min}:=\min_{k<\ell}\norm{\bmu_k-\bmu_\ell}$. Assume $\max_k n_k\le R\min_k n_k$ for a fixed constant $R\ge1$.
If $\Delta_{\max}\lesssim\Delta_{\min}$ and $\rho_*\to\infty$, then
\[
 \E\err(\widehat{\bz}_{\mathrm{SDP}},\bz^\star)
 \le\exp\left(-\frac{1-o(1)}2\rho_*^2\right).
\]
\end{informaltheorem}

The difficulty of clustering is characterized by  the \emph{effective signal} $\rho_*$. Note that $\rho_*$ is defined as the minimum of the pairwise effective signals
\begin{align}
 \rho_{k\ell}&:= \frac{\frac{\Delta_{k\ell}^2}{\sigma^2}}{2\sqrt{\frac{\Delta_{k\ell}^2}{\sigma^2}+p\big(\frac{1}{n_k}+\frac{1}{n_\ell}\big)}},
 \label{rhokell}
\end{align}
each of which depends not only on the pairwise signal-to-noise ratio $\frac{\Delta_{k\ell}^2}{\sigma^2}$ but also on the term $p(\frac{1}{n_k}+\frac{1}{n_\ell})$. As in \cite{ndaoud2022sharp,chen2021cutoff}, this term accounts for the difficulty of estimating the centers in high dimensions, especially when $p(\frac{1}{n_k}+\frac{1}{n_\ell})\gg \frac{\Delta^2_{k\ell}}{\sigma^2}$.

We also establish minimax lower bounds that match the upper bound in an \emph{instance-dependent} manner, where an instance means approximately specified cluster sizes and a lower bound on $\Delta_{\min}$. 

\begin{informaltheorem}[Informal version of
                      Theorem~\ref{thm:lower} under fixed $K$]Let $\nu_1\le\cdots\le\nu_K$ be comparable positive integers
satisfying $\sum_{k=1}^K\nu_k=n$. Consider the nonempty
parameter class $\Theta_{\mathrm{sep}}$ in
\eqref{low-eq:separation-class}, consisting of Gaussian mixture
models with cluster sizes approximately specified by
$(\nu_1,\ldots,\nu_K)$ and pairwise center separations bounded
below by $\Delta>0$ and above by   $O(\Delta)$.
Define
\[
 \rho^2:=\frac{\Delta^4}
 {4\sigma^2\Bigl(\Delta^2+\sigma^2p
 \bigl(\frac{1}{\nu_1}+\frac{1}{\nu_2}\bigr)\Bigr)}.
\]
If $\rho^2\to\infty$ and $\rho^2=o(n)$, then, under suitable
conditions on the allowed deviations in cluster sizes and
the range of pairwise separations,
\[
 \inf_{\widehat{\bz}}\sup_{(\bmu,\bz)\in\Theta_{\mathrm{sep}}}
 \E_{\bmu,\bz}\err(\widehat{\bz},\bz)
 \ge\exp\left(-\frac{1+o(1)}2\rho^2\right), 
\]
where $\E_{\bmu,\bz}$ denotes expectation over the observations
under centers $\bmu$ and labels $\bz$.
\end{informaltheorem}

Together, the formal versions of these results establish sharp instance-dependent minimax guarantees for high-dimensional isotropic Gaussian mixtures with a growing number of components; see Remark~\ref{rem:sharp-minimax} for a comparison with prior results.
For comparable cluster sizes and $\rho_*^2\asymp\log n$,
Theorem~\ref{thm:upper} gives the sharp partial recovery guarantee
for $K=o(\log n)$.
Our separate exact recovery result,
Theorem~\ref{thm:exact}, allows for $K\le c\log n$ when
$\rho_*^2\ge(2+\beta)\log n$, where $\beta>0$ is fixed
and $c>0$ is sufficiently small.
When $p=n$ and $\rho_*^2\asymp\log n$, the range allowed
by our exact recovery theorem matches, up to constants,
the computational limit suggested by the low-degree lower
bounds of \citet{even2025computational}  (see also \citep{even2024computation});
see Remark~\ref{rem:Kgrow}.

\medskip
\noindent {\bf Technical contributions.}
 A main technical contribution of this paper is to extend the primal-dual analysis for exact recovery to partial recovery by using the primal-dual gap to bound the misclassification error.
Primal-dual methods have been widely used to establish exact recovery, including the primal-dual witness construction for variable selection in sparse linear regression \citep{wainwright2009sharp} and the dual certificate constructions for SDP relaxations in community detection and synchronization \citep{hajek2016exact,hajek2016extensions,bandeira2018random,chen2021cutoff}.
To explain our idea, let $P(\bZ)$ and $D(\bu)$ denote the primal (maximization) and dual (minimization) objectives, respectively, with $\Zstar$ denoting the true clustering matrix in \eqref{up-eq:true-matrix} and $\Zhat$ an optimizer of \eqref{up-eq:sdp}.
For any dual-feasible $\bu$, weak duality and primal optimality imply
\[
 0\le D(\bu)-P(\Zhat)\le D(\bu)-P(\Zstar).
\]
Classical primal-dual analyses for exact recovery construct a dual certificate $\bu$ satisfying complementary slackness at $\Zstar$, so that $D(\bu)-P(\Zstar)=0$.
Together with additional conditions ensuring uniqueness, this establishes exact recovery.
In the partial recovery regime, however, $\Zhat$ generally differs from $\Zstar$, and neither the primal nor the dual optimizer is available in an explicit form.
Our idea is to construct dual-feasible variables $\bu$ such that the gap $D(\bu)-P(\Zstar)$, although potentially positive, can be used to control the statistical estimation error.
In this sense, the classical primal-dual analysis for exact recovery corresponds to the special case of a zero gap, while the sharpness of the partial recovery bound depends on the construction of the dual certificate.

Our construction starts from the exact recovery certificate of \citet{chen2021cutoff}, which may no longer be dual feasible in the partial recovery regime because some of the required row sums of the dual multiplier matrix can be negative.
We modify the dual variables to restore feasibility while retaining complementary slackness at $\Zstar$ for the positive semidefiniteness constraint.
This differs from the primal-dual analysis of \citet{fei2020achieving} for synchronization and stochastic block models, which uses dual variables of the same form as those in exact recovery analyses, without requiring dual feasibility, to refine the basic inequality derived from primal optimality.
A key feature of our construction is that the primal-dual gap at $\Zstar$ takes the form
\begin{align}
 D(\bu)-P(\Zstar)
 &=2\sum_{k=1}^K\sum_{i\in G_k}\max_{\ell\ne k}(-f_{k\ell,i})_+,\quad \text{where}
 \label{eq:intro-gap}\\
 f_{k\ell,i}
 &=\frac12\big(\norm{\bX_i-\overline{\bX}_\ell}^2
             -\norm{\bX_i-\overline{\bX}_k}^2\big)
 -\frac{\lambda}{2}\left(\frac1{n_k}+\frac1{n_\ell}\right),
 \label{eq:intro-margin}
\end{align}
$\overline{\bX}_k:=n_k^{-1}\sum_{i\in G_k}\bX_i$ is the empirical mean of the $k$th true cluster, $\lambda$ is a dual variable, and $(a)_+:=\max\{a,0\}$.
The first term in $f_{k\ell,i}$ is half the difference in squared distances from observation $i\in G_k$ to the empirical centers of clusters $\ell$ and $k$. The second term, with $\lambda$ chosen close to $p\sigma^2$, adjusts for the bias due to estimating these centers.
We refer to $f_{k\ell,i}$ as the classification margin of observation $i$ against cluster $\ell$.
If the empirical centers were replaced by the true centers and the adjustment removed, a negative margin would indicate that observation $i$ is closer to the center of cluster $\ell$ than to its own center.
Our construction thus relates the error of the SDP optimizer to individual classification margins: we bound the misclassification error in terms of the number of observations with small margins and the primal-dual gap in \eqref{eq:intro-gap}.
The conditional Gaussian distribution of $f_{k\ell,i}$ then allows us to account for uncertainty in estimating the cluster centers and recover the sharp leading constant in the error exponent.
Once dual feasibility has been established, bounding the expected misclassification error requires only the analysis of individual margins rather than their joint behavior across observations.
We explain the construction, its statistical interpretation, and the resulting error bound in Sections~\ref{up-sec:certificate}, \ref{up-sec:deterministic} and~\ref{up-sec:margins}.
The same idea of modifying an exact recovery certificate to obtain a statistically meaningful primal-dual gap may be useful in other statistical problems involving convex relaxations.

Our lower bound builds on the testing arguments of \citet{chen2021cutoff,ndaoud2022sharp}. To capture the dependence on unequal cluster sizes, we construct a prior with label probabilities matching the prescribed cluster proportions and appropriately center the two competing components (Sections~\ref{low-sec:reduction} and~\ref{low-sec:centers}). A technical difficulty is that uncertainty in the centers leads to different posterior predictive variances under the two labels. We derive a sharp testing lower bound that controls the effect of this variance difference in high dimensions, yielding the same harmonic cluster size dependence as in the upper bound; see Section~\ref{low-sec:oracle}.

\medskip
\noindent {\bf Numerical results.}
Our numerical experiments illustrate the sharp dependence of the misclassification rate on the dimension, cluster sizes and distances between cluster centers. The SDP estimator achieves lower misclassification rates than spectral clustering and two iterative refinements in the high-dimensional settings considered, with particularly large improvements when the number of components is large. One possible explanation is that the SDP tightens the spectral relaxation of $K$-means by imposing additional constraints that exploit the structure of the true clustering matrix; see Section~\ref{sec:main-results} for this connection and Section~\ref{sec:spectral-comparison} for the numerical comparison.

\subsection{Related Work}
\label{sec:related-work}
We now compare our results with the most closely related work. The analyses of semidefinite relaxations of \citep{fei2018hidden,giraud2019partial} established partial recovery
bounds of the form $\exp(-c\tilde{\rho}^2)$ for some effective signal $\tilde{\rho}$ that is comparable to our $\rho_*$ in some regime. However, these results are not sharp due to the unspecified leading constant $c$. More recently, \citet{zhou2026semidefinite} established exponential misclassification bounds for SDP relaxations of MAXCUT in two-component sub-Gaussian mixtures with possibly unequal cluster sizes and different covariance matrices, without identifying the sharp constant in the exponent. While we focus on isotropic Gaussian mixtures, we note in passing some studies for mixtures   with a common \emph{unknown} covariance matrix. \citet{bing2026convergence} established exponential misclassification bounds for the EM algorithm under suitable initialization and sample size conditions, including $n\pi_{\min}\gtrsim p\log n$, where $\pi_{\min}$ is the smallest mixing proportion. Their clustering bound does not identify the sharp constant in the exponent. See also \citet{davis2025clustering} for recovery guarantees under a common unknown covariance matrix.

For \emph{symmetric} two-component Gaussian mixtures with centers $\btheta$ and $-\btheta$ and full separation at least $\Delta$, \citet{ndaoud2022sharp} 
established the minimax optimal misclassification risk with sharp
constant. Writing $\bX_i=\eta_i\btheta+\bvarepsilon_i$ with
$\bmeta\in\{-1,1\}^n$, $\btheta\in\R^p$ and allowing for the trivial ambiguity of a global sign change, the result takes the form
\begin{align}
 \inf_{\widehat{\bmeta}}
 \sup_{\substack{
  2\norm{\btheta}\ge\Delta\\
    \bmeta\in\{-1,1\}^n
 }}
 \mathbb E_{\btheta,\bmeta}\err(\widehat{\bmeta},\bmeta)
 =
 \exp\left(-\frac{1\pm o(1)}2r_n^2\right),~~~~r_n^2:=
 \frac{\Delta^4}
 {4\sigma^2\bigl(\Delta^2+\frac{4\sigma^2p}{n}\bigr)}.\label{eq:intro-ndaoud-signal}
\end{align} 
as $n\to\infty$ and
$r_n\to\infty$.
The upper bound was achieved by spectral initialization followed by a
variant of Lloyd's iterations. \citet{abbe2022lp} showed that the spectral estimator alone
(based on the hollowed Gram matrix), which serves as the
initialization in \cite{ndaoud2022sharp}, already attains the
sharp exponent in the partial recovery regime.
Note that setting $K=2$, $n_1=n_2=n/2$ and
$\Delta_{12}=\Delta$ in our $\rho_*^2$ exactly recovers $r_n^2$.
Our results extend these sharp recovery guarantees to $K>2$ and,
even for $K=2$, do not require the two cluster centers to be symmetric
about the origin. Note that our matching upper and lower bounds characterize the
sharp dependence of the minimax error exponent on the cluster sizes
without this symmetry assumption. Therefore, a comparison between our results and
those of \cite{ndaoud2022sharp,abbe2022lp} (see, e.g., Equation (\ref{eq:intro-ndaoud-signal})) shows that 
the symmetry assumption  provides
additional information about the cluster centers that can substantially
reduce the difficulty of clustering in high-dimensional unbalanced two-component Gaussian mixtures; see Remark~\ref{rem:harmonic1}. 


Sharp partial recovery guarantees for $K>2$ have also been
established for spectral clustering
\cite{loffler2021optimality,zhang2024leave} and Lloyd's algorithm \cite{lu2016statistical,gao2022iterative}, but only in relatively low dimensions (or equivalently, under some strong separation
requirements). For instance, the misclassification error rate of \cite{zhang2024leave} reads $\exp\Big({-\frac{(1-o(1))\Delta_{\min}^2}{8\sigma^2}}\Big)$, which can be reproduced by our $\exp\Big({-\frac{1-o(1)}{2}\rho_*^2}\Big)$ under the dimension constraint $p\ll \frac{\Delta_{\min}^2\min_kn_k}{\sigma^2}$.\,\footnote{Note that this is a sufficient condition for $p(\frac{1}{n_k}+\frac{1}{n_\ell})\ll \frac{\Delta_{k\ell}^2}{\sigma^2}$, $\forall k<\ell$.} 
In fact, under fixed $K$, the upper bound of \cite{zhang2024leave} is established under the following strictly more restricted condition:
\[1+\frac{p}{n}\ll \frac{\Delta_{\min}\sqrt{n_{\min}}}{\sigma\sqrt{n}}.\]
Compared to these results, our results also allow for faster growth of $K$ (see Remark~\ref{rem:Kgrow}).

The closest previous work is the sharp exact recovery
analysis of \citet{chen2021cutoff} for the same semidefinite programming (SDP) relaxation \eqref{up-eq:sdp}.
For equal cluster sizes and any fixed $\alpha>0$, they showed that
the SDP achieves exact recovery with probability tending to one
if $K\le c_\alpha\frac{\log n}{\log\log n}$ for a sufficiently small
$c_\alpha>0$ and
\[
 \Delta_{\min}^2>(1+\alpha)\,4\sigma^2
 \left(1+\sqrt{1+\frac{Kp}{n\log n}}\right)\log n.
\]
Our partial recovery bound quantifies the fraction of errors below this threshold and therefore provides a more fine-grained recovery guarantee.\,\footnote{An expected partial recovery bound implies exact recovery with probability tending to one when $n\E\err(\widehat{\bz},\bz)\to0$, by Markov's inequality and the discreteness of the loss.} We can drop the comparable separation condition $\Delta_{\max}\lesssim \Delta_{\min}$ for exact recovery guarantee, and for this reason we establish this result separately, providing an  improvement on \cite{chen2021cutoff}. 


More recently, 
\citet{huang2025minimax} studied anisotropic mixtures with cluster-dependent
covariances (see also \cite{chen2024achieving} for partial recovery and \cite{zhuang2023likelihood} for exact recovery using a likelihood-adjusted SDP). The analysis of \citet{huang2025minimax} accounts for both projected noise and the uncertainty arising from estimating the cluster centers. Their recovery guarantees assume $K=O(1)$ and linearly independent cluster centers (see Assumption~3.1 therein), and their minimax lower bound for the uncertainty in estimating the centers under a common covariance matrix is established for nearly balanced two-component mixtures (see Theorem~4.1 therein). Our results instead characterize the sharp dependence on individual cluster sizes for isotropic mixtures, allow $K$ to grow with $n$, and do not require linear independence of the centers.

 We also compare the SDP with several existing methods numerically.  Specifically, our experiments in
Section~\ref{sec:spectral-comparison} show that, for the high-dimensional
multi-component GMMs considered there, the SDP  achieves lower mean 
misclassification rates than spectral clustering based on the hollowed
Gram matrix \cite{abbe2022lp}, spectral clustering followed by Lloyd's
algorithm \cite{ndaoud2022sharp,gao2022iterative,lu2016statistical}, and
the recent estimator of \citet{huang2025minimax}.

The remainder of this paper is structured as follows.
Section~\ref{sec:main-results} states our main results and puts them in perspective. Section~\ref{sec:experiment} presents numerical results illustrating the theory and comparing the SDP with other estimators.
Section~\ref{sec:upper-proof} establishes the upper bound using the proposed primal-dual analysis, and Section~\ref{sec:lower-proof} establishes the matching lower bound through a reduction to Gaussian hypothesis testing.
Section~\ref{sec:conclusion} concludes with a discussion of open problems. The supplementary material provides additional technical lemmas and proofs, including the proof of the exact recovery result.

\section{Main Results}\label{sec:main-results} 
Recall that we study the Gaussian mixture models \eqref{eq:model}, the misclassification rate \eqref{eq:loss} and  use 
  the conventions \(
 \Delta_{k\ell}=\norm{\bmu_k-\bmu_\ell},~
 \Delta_{\min}=\min_{k<\ell}\Delta_{k\ell}>0,~
 \Delta_{\max}=\max_{k<\ell}\Delta_{k\ell}.\)
Throughout the paper, limits are along sequences with $n\to\infty$, while constants
explicitly declared fixed do not vary along the sequence. 

In our results, the sharp dependence on the cluster sizes is captured by
the harmonic mean $m_{k\ell}:=\frac{2n_kn_\ell}{n_k+n_\ell}$ of the sizes
$n_k$ and $n_\ell$ of each pair of clusters. For brevity, we refer to
these means as \emph{harmonic cluster sizes} throughout the rest of the paper.
We further introduce the conventions 
\begin{equation} 
 m_{\min}:=\min_{k<\ell}m_{k\ell},\qquad n_{\min}:=\min_k n_k,\qquad \Lambda:=\frac{n}{m_{\min}}.
 \label{up-eq:sizes}
\end{equation} 
It is easy to see that $n_{\min}\le m_{\min}\le2n_{\min}$ and $K\le \frac{n}{n_{\min}}\le2\Lambda$ hold. 
The   effective  signal is defined   in (\ref{eq:intro-pair-signal}), which can also be written using the harmonic size as 
\begin{align}\label{rhostartharmonic}
    \rho_*= \min_{k<\ell}\, \left\{\rho_{k\ell}:=\frac{\frac{\Delta_{k\ell}^2}{\sigma^2}}{2\sqrt{\frac{\Delta_{k\ell}^2}{\sigma^2}+\frac{2p}{m_{k\ell}}}}\right\}  
\end{align}


We now introduce the recovery program. 
Let $\bX:=(\bX_1,\ldots,\bX_n)\in\R^{p\times n}$ and $\bA:=\bX^\top \bX$.
We represent the true partition $\{G_k\}_{k=1}^K$ by its
normalized membership matrix
\begin{equation}
 \Zstar:=\sum_{k=1}^K\frac1{n_k}\bone_{G_k}\bone_{G_k}^\top,
 \label{up-eq:true-matrix}
\end{equation}
where $\bone_{G_k}\in\R^n$ is the indicator vector of $G_k$.
Thus, $Z^\star_{ij}=\frac{1}{n_k}$ if $i,j\in G_k$ for some $k$,
and $Z^\star_{ij}=0$ otherwise. 
It is a rank-$K$ orthogonal projection. We use the Peng-Wei relaxation  
\cite{peng2007approximating} in the specific formulation analyzed in
\cite{chen2021cutoff}:
\begin{align}
 \Zhat&\in\argmax_{\bZ\in\mathcal C_K}\langle \bA,\bZ\rangle, \qquad\mbox{where}
 \label{up-eq:sdp}\\
 \mathcal C_K
 &:=\{\bZ\in\R^{n\times n}:\bZ=\bZ^\top,\ \bZ\succeq\bzero,\ \bZ\ge\bzero,
                  \ \bZ\bone_n=\bone_n,\ \tr \bZ=K\},
 \label{up-eq:feasible-set}
\end{align}
Here $\bZ\ge\bzero$ is entrywise, and $\bone_n$ is the all-ones vector.
The feasible set is nonempty since $\Zstar\in\mathcal C_K$, and is compact
since all its entries lie in $[0,1]$.  

The SDP can also be viewed as a tighter relaxation of $K$-means than the spectral relaxation. Since any $\bZ\in\mathcal C_K$ is symmetric, positive semidefinite, nonnegative and has unit row sums, its eigenvalues lie in $[0,1]$. Thus, $\mathcal C_K$ is a subset of the feasible set of the spectral relaxation
\[
 \max_{\bzero\preceq\bZ\preceq\bI_n,\ \tr\bZ=K}\langle\bA,\bZ\rangle,
\]
which admits the solution $\bU_K\bU_K^\top$, where the columns of $\bU_K$ are orthonormal eigenvectors corresponding to the $K$ largest eigenvalues of $\bA$. Relative to this relaxation, the SDP imposes the additional constraints $\bZ\ge\bzero$ and $\bZ\bone_n=\bone_n$, both of which are satisfied by the true clustering matrix and help restrict the effect of noise in the Gram matrix. In particular, Remark~\ref{rem:diagonal-noise} illustrates how these additional constraints limit the effect of diagonal perturbations of noise in the diagonal entries of the Gram matrix $\bA$.

In the exact recovery regime, the SDP output $\Zhat$ equals $\Zstar$
with high probability and thus reveals the true partition, a phenomenon
sometimes called \emph{hidden integrality} \citep{fei2018hidden,chen2021cutoff}.
In the partial recovery regime, however, $\Zhat$ need not correspond
to any label vector. To obtain cluster labels from the SDP matrix
$\Zhat$, our idea is to further apply
an approximate $K$-means algorithm to its rows. Specifically,
for a fixed $\Ckm\ge1$, the output labels $\widehat z_i\in[K]$
and centers $\widehat{\bc}_1,\ldots,\widehat{\bc}_K\in\R^n$ satisfy
\begin{equation}
 \sum_{i=1}^n\norm{\Zhat_{i\cdot}-\widehat{\bc}_{\widehat z_i}}^2
 \le\Ckm
 \inf_{\substack{a_i\in[K]\ (i\in[n])\\ \bc_1,\ldots,\bc_K\in\R^n}}
       \sum_{i=1}^n\norm{\Zhat_{i\cdot}-\bc_{a_i}}^2.
 \label{up-eq:rounding}
\end{equation}
Such rounding is achievable in polynomial time, for example with
$\Ckm=14$, using the approximation algorithm of
\citet{ahmadian2020better}.

\subsection{Partial Recovery Guarantee}
 We first state the partial recovery guarantee. 
 
\begin{theorem}[Partial recovery] 
\label{thm:upper}
Fix $L\ge1$ and $\Ckm\ge1$, and define $\rho_*$ as in (\ref{rhostartharmonic}). If
\begin{equation}
 \Delta_{\max}\le L\Delta_{\min},\qquad
 \frac{\Lambda}{\rho_*^2}\to0,\qquad
 \frac{K}{m_{\min}}\to0,
 \label{up-eq:main-assumptions}
\end{equation}
then every estimator obtained by \eqref{up-eq:sdp}  and the rounding procedure in \eqref{up-eq:rounding}
yields a label vector $\widehat{\bz}=(\widehat z_1,\ldots,\widehat z_n)^\top$ satisfying
\begin{equation}
 \E\err(\widehat{\bz},\bz^\star)
 \le\exp\left(-\frac{1-o(1)}2\rho_*^2\right).
 \label{up-eq:main-result}
\end{equation}
\end{theorem}
\begin{proof}
    The proof is deferred to Section~\ref{sec:upper-proof}. 
\end{proof}

Two remarks are in order.
\begin{remark}[On the harmonic cluster sizes]
\label{rem:harmonic}
\setlength{\abovedisplayskip}{5pt plus 2pt minus 3pt}
\setlength{\belowdisplayskip}{5pt plus 2pt minus 3pt}
Note that the impact of block sizes is characterized by $m_{k\ell}$ in our effective signal (\ref{rhostartharmonic}). This is   more precise than most previous results which may replace $m_{k\ell}$ by a different and possibly coarser quantity, such as $m_{\min}=\min_{k<\ell}m_{k\ell}$ in \cite{chen2021cutoff} or $\frac{n}{2}$ in \cite{ndaoud2022sharp,abbe2022lp} for $K=2$,  or even completely drop the high-dimensional term $\frac{2p}{m_{k\ell}}$  \cite{loffler2021optimality,zhang2024leave,lu2016statistical,gao2022iterative}.  This more precise characterization allows us to quantify the effect
of the symmetry assumption in two-component mixtures
(Remark~\ref{rem:harmonic1}) and obtain a potentially weaker separation
condition for exact recovery (Remark~\ref{rem:exact}). 
\end{remark} 
 
\begin{remark}[The growth of $K$ approaches the computationally hard regime]\label{rem:Kgrow}
For comparable cluster sizes, $\Lambda=\frac{n}{m_{\min}}\asymp K$, so the
sufficient growth conditions \eqref{up-eq:main-assumptions} reduce to
$K=o(\min\{\rho_*^2,\sqrt n\})$. At the signal scale
$\rho_*^2\asymp\log n$, the sharp partial recovery bound
\eqref{up-eq:main-result} allows $K=o(\log n)$.
For the exact recovery guarantee in Theorem~\ref{thm:exact} under
$\rho_*^2\ge(2+\beta)\log n$, we allow $K\le c_\beta\log n$
under comparable cluster sizes.
Intriguingly, we note that the growth of $K$ in our theorems approaches the computationally hard regime. In fact, when $p=n$, the low-degree lower bound in
\citet[Theorem~3.1]{even2025computational} suggests that
clustering can become computationally hard
when $K\gtrsim\log n$.
\end{remark}

We next specialize our partial recovery guarantee to the case of equal cluster sizes.

\begin{corollary} \label{up-cor:equal}
Fix $L\ge1$ and $\Ckm\ge1$, and suppose $n_k=\frac{n}{K}$ for all $k$. 
If $\Delta_{\max}\le L\Delta_{\min}$ and 
\begin{align}
    K = o\bigg(\min\bigg\{\frac{\Delta^2_{\min}}{\sigma^2},\sqrt{n},\frac{\Delta^2_{\min}}{\sigma^2}\sqrt{\frac{n}{p}}\bigg\}\bigg),\label{Kcondition1}
\end{align} 
then every estimator obtained by \eqref{up-eq:sdp} and the rounding procedure in \eqref{up-eq:rounding}
yields a label vector $\widehat{\bz}=(\widehat z_1,\ldots,\widehat z_n)^\top$ satisfying
\[
 \E\err(\widehat{\bz},\bz^\star)
 \le\exp\left(-
 \frac{(1-o(1))\Delta_{\min}^4}
 {8\sigma^2\bigl(\Delta_{\min}^2+\frac{2K\sigma^2p}{n}\bigr)}\right).
\]
\end{corollary}
\begin{proof}
In this case, we have 
\[
\rho_*^2
=
\frac{\Delta_{\min}^4}
{4\sigma^2\bigl(\Delta_{\min}^2+\frac{2K\sigma^2p}{n}\bigr)}\asymp \min\bigg\{\frac{\Delta_{\min}^2}{\sigma^2},\frac{\Delta_{\min}^4n}{\sigma^4Kp}\bigg\}.\]
Notice that $\Lambda = K$ and $m_{\min} = \frac{n}{K}$, and therefore the two conditions $\frac{\Lambda}{\rho_*^2}\to0$ and $\frac{K}{m_{\min}}\to0$ in (\ref{up-eq:main-assumptions}) reduce to (\ref{Kcondition1}). 
\end{proof}

\begin{remark}[Sensitivity to diagonal noise]
\label{rem:diagonal-noise} 
The trace constraint in both the SDP and spectral relaxations makes their optimizers invariant to adding a scalar multiple of $\bI_n$ to $\bA$, and hence to subtracting the mean noise contribution $p\sigma^2\bI_n$ from the Gram matrix. Hollowing the Gram matrix, as in \citet{abbe2022lp}, further removes its diagonal fluctuations. Although the SDP is not invariant to arbitrary diagonal perturbations, its additional constraints limit their effect. Specifically, for every $\bZ\in\mathcal C_K$,
\[
 \sum_{i=1}^n|Z_{ii}-Z^\star_{ii}|
 \le 4\sum_{k=1}^K\frac{1}{n_k}
 \sum_{i\in G_k}\sum_{j\notin G_k}Z_{ij}.
\]
To see this, for $i\in G_k$ write $q_i=\sum_{j\notin G_k}Z_{ij}$. By positive semidefiniteness, nonnegativity and the unit row sums, $(1-q_i)^2\le Z_{ii}\bone_{G_k}^\top\bZ\bone_{G_k}\le n_kZ_{ii}$. Thus $(Z^\star_{ii}-Z_{ii})_+\le 2q_i/n_k$, and the bound follows from $\tr\bZ=\tr\Zstar$. Consequently, the contribution of a diagonal perturbation to the objective difference between $\bZ$ and $\Zstar$ is bounded by its largest absolute diagonal entry times the right-hand side above. This relates the effect of diagonal noise to the same off-diagonal block sums that govern the misclassification error in our analysis. 
\end{remark}

\subsection{Minimax Lower Bound}
\label{low-sec:profiles} 
We establish a minimax lower bound over a class of Gaussian mixture models with \emph{approximately specified} cluster sizes and pairwise separations bounded below by $\Delta>0$. 
Specifically, we fix $R_\nu\ge1$ and a vector $\bnu:=(\nu_1,\ldots,\nu_K)$ of positive integers such that
\begin{equation}
 \sum_{k=1}^K\nu_k=n,\qquad
 \nu_{\min}:=\min_k\nu_k,\qquad \max_k\nu_k\le R_\nu \nu_{\min}.
 \label{low-eq:profile}
\end{equation}
Without loss of generality, we assume $\nu_1\le\nu_2\le\nu_k$ for $k\ge 3$.
Under fixed $L$, for some parameter $0<h\le \frac{\nu_{\min}}{2}$ to be chosen, we consider the parameter class  
\begin{equation}
 \Theta_{\mathrm{sep}}:=
 \big\{(\bmu,\bz):\ |n_k(\bz)-\nu_k|\le h\ (k\in[K]),\quad
                 \Delta\le\Delta_{k\ell}\le L\Delta\ (k<\ell)\big\}.
 \label{low-eq:separation-class}
\end{equation} 
 The minimax risk over the parameter class $\Theta$ is defined as 
\[
 \mathcal R^*(\Theta):=\inf_{\widehat{\bz}}
       \sup_{(\bmu,\bz)\in\Theta}\E_{\bmu,\bz}\err(\widehat{\bz},\bz).
\]

Suppose for now that $\frac{h}{\nu_{\min}}\to 0$, a condition we discuss further below.
Then $\left|\frac{n_k(\bz)}{\nu_k}-1\right|\le \frac{h}{\nu_{\min}}=o(1)$ uniformly
over $k\in[K]$ and $(\bmu,\bz)\in\Theta_{\mathrm{sep}}$.
Write $\bar m_{\min}:=\bar m_{12}=\frac{2\nu_1\nu_2}{\nu_1+\nu_2}$ for the harmonic
cluster size of the pair $(\nu_1,\nu_2)$. Under the conditions of
Remark~\ref{rem:instance}, the worst-case expected misclassification rate
of the SDP estimator over $\Theta_{\mathrm{sep}}$  is bounded above by 
\begin{equation}
 \exp\Bigl(-\frac{1-o(1)}{2}\rho^2\Bigr),\qquad
 \text{where}\quad \rho^2:=\frac{\Delta^4}
 {4\sigma^2\bigl(\Delta^2+\frac{2\sigma^2p}{\bar m_{\min}}\bigr)}.
 \label{low-eq:profile-rho}
\end{equation}
The next theorem establishes the matching lower bound.

\begin{theorem}[Minimax lower bounds] \label{thm:lower}
Assume \eqref{low-eq:profile}, $\nu_1\le\nu_2\le\nu_k$ for $k\ge 3$,
$0<h\le \frac{\nu_{\min}}{2}$, and $\Theta_{\mathrm{sep}}\ne\varnothing$. Fix
\begin{equation}
 L>\sqrt{\frac{2R_\nu}{1+R_\nu}}\quad(K\ge3),
 \qquad L>1\quad(K=2).
 \label{low-eq:separation-geometry}
\end{equation}
Let $N:=\nu_1+\nu_2$. Along any sequence satisfying
\begin{equation}
 \nu_{\min}\to\infty,\qquad \rho^2\to\infty,\qquad
 K\le\rho^2,\qquad
 \liminf\frac{h^2}{N\rho^2}>\frac14,
 \label{low-eq:profile-assumptions}
\end{equation}
with $K\le\rho^2$ required for all sufficiently large $n$, we have
\begin{equation}
 \liminf\frac{\log\mathcal R^*(\Theta_{\mathrm{sep}})}{\rho^2}
 \ge-\frac12.
 \label{low-eq:profile-exponent}
\end{equation}
\end{theorem}
\begin{proof}
    The proof is given in Section~\ref{sec:lower-proof}. 
\end{proof}

The restriction $\Delta_{k\ell}\le L\Delta$ allows us to obtain
matching upper and lower bounds over the same parameter class,
as stated in Remark~\ref{rem:instance}.
The lower bound in Theorem~\ref{thm:lower} remains valid when
this restriction is removed, because enlarging the parameter
class cannot decrease the minimax risk.

\begin{remark}[Instance-dependent minimax optimality]
\label{rem:instance}
Under the assumptions of Theorem~\ref{thm:lower}, suppose
additionally that \(
 K=o(\rho^2),~\frac{h}{\nu_{\min}}\to 0.\)
Fix $\Ckm\ge1$, and let $\widehat{\bz}_{\mathrm{SDP}}$ be any
measurable estimator obtained by
\eqref{up-eq:sdp} and the rounding procedure in \eqref{up-eq:rounding}.
Combining Theorems~\ref{thm:upper} and~\ref{thm:lower} gives
\begin{align} 
 \lim\frac{\log\mathcal R^*(\Theta_{\mathrm{sep}})}{\rho^2}
 = \lim\frac1{\rho^2}
 \log\!\left[
   \sup_{(\bmu,\bz)\in\Theta_{\mathrm{sep}}}
   \E_{\bmu,\bz}\err(\widehat{\bz}_{\mathrm{SDP}},\bz)
 \right] =-\frac12 .
\label{eq:matching-risk} 
\end{align}  
The uniform application of Theorem~\ref{thm:upper} over
$\Theta_{\mathrm{sep}}$ is justified in
Section~\ref{low-sec:profile-matching}.
For each admissible choice of the approximate cluster sizes
$(\nu_1,\ldots,\nu_K)$ and separation $\Delta$, this establishes
matching leading exponents for the minimax risk and the
worst-case risk of the SDP estimator over the corresponding
class $\Theta_{\mathrm{sep}}$, where the exponent retains the
dependence on the two smallest given cluster sizes through
$\frac{1}{\nu_1}+\frac{1}{\nu_2}$.
We therefore establish a type of instance-dependent minimax optimality,
which provides a more fine-grained characterization than a minimax optimality
over the entire parameter class.
\end{remark}
\begin{remark}[The role of symmetry in two-component mixtures]
\label{rem:harmonic1}
For two-component mixtures with unequal cluster sizes, the additional
information provided by the symmetry assumption $\bmu_1=-\bmu_2$ can
substantially reduce the minimax misclassification rate in high dimensions.
To see this, consider the parameter class $\Theta_{\mathrm{sep}}$
with $K=2$ and suppose that
$\frac{|\nu_1-\nu_2|}{n}\to\gamma\in(0,1)$ and
$\Delta^2\ll\frac{\sigma^2p}{n}$.
Comparing $\rho^2$ with $r_n^2$ in \eqref{eq:intro-ndaoud-signal}, we obtain
\[
 \frac{\rho^2}{r_n^2}
 =\frac{\Delta^2+4\sigma^2p/n}
 {\Delta^2+\sigma^2p\big(\frac{1}{\nu_1}+\frac{1}{\nu_2}\big)}
 \to 1-\gamma^2.
\]
Under the conditions of Remark~\ref{rem:instance},
our matching upper and lower bounds thus yield
\[
 \mathcal R^*(\Theta_{\mathrm{sep}})
 =\exp\left(-\frac{1-\gamma^2+o(1)}{2}r_n^2\right).
\]
In contrast, under the symmetry assumption $\bmu_1=-\bmu_2$, the minimax
risk is at most $\exp\big(-\frac{1-o(1)}{2}r_n^2\big)$ by
\cite[Theorem~5]{ndaoud2022sharp}, whose upper bound holds uniformly over
all label vectors. Thus, the symmetry assumption can substantially
improve the error exponent when the cluster sizes are unequal. The role
of symmetry is also reflected in our lower bound construction in
\eqref{low-eq:weighted-centers}, where the two centers have zero weighted
mean but are not symmetric about the origin whenever $\nu_1\ne\nu_2$.  
\end{remark}

\begin{remark}[Minimax optimal partial recovery in high-dimensional GMMs with $K>2$]
\label{rem:sharp-minimax}
 To the best of our knowledge, our work gives the first sharp minimax partial recovery guarantee for high-dimensional isotropic Gaussian mixtures that explicitly characterizes the dependence of the error exponent on individual cluster sizes and allows $K$ to grow with $n$. Prior sharp results for isotropic mixtures either focus on two components \cite{ndaoud2022sharp,abbe2022lp}, require stronger separation relative to the dimension \cite{loffler2021optimality,zhang2024leave,gao2022iterative,lu2016statistical}, or apply only to a fixed number of components \cite{huang2025minimax}.   See Section~\ref{sec:related-work} for a more detailed comparison. 
\end{remark}



\begin{samepage}
\begin{remark}[On the condition $\frac{h}{\nu_{\min}}\to 0$]
If $\rho^2=o(\nu_{\min})$, take
$h:=A\rho\sqrt N$ with any fixed $A>\frac{1}{2}$.
Since $N\le2R_\nu \nu_{\min}$, we have
$\frac{h}{\nu_{\min}}\le A\sqrt{\frac{2R_\nu\rho^2}{\nu_{\min}}}\to 0$
and $\frac{h^2}{N\rho^2}=A^2>\frac14$.
Thus, this choice satisfies the conditions on $h$ in
Theorem~\ref{thm:lower} and Remark~\ref{rem:instance},
including $0<h\le \frac{\nu_{\min}}{2}$ for all sufficiently large $n$.
\end{remark}
\end{samepage}

\subsection{Exact Recovery Guarantee}\label{up-sec:exact}
In this section, we establish the conditions for exact recovery.
One approach is to establish a high-probability version of
Theorem~\ref{thm:upper} and then enforce
$\err(\widehat{\bz},\bz^\star)<\frac{1}{n}$.
However, this approach  would also require the comparable separation
condition $\Delta_{\max}\lesssim L\Delta_{\min}$.
Here we independently prove an exact recovery guarantee without the
condition $\Delta_{\max}\lesssim L\Delta_{\min}$.
For convenience, we introduce
\begin{equation}
 \Delta_{\mathrm{harm},k\ell}^{\,2}
 :=4\sigma^2\left(1+\sqrt{1+\frac{p}{m_{k\ell}\log n}}\right)\log n,
 \qquad k<\ell.
 \label{up-eq:pairwise-harmonic-cutoff}
\end{equation}
\begin{theorem}[Exact recovery]
\label{thm:exact}
For every fixed $\beta>0$, there is a sufficiently small $c_\beta>0$,
depending only on $\beta$, such that
\begin{equation}
 \rho_*^2\ge(2+\beta)\log n,\qquad
 \Lambda=\frac{n}{m_{\min}}\le c_\beta\log n
 \label{up-eq:exact-assumptions}
\end{equation}
imply
\[
 \Prob(\text{every optimizer of \eqref{up-eq:sdp} equals }\Zstar)
 \to1.
\]
In particular, for every fixed $\alpha>0$, there is a sufficiently small
$c_\alpha>0$ such that the same conclusion holds when
\begin{equation}
 \Delta_{k\ell}^2\ge(1+\alpha)\Delta_{\mathrm{harm},k\ell}^{\,2}
 \quad\text{for every }k<\ell
 \label{up-eq:pairwise-exact-separation}
\end{equation}
and $ \frac{n}{m_{\min}}\le c_\alpha\log n$. 
\end{theorem}
\begin{proof}
    The proof is given in  Section~\ref{up-sec:exact-proof}.
\end{proof}

Note that Theorem~\ref{thm:exact} refines the main result of \cite{chen2021cutoff}.

\begin{remark}[Improvements on {\cite[Theorem 2.1]{chen2021cutoff}}] \label{rem:exact} While our main improvement over \cite{chen2021cutoff} is to extend the sharp exact recovery threshold to the more informative partial recovery guarantee, we note that our Theorem \ref{thm:exact} also improves on their main result. First, their separation bound combines the smallest separation
$\Delta_{\min}$ with the smallest harmonic cluster size
$m_{\min}=\min_{k<\ell}m_{k\ell}$. In contrast,
our \eqref{up-eq:pairwise-exact-separation} instead
compares each separation $\Delta_{k\ell}$ with the threshold
determined by the corresponding harmonic cluster size $m_{k\ell}$.
This condition can be strictly weaker when the smallest
separation and the smallest harmonic cluster size occur at different
pairs, as illustrated by a numerical example in Section~\ref{sec:pairwise-simulation}.
Second, under equal cluster sizes and a fixed relative
separation above the threshold,
\cite[Corollary II.2]{chen2021cutoff} allows
$K\lesssim\frac{\log n}{\log\log n}$, whereas
\eqref{up-eq:exact-assumptions} allows
$K\le c_\beta\log n$.
Our bound on the contribution of the off-diagonal blocks of the dual multiplier matrix in 
 Section~\ref{up-sec:exact-proof} permits this larger range
while keeping the exceptional probability vanishing. 
\end{remark}

\begin{remark}[Penalized SDP with unknown $K$]
\label{rem:penalized-sdp}
Following \citet{chen2021cutoff}, when $K$ is unknown, we may
replace the constraint $\tr(\bZ)=K$ in \eqref{up-eq:sdp} by a trace
penalty and solve
\[
 \widehat{\bZ}_\lambda\in\argmax_{\substack{
 \bZ=\bZ^\top,\ \bZ\succeq\bzero,\ \bZ\ge\bzero,\
 \bZ\bone_n=\bone_n}}
 \big\{\lrangle{\bA}{\bZ}-\lambda\tr(\bZ)\big\}.
\]
The penalty parameter $\lambda$ plays exactly the same role as the
dual variable associated with the trace constraint in our primal-dual
analysis. As shown in Section~\ref{up-app:penalized}, the sharp partial recovery bound in Theorem~\ref{thm:upper} also holds for the penalized SDP with $K$ estimated by rounding $\tr(\widehat{\bZ}_\lambda)$ to the nearest integer, counting an incorrect estimate of $K$ as a loss of one. The bound holds for $\lambda=p\sigma^2+\delta m_{\min}\Delta_{\min}^2$ with deterministic $\delta\to0$ and $\delta\ge(\frac{\Lambda}{\rho_*^2}+\frac{K}{m_{\min}})^{1/4}$, a range that includes the choice in \eqref{up-eq:proof-parameters}.
The exact recovery result extends in the same way as in
\citet{chen2021cutoff}, using the choice of $\lambda$ in
\eqref{up-eq:exact-parameters}. In practice, $\lambda$ may be selected using an elbow method similar to that used in PCA for determining the number of principal components, as $\lambda$ plays a similar role in controlling the effective rank
of the SDP solution. We leave a formal study of the penalized SDP and the data-driven choice of $\lambda$ to future work.
\end{remark}

\section{Numerical Simulations}\label{sec:experiment}

We examine the partial recovery rate in high dimensions, the pairwise exact recovery condition, and the performance of the SDP relative to  spectral clustering and two iterative refinements.  
Unless otherwise noted, every data point is averaged over 50 independent runs.
In all the experiments, we solve the SDP \eqref{up-eq:sdp} using CVX
with SDPT3. For rounding, we apply the \texttt{kmeans} function from
MATLAB's Statistics and Machine Learning Toolbox to the rows of $\Zhat$.
We use squared Euclidean distance and $K$-means++ initialization, with
at most 1,000 iterations per restart. Among 50 restarts, we retain the
solution with the smallest within-cluster sum of squares
(cf.\ the left-hand side of \eqref{up-eq:rounding}). The experiments presented in this section were conducted using MATLAB R2026b on a  MacBook Pro featuring an Apple M5 Pro chip and 24~GB of unified memory. The MATLAB codes are available online in a GitHub repository.\,\footnote{\texttt{https://github.com/junrenchen58/High-Dim-GMM}}

\subsection{Partial Recovery in High-Dimensional GMMs}\label{sec:partial-recovery-simulation}

As reviewed in Section~\ref{sec:related-work}, the results of
\cite{gao2022iterative,loffler2021optimality,lu2016statistical,zhang2024leave}
established the misclassification rate
$\exp\Big(-\frac{(1-o(1))\Delta_{\min}^2}{8\sigma^2}\Big)$ for general
$K$-component GMMs (with different constraints on the growth of $K$ that are more restricted than ours), while
\cite{abbe2022lp,ndaoud2022sharp} established \eqref{eq:intro-ndaoud-signal}
for symmetric two-component GMMs. In contrast, our Theorem~\ref{thm:upper}
generalizes and refines both sets of results by establishing the  exponential rate
$\exp\Big(-(1-o(1))\frac{\rho_*^2}{2}\Big)$ for general $K$-component GMMs.

Our first set of experiments examines the performance of the SDP
in high-dimensional Gaussian mixtures.
Specifically, we first test the performance of the SDP in symmetric
two-component Gaussian mixtures to demonstrate the effect of high
dimensionality on partial recovery and validate our partial recovery
guarantee. We then test mixtures with $K>2$ components to demonstrate
that our partial recovery guarantee remains valid in this setting.

\medskip
\noindent {\bf Balanced two-component mixtures.}
We start with a symmetric two-component mixture and vary only the dimension $p$
and the distance between the two centers.
We set $n_1=n_2=60$ and $\sigma=1$, with centers
$\bmu_1=-\frac{\Delta}{2}\be_1$ and $\bmu_2=\frac{\Delta}{2}\be_1$.
For each $p\in\{20,120,1200\}$, we vary $t:=\rho_*^2$ over
$\{2,3,4,5,6,7,8\}$. Substituting into \eqref{rhostartharmonic}
gives $t=\frac{\Delta^4}{4\bigl(\Delta^2+\frac{2p}{m_{\min}}\bigr)}$, so
$\Delta^2=2\left(t+\sqrt{t^2+\frac{2tp}{m_{\min}}}\right)$, where $m_{\min}=\frac{n}{2}=60$.
For each $(p,t)$, we generate data from \eqref{eq:model}
with independent $N(\bzero,\bI_p)$ noise.

\begin{figure}[!htbp]
 \centering
 \includegraphics[width=\linewidth]{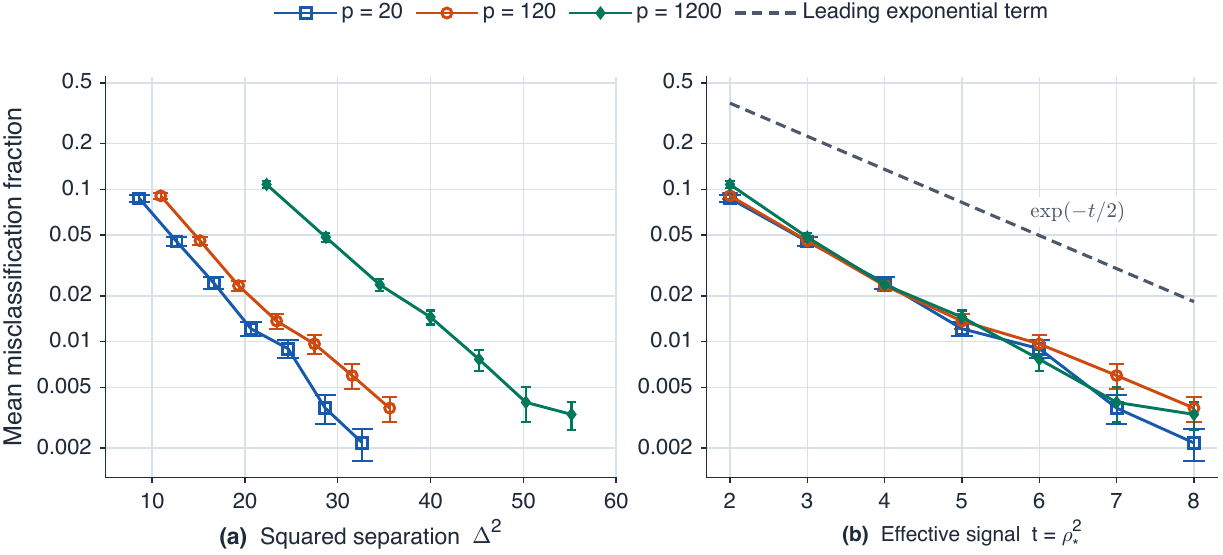}
 \captionsetup{width=0.96\linewidth}
 \caption{Mean misclassification fraction for a balanced two-component
 Gaussian mixture with $n=120$, $\sigma=1$ and $p\in\{20,120,1200\}$,
 plotted against (a) $\Delta^2$ and (b) $\rho_*^2$. The dashed line
 shows $\exp\bigl(-\frac{\rho_*^2}{2}\bigr)$.}
 \label{fig:partial-recovery}
\end{figure}

Figure~\ref{fig:partial-recovery} plots the same mean errors against
$\Delta^2$ in panel~(a) and against $\rho_*^2$ in panel~(b). Both vertical axes
are logarithmic. The bars extend one standard error above and below
each mean.
For each dimension, the empirical mean errors decrease with $t=\rho_*^2$.
Across the three dimensions, they range from $8.72\%$ to $10.77\%$
at $t=2$, from $2.33\%$ to $2.43\%$ at $t=4$, from $0.77\%$ to $0.97\%$
at $t=6$, and from $0.22\%$ to $0.37\%$ at $t=8$. Under the same effective signal   $t$, 
these values  are fairly close across different dimensions.
Moreover, the empirical curves in panel~(b) are close to each other and
approximately parallel to the reference $\exp\bigl(-\frac{t}{2}\bigr)$.
Therefore, the experimental results show that $\rho_*^2$ captures the effective signal
for partial recovery in high-dimensional GMMs, and are consistent with the
misclassification rate $\exp\bigl(-\frac{\rho_*^2}{2}\bigr)$ established
in Theorem~\ref{thm:upper}.
In contrast, the curves in panel~(a) for different dimensions are
clearly separated. Specifically, at a given separation, the misclassification rates are
much higher in higher dimensions. Thus, the partial recovery guarantee 
$\exp\Big(-\frac{(1-o(1))\Delta_{\min}^2}{8\sigma^2}\Big)$ of
\cite{gao2022iterative,loffler2021optimality,lu2016statistical,zhang2024leave}
is restricted to relatively low-dimensional GMMs and falls short of
characterizing the high-dimensional effect.

\medskip

\begin{figure}[!htbp]
 \centering
 \includegraphics[width=\linewidth]{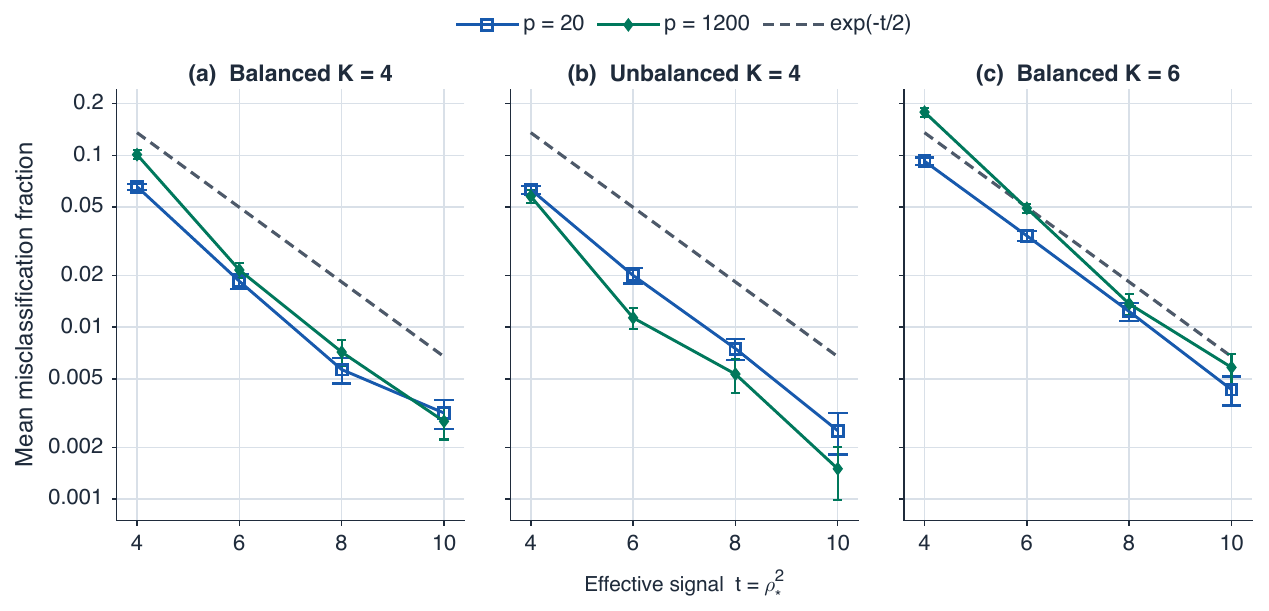}
 \captionsetup{width=0.96\linewidth}
 \caption{Mean misclassification fraction versus $t=\rho_*^2$ for
 Gaussian mixtures with $n=120$, $\sigma=1$ and $p\in\{20,1200\}$.
 Panels~(a) through (c) correspond to balanced and unbalanced four-component
 mixtures and a balanced six-component mixture, respectively.
 The dashed line shows $\exp(-t/2)$.}
 \label{fig:partial-multicomponent}
\end{figure}

\noindent 
{\bf General $K$-component mixtures.}
To examine the partial recovery guarantee in 
Theorem~\ref{thm:upper} beyond symmetric two-component Gaussian mixtures,
we next consider $K>2$ with both equal and unequal cluster sizes.
Here we fix $n=120$ and take $K=4,6$.
For each $p\in\{20,1200\}$, we generate data from
\eqref{eq:model} with independent $N(\bzero,\bI_p)$ noise. 
In panels~(a) and~(b) of Figure~\ref{fig:partial-multicomponent}, we take
$(n_1,n_2,n_3,n_4)=(30,30,30,30)$ and $(15,30,35,40)$, respectively.
In panel~(c), we take $n_k=20$ for all $k\in[6]$.
We set $\bmu_k=\frac{\Delta}{\sqrt{2}}\be_k$ for $k\in[K]$, where
$\be_k$ is the $k$th standard basis vector in $\R^p$.
Since all pairwise separations equal $\Delta$, it follows from
\eqref{rhostartharmonic} that we can again take
$\Delta^2=2\left(t+\sqrt{t^2+\frac{2tp}{m_{\min}}}\right)$ for
$t=\rho_*^2\in\{4,6,8,10\}$,
where the minimum harmonic cluster size $m_{\min}$ in \eqref{up-eq:sizes}
is $30$, $20$ and $20$ in panels~(a) through (c), respectively.
For $p=1200$ in panels~(a) and~(c), we use the same datasets as in
Section~\ref{sec:spectral-comparison}.

We observe from Figure~\ref{fig:partial-multicomponent} that the mean
error decays approximately exponentially in $t$. On the logarithmic
scale, all six empirical curves are approximately parallel to the
reference $\exp(-t/2)$.
Regressing the natural logarithm of the mean error on $t$ with an
intercept over all four signal levels gives least-squares slopes ranging
from $-0.59$ to $-0.51$, close to $-1/2$ in the exponent of
\eqref{up-eq:main-result}.

We now provide some informative details that are consistent with our theory. 
The absolute difference in mean errors across dimensions is small for
large $t$ but can be appreciable for small $t$.
For instance, in panel~(c), the mean errors for $p=20$ and $p=1200$
are $9.23\%$ and $17.82\%$ (respectively) at $t=4$, compared with
$1.23\%$ and $1.37\%$ at $t=8$.  This is consistent with Theorem \ref{thm:upper} which requires $t=\rho^2_*\to \infty$. 
Another interesting observation is that, 
in panel~(b), despite equal pairwise separations, errors are more
concentrated on pairs involving the smallest cluster in higher dimensions.
At $t=4$, after optimal label alignment, $50.9\%$ of the misclassified
observations for $p=20$ and $76.0\%$ for $p=1200$ either belong to
this cluster or are assigned to it.
Consistent with this observation, \eqref{rhokell} gives
$4\le\rho_{k\ell}^2\le 4.20$ for all six pairs at $p=20$, whereas at
$p=1200$ we have $\rho_{k\ell}^2\le 4.25$ for the three pairs involving
the smallest cluster and $\rho_{k\ell}^2\ge 5.44$ for the other three.

\subsection{Refinement of the Exact Recovery Cutoff}\label{sec:pairwise-simulation}

Recall that $\rho_*$, the effective signal for partial recovery in our
Theorem~\ref{thm:upper}, is the minimum of the pairwise effective signals
$\rho_{k\ell}$. Also, the exact recovery condition in our Theorem~\ref{thm:exact}
compares each pairwise separation $\Delta_{k\ell}$ with a cutoff that
depends on the corresponding harmonic cluster size $m_{k\ell}$.
As discussed in Remarks~\ref{rem:harmonic} and~\ref{rem:exact}, accounting
for the harmonic cluster size of each pair refines prior results. Our second experiment examines the effect of this refinement when cluster sizes are unequal. 

Specifically, we compare the pairwise separation condition
\eqref{up-eq:pairwise-exact-separation} in Theorem~\ref{thm:exact}
with that of Chen and Yang~\cite{chen2021cutoff}.
We set $n=120$, $K=3$, $\sigma=1$ and $p=\lceil 2n\log n\rceil=1149$.
We take $(n_1,n_2,n_3)=(57,57,6)$ in Configuration~A and $(57,6,57)$ in
Configuration~B. At each signal level, we use the same centers in both
configurations, $\bmu_1=-\frac d2\be_1$, $\bmu_2=\frac d2\be_1$ and
$\bmu_3=\sqrt{D^2-\frac{d^2}{4}}\,\be_2$,
where $\be_1,\be_2$ are the first two coordinate vectors in $\R^p$. Thus
$\Delta_{12}=d$ and $\Delta_{13}=\Delta_{23}=D>d$. The two configurations
have the same cluster sizes and pairwise separations. In Configuration~A the small
cluster is far from both large clusters, whereas in Configuration~B it belongs to the
closest pair.

For $u>0$, define
$T(u):=4\sigma^2\left(1+\sqrt{1+\frac{p}{u\log n}}\right)\log n$,
so that $\Delta_{\mathrm{harm},k\ell}^{\,2}:=T(m_{k\ell})$
in \eqref{up-eq:pairwise-harmonic-cutoff}.
Substituting the two harmonic cluster sizes
$m_L:=57$ and $m_S:=\frac{2\cdot57\cdot6}{57+6}=\frac{76}{7}$ gives
$T_L:=T(m_L)\approx 62.862817583589$ and
$T_S:=T(m_S)\approx 111.199978496241$.
We fix $D^2=4T_S$ and vary $x:=\frac{d^2}{T_L}$ over
$\{0.4,0.6,0.7,0.8,1,1.25,1.5,1.7,1.85,2,2.3,3\}$.
Since $\Delta_{\min}=d$ and $m_{\min}=\min_{k<\ell}m_{k\ell}=m_S$ in both
configurations, the condition of \citet{chen2021cutoff} gives the same
leading threshold $d^2=T_S$ for Configuration~A and Configuration~B. To apply
\eqref{up-eq:pairwise-exact-separation}, note that $D^2=4T_S$ exceeds
the leading thresholds for both pairs involving cluster 3. It remains
to consider the closest pair, for which our exact recovery cutoff is
\[
 d^2=T(m_{12})=
 \begin{cases}
 T_L & \text{in Configuration~A, where } m_{12}=m_L,\\
 T_S & \text{in Configuration~B, where } m_{12}=m_S.
 \end{cases}
\]
Hence on the scale $x=\frac{d^2}{T_L}$, our threshold for Configuration~A is
$x=1$, while our threshold for Configuration~B and that of \cite{chen2021cutoff}
for both configurations coincide at $x=\frac{T_S}{T_L}\approx 1.768930868369$.

\begin{figure}[!htbp]
 \centering
 \includegraphics[width=\linewidth]{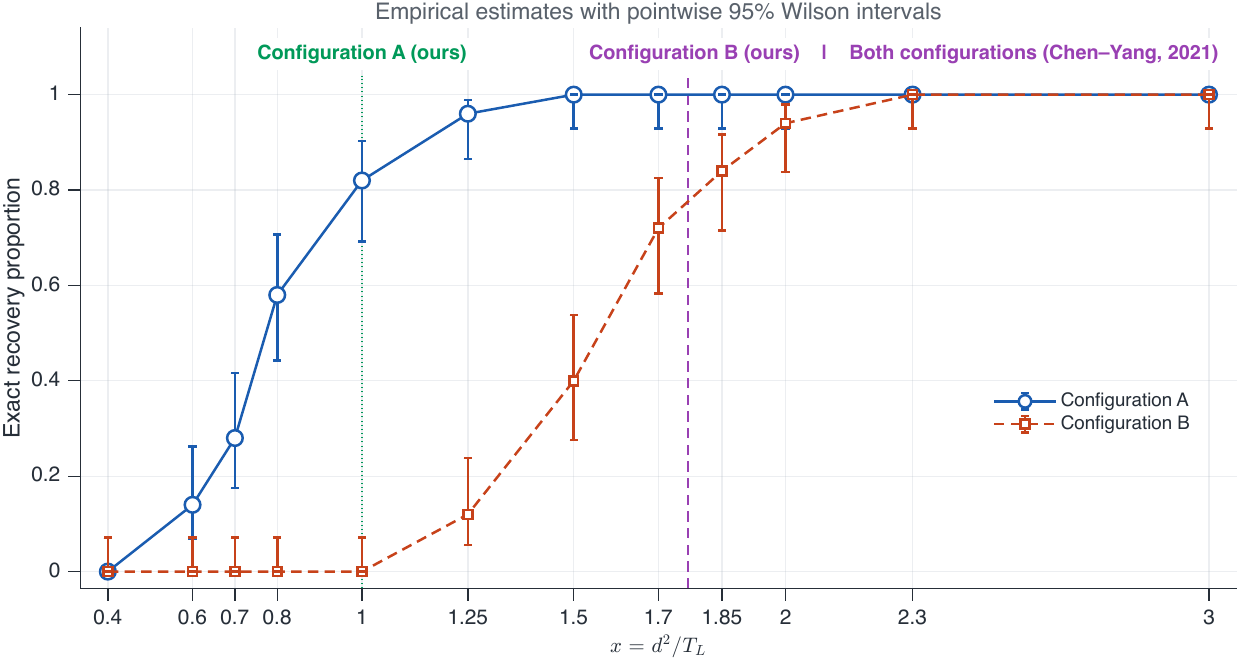}
 \caption{Empirical exact label recovery with pointwise $95\%$ Wilson
 intervals. The closest pair has
 sizes $(57,57)$ in Configuration~A and $(57,6)$ in Configuration~B.
 The green dotted line marks our threshold for Configuration~A and the
 purple dashed line marks our threshold for Configuration~B and that of
 \cite{chen2021cutoff} for both configurations.}
 \label{fig:pairwise-recovery}
\end{figure}

For each configuration and each $x$, we generate data
from \eqref{eq:model} with Gaussian noise. We declare exact recovery if
$\err(\widehat{\bz},\bz^\star)=0$. 
Figure~\ref{fig:pairwise-recovery} shows that the transition to exact
recovery occurs at much smaller values of $x=\frac{d^2}{T_L}$ in
Configuration~A than in Configuration~B.
On the grid we tested, the empirical probability of exact recovery first exceeds $\frac{1}{2}$ at $x=0.8$ in Configuration~A and at
$x=1.7$ in Configuration~B. At $x=1.25$, we recover all labels in 48 out of 50 datasets
in Configuration~A ($96\%$),
compared with 6 out of 50 in Configuration~B ($12\%$).
This shows a limitation of prior results, especially that of
\cite{chen2021cutoff}, which cannot distinguish the two configurations.
In contrast, our separation condition for exact recovery distinguishes the two
configurations and substantially improves on that of \citet{chen2021cutoff}
in Configuration~A.

\subsection{Comparison with Spectral Clustering}\label{sec:spectral-comparison}

Our third experiment compares the misclassification rates of the SDP,
spectral clustering and its refinements in high dimensions. We set $n=120$, $p=1200$,
$\sigma=1$ and $n_k=\frac{n}{K}$ in \eqref{eq:model}. We take
$\bmu_k=\frac{\Delta}{\sqrt{2}}\be_k$ for $k\in[K]$, so that all pairwise
separations equal $\Delta$. Since $m_{k\ell}=\frac{n}{K}$, solving
\eqref{rhostartharmonic} for $\Delta^2$ gives
$\Delta^2=2\left(t+\sqrt{t^2+\frac{2Kpt}{n}}\right)$, where $t=\rho_*^2$.
We vary $t$ over $\{4,6,8,10\}$ for $K=4,6$ and over
$\{4,6,8,10,12,14\}$ for $K=10$.

For spectral clustering,
we follow \citet{abbe2022lp} and set the diagonal of $\bA=\bX^\top \bX$
to zero, obtaining the \emph{hollowed Gram matrix}.
Let $\bLambda_K$ be the diagonal matrix of the $K$ largest algebraic
eigenvalues of the resulting matrix and $\bU_K$ the matrix of corresponding
orthonormal eigenvectors. We apply $K$-means to the rows of
$\bU_K\bLambda_K^{1/2}$. As in the SDP rounding step, we retain the solution with the
smallest within-cluster sum of squares over 50 restarts. We also use
the resulting spectral labels to initialize Lloyd's algorithm
\cite{lu2016statistical,gao2022iterative} on the original observations
$\bX_1,\ldots,\bX_n$. We stop when the labels no longer change or after
300 iterations, whichever comes first.

We also compare with the covariance projected spectral clustering (COPO)
algorithm of \citet{huang2025minimax}.
Starting from the same spectral initialization, COPO estimates the mean
and covariance matrix of each cluster using the unscaled rows of $\bU_K$,
and updates the cluster memberships by comparing the corresponding
Gaussian pseudo-likelihoods. Following \cite[Appendix~G.1]{huang2025minimax},
we perform $\lfloor\log n\rfloor=4$ updates and use ordinary matrix
inversion without regularization.

\begin{figure}[!htbp]
 \centering
 \includegraphics[width=\linewidth]{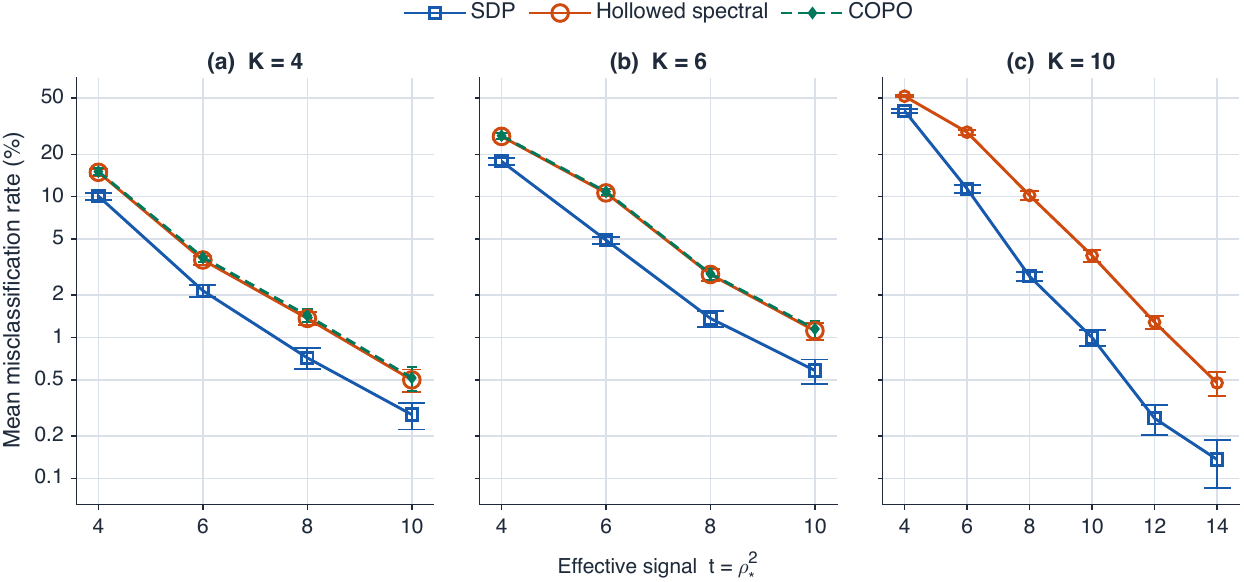}
 \captionsetup{width=0.96\linewidth}
 \caption{Mean misclassification rate (\%) versus $t=\rho_*^2$ for
 balanced Gaussian mixtures with $n=120$, $p=1200$ and $\sigma=1$.
 Panels~(a) through (c) correspond to $K=4,6,10$, respectively. The vertical
 axes are logarithmic. Bars show $\pm 1$ pointwise standard error.
 We average the error rates of the displayed methods over the same 50
 datasets at each setting, except at $K=10$, $t=14$, where we use 49 runs
 due to one unresolved SDP solve.}
 \label{fig:spectral-comparison}
\end{figure}

Figure~\ref{fig:spectral-comparison} plots the mean misclassification rate
\eqref{eq:loss} after optimal label alignment.  The SDP achieves the smallest mean misclassification rate at all
the settings shown in the figure.
The largest difference in percentage points
occurs at $K=10$ and $t=6$, where the mean error is $11.38\%$ for the
SDP and $28.67\%$ for spectral clustering. For $K=10$ and $t=10,12,14$,
the mean error of spectral clustering is approximately
$3.8$, $4.8$ and $3.5$ times that of the SDP, respectively.
For $K=4,6$, the misclassification rates of COPO and spectral clustering
are very close, with differences of at most $0.30$ percentage points.
For instance, when $K=6$ and $t=6$, the misclassification rates of the
SDP, spectral clustering and COPO are $4.92\%$, $10.63\%$ and $10.83\%$,
respectively. Lloyd's algorithm does not change the spectral
partition in any of the 700 runs, and thus we omit its results from
Figure~\ref{fig:spectral-comparison}.
When $K=10$, each cluster contains only 12 observations.
Since COPO estimates a $K\times K$ covariance matrix for each cluster,
the empirical covariance matrix is necessarily singular whenever an
estimated cluster contains at most $K$ observations, as is often the case
at the spectral initialization. We thus omit COPO from
Figure~\ref{fig:spectral-comparison}(c). In all completed runs with $K=10$,
COPO leaves the spectral partition unchanged.

The improved performance of the SDP may be partly explained by its additional constraints relative to the spectral relaxation, as discussed in Section~\ref{sec:main-results}. In particular, the entrywise nonnegativity and unit row sum constraints exploit the structure of the true clustering matrix and, together with the other SDP constraints, limit the effect of diagonal noise (Remark~\ref{rem:diagonal-noise}). Although the spectral method considered here removes the diagonal of the Gram matrix to reduce the effect of noise, it does not impose these additional structural constraints. The comparison suggests that exploiting the structure of the clustering matrix can improve finite-sample performance beyond that obtained by hollowing alone. 

\section{Proof of Theorem~\ref{thm:upper}}\label{sec:upper-proof}

In this section, we prove the upper bound on the expected misclassification error in Theorem~\ref{thm:upper}. The main idea is to construct dual-feasible variables for which the primal-dual gap at $\Zstar$ has the form \eqref{eq:intro-gap}, and to use this gap together with the classification margins $f_{k\ell,i}$ to bound the error of any SDP optimizer. We proceed in three steps.

First, in Section~\ref{up-sec:certificate}, we modify the dual certificate for exact recovery in \citet{chen2021cutoff}. The modification enforces entrywise nonnegativity of the multiplier matrix and preserves the property that the true cluster indicator vectors lie in the null space of the dual slack matrix. This yields the gap identity \eqref{eq:intro-gap}, where the margins $f_{k\ell,i}$ defined in \eqref{eq:intro-margin} are closely related to the pairwise classification rule with known centers. Second, in Section~\ref{up-sec:deterministic}, we use the gap to bound the sum of the entries of the SDP optimizer outside the true diagonal blocks and hence the misclassification error. The resulting deterministic bound depends only on the magnitudes of negative margins and the number of observations with small margins, rather than on the unknown optimizer itself. Finally, in Sections~\ref{up-sec:margins} through~\ref{up-sec:expectation}, we derive the conditional distributions of the margins, establish dual feasibility with sufficiently high probability, and use marginal tail and moment estimates to obtain the sharp expected error bound. Most supporting concentration and rounding arguments are given in Section~\ref{app:upper} of the supplement. 

\subsection{Construction of the Dual Certificate}\label{up-sec:certificate}
We first express the primal-dual gap as a sum of two nonnegative inner products for any primal and dual feasible pair. We then modify the exact recovery certificate so that the first inner product vanishes at the true clustering matrix and the second is determined by the negative parts of the classification margins. Positive semidefiniteness of the dual slack matrix is established separately in Section~\ref{up-sec:psd}.

\smallskip
\noindent {\bf The primal-dual gap.}
For a scalar $\lambda$, a vector $\balpha\in\R^n$, and a symmetric matrix
$\bB\ge\bzero$, we define
\begin{equation}
 \bW:=\lambda \bI_n+\frac12(\bone_n\balpha^\top+\balpha\bone_n^\top)-\bA-\bB.
 \label{up-eq:dual-slack}
\end{equation}
As derived in \cite[Sec. III.A]{chen2021cutoff},
the dual problem is
\[
 \inf_{\lambda\in\R,\,\balpha\in\R^n,\,\bB=\bB^\top\ge\bzero:\,\bW\succeq\bzero}
       \{K\lambda+\balpha^\top\bone_n\}.
\]
In the notation of the introduction, $\bu=(\lambda,\balpha,\bB)$, $D(\bu)=K\lambda+\balpha^\top\bone_n$, and $P(\bZ)=\lrangle{\bA}{\bZ}$. When $\bW\succeq\bzero$, these variables are dual feasible. We refer to $\bW$ as the dual slack matrix and to the condition $\bW\bone_{G_k}=\bzero$ for every $k\in[K]$ as the kernel condition, since it requires the true cluster indicator vectors to lie in the null space (kernel) of $\bW$. The following lemma relates the primal-dual gap evaluated at $\Zstar$ to an upper bound on $\lrangle{\bB}{\Zhat}$. 
\begin{lemma}[Primal-dual gap and a bound for the SDP optimizer]\label{up-lem:gap} Let $\mathcal C_K$ be defined as in (\ref{up-eq:feasible-set}).
For every $\bZ\in\mathcal C_K$,
\begin{equation}
 D(\bu)-P(\bZ)
 =\lrangle{\bW}{\bZ}+\lrangle{\bB}{\bZ}.
 \label{up-eq:gap-identity}
\end{equation}
If $\bB\ge\bzero$ and $\bW\succeq\bzero$, both terms on the right are nonnegative.
If, in addition, $\bW\bone_{G_k}=\bzero$ for all $k$, every optimizer satisfies
\begin{equation}
 \lrangle{\bB}{\Zhat}\le\lrangle{\bB}{\Zstar}.
 \label{up-eq:budget-principle}
\end{equation}
\end{lemma}
\begin{proof}
The identity follows by expanding $\bW$ and using the trace and row-sum constraints on $\bZ$. When $\bW\succeq\bzero$ and $\bB\ge\bzero$, both inner products on the right are nonnegative. Moreover, the kernel condition implies $\lrangle{\bW}{\Zstar}=0$. By primal optimality,
\[
 \lrangle{\bB}{\Zhat}\le \lrangle{\bW}{\Zhat}+\lrangle{\bB}{\Zhat}
 \le D(\bu)-P(\Zstar)
 =\lrangle{\bB}{\Zstar},
\]
which proves \eqref{up-eq:budget-principle}.
\end{proof}

For exact recovery, \citet{chen2021cutoff} construct a dual-feasible certificate for which both terms in \eqref{up-eq:gap-identity} vanish at $\Zstar$. The zero gap certifies optimality of $\Zstar$; additional conditions on the certificate establish uniqueness. When $\Zstar$ is not optimal, no dual-feasible certificate can have zero gap at $\Zstar$. Although the actual primal and dual optimizers are generally unknown in this case, Lemma~\ref{up-lem:gap} shows that we do not need to identify either of them to obtain a bound on $\lrangle{\bB}{\Zhat}$.

Our idea is to retain the kernel condition, which makes the first term of the gap at $\Zstar$ vanish, but to relax complementary slackness for the nonnegativity constraint. This choice is motivated by the block structure of $\Zstar$: only the diagonal blocks of $\bB$ contribute to $\lrangle{\bB}{\Zstar}$, whereas the off-diagonal blocks of $\bB$ can be used to bound the entries of $\Zhat$ outside the true diagonal blocks. We therefore seek diagonal blocks that make the gap small and off-diagonal blocks whose entries are sufficiently large for most observations. This will allow us to use the gap to control the misclassification error. We will construct dual variables satisfying
\[
 \bB\ge\bzero,\qquad \bW\bone_{G_k}=\bzero\ (k\in[K]),\qquad
 \lrangle{\bB}{\Zstar}=2\budget,
\]

where $\budget$ is the sum of the corrections $h_{k,i}=\max_{\ell\ne k}(-f_{k\ell,i})_+$, as defined in \eqref{up-eq:repair-budget}.

\smallskip
\noindent {\bf Classification margins and the exact recovery certificate.}
We first express the kernel condition $\bW\bone_{G_\ell}=\bzero$ for every $\ell$
in block form. Order the observations by their true blocks,
write $\be_k:=\bone_{n_k}\in\R^{n_k}$, and let
$\balpha_k\in\R^{n_k}$ be the restriction of $\balpha$ to $G_k$.
Denote the blocks of $\bA$ and $\bB$ by
$\bA_{k\ell},\bB_{k\ell}\in\R^{n_k\times n_\ell}$.
In block form, this condition is equivalent to
\begin{align}
 \lambda \be_k
 +\frac12\{\be_k(\be_k^\top\balpha_k)+n_k\balpha_k\}
 -\bA_{kk}\be_k-\bB_{kk}\be_k&=\bzero,
 \label{up-eq:diagonal-kernel}\\
 \frac12\{\be_k(\be_\ell^\top\balpha_\ell)+n_\ell\balpha_k\}
 -\bA_{k\ell}\be_\ell-\bB_{k\ell}\be_\ell&=\bzero
 \qquad(k\ne\ell).
 \label{up-eq:offdiagonal-kernel}
\end{align}
Setting $\bB_{kk}=\bzero$ in \eqref{up-eq:diagonal-kernel}, as in \cite{chen2021cutoff}, gives
\begin{align*}    \lambda \be_k
 +\frac12\{\be_k(\be_k^\top\balpha_k^{(0)})+n_k\balpha_k^{(0)}\}
 -\bA_{kk}\be_k=\bzero. 
\end{align*}
Multiplying by $\be_k^\top$ and solving for $\balpha_k^{(0)}$ yields
\begin{equation}
 \balpha_k^{(0)}
 =\frac{2\bA_{kk}\be_k}{n_k}
  -\frac{\be_k^\top \bA_{kk}\be_k}{n_k^2}\be_k
  -\frac{\lambda}{n_k}\be_k.
 \label{up-eq:original-alpha}
\end{equation}
This is the multiplier in \cite[Eq.~(20)]{chen2021cutoff}. For these reference multipliers, \eqref{up-eq:offdiagonal-kernel} requires 
\begin{align}
    \bB_{k\ell}\be_\ell=\br_{k\ell},\quad \textrm{where}~
 \br_{k\ell}
 :=
 \frac12\left\{
 \be_k(\be_\ell^\top\balpha_\ell^{(0)})
 +n_\ell\balpha_k^{(0)}
 \right\}
 -\bA_{k\ell}\be_\ell
 \in\R^{n_k}. \label{incompa}
\end{align}

Let $r_{k\ell,i}$ denote the coordinate of $\br_{k\ell}$ corresponding to $i\in G_k$. Recall the empirical means from the introduction and define their differences by
\[
 \overline{\bX}_k:=\frac1{n_k}\sum_{i\in G_k}\bX_i,
 \qquad
 \bd_{k\ell}:=\overline{\bX}_k-\overline{\bX}_\ell,
 \qquad
 H_{k\ell}:=\norm{\bd_{k\ell}}^2.
\]
Substituting $\bA=\bX^\top\bX$ into the expression for $\br_{k\ell}$ relates these row sums to the classification margins in \eqref{eq:intro-margin}:
\begin{align*}
 r_{k\ell,i}
 &=n_\ell\lrangle{\bX_i}{\overline{\bX}_k-\overline{\bX}_\ell}
   +\frac{n_\ell}{2}
    (\norm{\overline{\bX}_\ell}^2-\norm{\overline{\bX}_k}^2)
   -\frac{n_k+n_\ell}{2n_k}\lambda
   \\
 &=\frac{n_\ell}{2}
   (\norm{\bX_i-\overline{\bX}_\ell}^2-\norm{\bX_i-\overline{\bX}_k}^2)
   -\frac{n_k+n_\ell}{2n_k}\lambda\\
 &=n_\ell f_{k\ell,i}.
\end{align*}
The expression for $r_{k\ell,i}$ is the one in \cite[Eq.~(21)]{chen2021cutoff}. For a fixed $\lambda$, requiring $\bB_{kk}=\bzero$ and retaining the kernel condition determines $\balpha_k$ and the off-diagonal row sums through \eqref{up-eq:original-alpha} and \eqref{incompa}. In the partial recovery regime, some of these row sums can be negative, which is incompatible with entrywise nonnegativity of $\bB$. This suggests relaxing the requirement $\bB_{kk}=\bzero$ and modifying $\balpha_k$ so that the required row sums become nonnegative. Since $r_{k\ell,i}=n_\ell f_{k\ell,i}$, we can work directly with the classification margins $f_{k\ell,i}$ to choose a common correction for observation $i$. Define the vector of margins and their average by
\begin{equation}
 \boldf_{k\ell}:=(f_{k\ell,i})_{i\in G_k}=\frac{\br_{k\ell}}{n_\ell},
 \qquad
 g_{k\ell}
 :=\frac12H_{k\ell}-\frac{\lambda}{m_{k\ell}}
 =g_{\ell k}.
 \label{up-eq:normalized-margin}
\end{equation}
Expanding the squared distances in \eqref{eq:intro-margin} gives the following decomposition, which will be used to derive the conditional Gaussian distribution of $f_{k\ell,i}$:
\begin{equation}
\begin{aligned}
 f_{k\ell,i}
 &=
 \frac12H_{k\ell}
 -\frac{\lambda}{2}
       \left(\frac1{n_k}+\frac1{n_\ell}\right)
 +\lrangle{\bd_{k\ell}}{\bX_i-\overline{\bX}_k}\\
 &=
 g_{k\ell}+\lrangle{\bd_{k\ell}}{\bX_i-\overline{\bX}_k}.
\end{aligned}
 \label{up-eq:margin-decomposition}
\end{equation}

To understand the statistical meaning of $f_{k\ell,i}$, consider first classification with known centers. For $i\in G_k$, the nearest-center rule prefers cluster $k$ to cluster $\ell$ if
\[
 \frac12\bigl(\norm{\bX_i-\bmu_\ell}^2-\norm{\bX_i-\bmu_k}^2\bigr)
 =\frac{\Delta_{k\ell}^2}{2}+\lrangle{\bmu_k-\bmu_\ell}{\bvarepsilon_i}>0.
\]
The probability that this margin is negative is $\Phi(-\Delta_{k\ell}/(2\sigma))$, where $\Phi$ is the standard normal distribution function. The classification margin $f_{k\ell,i}$ in \eqref{eq:intro-margin} replaces the true centers by their empirical counterparts and subtracts $\frac{\lambda}{m_{k\ell}}$. As shown in Section~\ref{up-sec:margins}, taking $\lambda=p\sigma^2$ removes the bias in the first term of \eqref{eq:intro-margin} due to estimating the centers, but the additional variability remains in the conditional variance of $f_{k\ell,i}$. We take $\lambda$ slightly larger to ensure dual feasibility with high probability. Thus the negative margins identify observations for which the corresponding adjusted classification rule would prefer a competing cluster.

Averaging over $i\in G_k$ shows that $\be_k^\top\boldf_{k\ell}=n_kg_{k\ell}$; in particular, the margins for $i\in G_k$ against cluster $\ell$ and for $j\in G_\ell$ against cluster $k$ have the same average. To maintain dual feasibility, it is natural to correct only those observations with at least one negative margin. We choose the smallest nonnegative correction $ h_{k,i}$ that makes all the corrected margins $f_{k\ell,i}+ h_{k,i}$ of observation $i$ nonnegative, and define the sums of the corrections within each cluster and over all clusters by
\begin{equation}
\begin{gathered}
 h_{k,i}:=\max_{\ell\ne k}(-f_{k\ell,i})_+,
 \qquad
 \bh_k:=(h_{k,i})_{i\in G_k}\in\R_{\ge0}^{n_k},\\
 \mathcal R_{\mathrm{rep},k}
 :=\be_k^\top \bh_k
 =\sum_{i\in G_k}h_{k,i},
 \qquad
 \budget:=\sum_{k=1}^K\mathcal R_{\mathrm{rep},k}.
\end{gathered}
\label{up-eq:repair-budget}
\end{equation}

\noindent {\bf Modification of the certificate.}
The correction $h_{k,i}$ is zero unless the adjusted classification rule for observation $i$ prefers some competing cluster; otherwise it measures how negative the smallest margin is. We next incorporate these individual corrections into the dual variables in such a way that their sum determines the primal-dual gap. In the off-diagonal block equation \eqref{up-eq:offdiagonal-kernel}, increasing the $i$th entry of $\balpha_k$ by $2h_{k,i}$ increases the required row sum, after division by $n_\ell$, by at least $h_{k,i}$ for every competing cluster $\ell$. This motivates setting
\[
 \balpha_k:=\balpha_k^{(0)}+2\bh_k.
\]
In block $(k,\ell)$, this update adds
$\bh_k\be_\ell^\top+\be_k\bh_\ell^\top$ to the multiplier term in
\eqref{up-eq:dual-slack}. Thus for $k\ne\ell$,
\eqref{up-eq:offdiagonal-kernel} requires
$\bB_{k\ell}\be_\ell=\bq_{k\ell}$, where
\begin{equation}
 \bq_{k\ell}
 :=\br_{k\ell}+n_\ell \bh_k+\mathcal R_{\mathrm{rep},\ell}\be_k
 =n_\ell(\boldf_{k\ell}+\bh_k)+\mathcal R_{\mathrm{rep},\ell}\be_k.
 \label{up-eq:corrected-marginal}
\end{equation}
The new row sums $\bq_{k\ell}$ are nonnegative by construction. To cancel the change in the diagonal block equation, the diagonal block must have row sums $n_k\bh_k+\mathcal R_{\mathrm{rep},k}\be_k$. We therefore take
\begin{equation}
 \bC_k:=\bh_k\be_k^\top+\be_k\bh_k^\top,\qquad \bB_{kk}:=\bC_k.
 \label{up-eq:diagonal-repair}
\end{equation}
This choice also makes the contribution of the diagonal block to the gap proportional to the sum of the individual corrections: $n_k^{-1}\be_k^\top\bC_k\be_k=2\sum_{i\in G_k}h_{k,i}$. Moreover, this symmetric nonnegative matrix does not affect the quadratic form on the orthogonal complement of the cluster indicator:
\begin{equation}
 \bv_k^\top \bC_k\bv_k
 =2(\bv_k^\top \bh_k)(\be_k^\top \bv_k)=0
 \quad\text{if }\bv_k\in\R^{n_k},\ \be_k^\top \bv_k=0.
 \label{up-eq:repair-invisible}
\end{equation}
For $k\ne\ell$, the row and column sums of $\bB_{k\ell}$ must be $\bq_{k\ell}$ and $\bq_{\ell k}$, respectively. Let $a_k:=\mathcal R_{\mathrm{rep},k}/n_k$. These two vectors have the same total,
\begin{align}
 t_{k\ell}:=\be_k^\top \bq_{k\ell}
 &=n_kn_\ell(g_{k\ell}+a_k+a_\ell)
 =\be_\ell^\top \bq_{\ell k}
 =t_{\ell k}.
 \label{up-eq:marginal-total}
\end{align}
so we may construct the off-diagonal blocks by the rank-one formula used in \cite{chen2021cutoff}, with the modified row and column sums:
\begin{equation}
 \bB_{k\ell}:=
 \begin{cases}
 \frac{\bq_{k\ell}\bq_{\ell k}^\top}{t_{k\ell}},&t_{k\ell}>0,\\
 \bzero,&t_{k\ell}=0.
 \end{cases}
 \label{up-eq:rank-one-block}
\end{equation}

The following lemma verifies the kernel condition and identifies the primal-dual gap evaluated at the true clustering matrix whenever the constructed dual variables are feasible.
\begin{lemma}[The kernel condition and the primal-dual gap]\label{up-lem:certificate}
For every deterministic data matrix and scalar $\lambda$, the construction
\eqref{up-eq:original-alpha} through \eqref{up-eq:rank-one-block} satisfies
\[
 \bB=\bB^\top\ge\bzero,\qquad \bW\bone_{G_k}=\bzero\ (k\in[K]),\qquad
 \lrangle{\bW}{\Zstar}=0,\qquad \lrangle{\bB}{\Zstar}=2\budget.
\]
Whenever $\bW\succeq\bzero$, every optimizer of \eqref{up-eq:sdp} obeys
\begin{equation}
 \lrangle{\bB}{\Zhat}\le2\budget.
 \label{up-eq:repair-pays}
\end{equation}
\end{lemma}
\begin{proof}
Symmetry and entrywise nonnegativity follow from
\eqref{up-eq:diagonal-repair} and \eqref{up-eq:rank-one-block}.
The changes in the two block equations are exactly canceled by
$\bC_k\be_k=n_k\bh_k+\mathcal R_{\mathrm{rep},k}\be_k$ and
$\bB_{k\ell}\be_\ell=\br_{k\ell}+n_\ell \bh_k+\mathcal R_{\mathrm{rep},\ell} \be_k$.
Thus all block coordinates of $\bW\bone_{G_\ell}$ are zero.
Using \eqref{up-eq:true-matrix}, we have
\(
 \lrangle{\bW}{\Zstar}
 =\sum_k\frac1{n_k}\bone_{G_k}^\top \bW\bone_{G_k}=0.\)
Moreover, we have $\be_k^\top \bC_k\be_k=2n_k\mathcal R_{\mathrm{rep},k}$ and therefore
\[
 \lrangle{\bB}{\Zstar}
 =\sum_k\frac1{n_k}\be_k^\top \bC_k\be_k
 =2\sum_k\mathcal R_{\mathrm{rep},k}=2\budget.
\]
By \eqref{up-eq:gap-identity} and \eqref{up-eq:repair-budget}, we have
\[
 D(\bu)-P(\Zstar)=2\budget
 =2\sum_{k=1}^K\sum_{i\in G_k}\max_{\ell\ne k}(-f_{k\ell,i})_+,
\]
which proves \eqref{eq:intro-gap}. If $\bW\succeq\bzero$, Lemma~\ref{up-lem:gap} gives
\eqref{up-eq:repair-pays}.
\end{proof}

When all margins are nonnegative, the corrections vanish and the construction reduces to the exact recovery certificate (with zero blocks allowed when the corresponding row and column sums vanish). In general, provided that $\bW\succeq\bzero$, the gap at $\Zstar$ is twice the sum of the corrections. Thus the gap is zero if every observation has nonnegative margins against all competing clusters and is otherwise determined by the magnitudes of their negative parts. It is not a count of misclassified observations, but it is a sum of individual quantities associated with the same classification events. The choice of diagonal blocks in \eqref{up-eq:diagonal-repair} serves two purposes: it preserves the kernel condition while making the gap explicit, and by \eqref{up-eq:repair-invisible} it does not contribute to the quadratic form on the orthogonal complement of the cluster indicators. The latter property simplifies the verification of positive semidefiniteness in Section~\ref{up-sec:psd}.

\subsection{From the Primal-Dual Gap to the Misclassification Error}\label{up-sec:deterministic}
In this subsection, we derive a deterministic error bound from Lemma~\ref{up-lem:certificate}. We first use the entries of $\bB$ corresponding to observations with sufficiently large classification margins to control the sum of the off-diagonal block entries of $\Zhat$. The remaining entries are controlled using the unit row sums of $\Zhat$. We then relate this bound to the misclassification error after rounding.

For $\bZ\in\mathcal C_K$, define the sums of entries in the off-diagonal blocks
\begin{equation}
 C_{k\ell}(\bZ):=\sum_{i\in G_k,\,j\in G_\ell}Z_{ij},\qquad
 \Coff(\bZ):=\sum_{k<\ell}C_{k\ell}(\bZ).
 \label{up-eq:cross-mass}
\end{equation}
Since $\bZ$ is symmetric, the sum of all entries outside the diagonal blocks is $2\Coff(\bZ)$. We refer to $\Coff(\bZ)$ as the off-diagonal block sum, counting each pair of clusters only once. Our goal is to use the certificate bound
\eqref{up-eq:repair-pays} to control this off-diagonal block sum.
That bound weights each entry of $\Zhat$ by the corresponding
entry of $\bB$, so we need quantitative positive lower bounds
on those certificate entries (note that nonnegative margins alone as in \cite{chen2021cutoff}
are insufficient).

The idea is to separate observations that are close to or on the wrong side of an adjusted pairwise classification boundary from those that are well separated from every competing cluster. For the former, the gap need not provide a useful bound on the corresponding entries of $\Zhat$, but their total contribution is bounded by the number of such observations. For the latter, we can use the gap because the corresponding off-diagonal entries of $\bB$ are bounded away from zero. Recall that $f_{k\ell,i}$ is the classification margin in \eqref{eq:intro-margin} and $g_{k\ell}$ is its average over $i\in G_k$.
Fix $0<\zeta<1$ and suppose $g_{k\ell}>0$ for every pair.
We distinguish observations according to whether all their
margins are at least a fraction $\zeta$ of the corresponding
averages. Define
\begin{equation}
 \mathcal B_k
 :=\{i\in G_k:\exists\ell\ne k,\ 
                    f_{k\ell,i}<\zeta g_{k\ell}\},
 \qquad
 \Nbad:=\sum_k|\mathcal B_k|,
 \qquad
 g_{\min}:=\min_{k<\ell}g_{k\ell}.
 \label{up-eq:bad-margins}
\end{equation}

For entries $\widehat Z_{ij}$ for which both observations $i$ and $j$ have sufficiently large margins, we obtain a lower bound on the corresponding entries of $\bB$. We control the other entries using the unit row sums of $\Zhat$.
\begin{lemma}[A bound on the off-diagonal block sum]\label{up-lem:mass}
If $\bW\succeq\bzero$ and $g_{\min}>0$, then for every $0<\zeta<1$,
every SDP optimizer satisfies
\begin{equation}
 \Coff(\Zhat)
 \le \Nbad+\frac{\budget}{\zeta^2g_{\min}}.
 \label{up-eq:mass-bound}
\end{equation}
\end{lemma}
\begin{proof}
Fix $k<\ell$, $i\in G_k\setminus\mathcal B_k$, and
$j\in G_\ell\setminus\mathcal B_\ell$.
By \eqref{up-eq:bad-margins} and the nonnegativity of the corrections,
\eqref{up-eq:corrected-marginal} gives
\[
 \frac{q_{k\ell,i}}{n_\ell}
 \ge \zeta g_{k\ell}+a_\ell,
 \qquad
 \frac{q_{\ell k,j}}{n_k}
 \ge \zeta g_{k\ell}+a_k.
\]
Here $a_k=\frac{\mathcal R_{\mathrm{rep},k}}{n_k}\ge0$ as in
\eqref{up-eq:marginal-total}. Since $g_{k\ell}>0$, the common
total $t_{k\ell}=n_kn_\ell(g_{k\ell}+a_k+a_\ell)$ is positive.
By \eqref{up-eq:rank-one-block},
\[
 B_{ij}
 \ge
 \frac{(\zeta g_{k\ell}+a_\ell)(\zeta g_{k\ell}+a_k)}
      {g_{k\ell}+a_k+a_\ell}
 \ge \zeta^2 g_{k\ell}.
\]
For the second inequality, subtract $\zeta^2g_{k\ell}$ times
the denominator from the numerator. The difference is
$\zeta(1-\zeta)g_{k\ell}(a_k+a_\ell)+a_ka_\ell\ge0$.

Let $C_{k\ell}^{\mathrm{good}}$ be the sum of $\widehat{Z}_{ij}$ over
$i\in G_k\setminus\mathcal B_k$ and $j\in G_\ell\setminus\mathcal B_\ell$.
Since $\bB$ and $\Zhat$ are
symmetric and entrywise nonnegative, \eqref{up-eq:repair-pays}
gives
\[
 2\zeta^2\sum_{k<\ell}g_{k\ell}C_{k\ell}^{\mathrm{good}}
 \le \lrangle{\bB}{\Zhat}
 \le 2\budget.
\]
The factor $2$ on the left counts both symmetric off-diagonal
blocks for each pair. Dividing by $2\zeta^2 g_{\min}$ yields
\[
 \sum_{k<\ell}C_{k\ell}^{\mathrm{good}}
 \le \frac{\budget}{\zeta^2 g_{\min}}.
\]

The remaining off-diagonal block sum is at most $\Nbad$: by symmetry, nonnegativity and the unit row sums of $\Zhat$,
\[
 \Coff(\Zhat)-\sum_{k<\ell}C_{k\ell}^{\mathrm{good}}
 \le \sum_k\sum_{i\in\mathcal B_k}\sum_{j\notin G_k}\widehat Z_{ij}
 \le \sum_k|\mathcal B_k|=\Nbad.
\]
This proves \eqref{up-eq:mass-bound}.
\end{proof}

The rounding bound in Lemma~\ref{up-lem:rounding} of the supplement converts off-diagonal block sum into label error. Together with Lemma~\ref{up-lem:mass}, it gives
\begin{corollary}[A deterministic bound on the misclassification error]
\label{up-cor:deterministic-error}
For the certificate of Lemma~\ref{up-lem:certificate},
if $\bW\succeq\bzero$ and $g_{\min}>0$, then
for every $0<\zeta<1$,
\begin{equation}
 \err(\widehat{\bz},\bz^\star)
 \le\frac{\Gamma_b}{n}
 \left(\Nbad+\frac{\budget}{\zeta^2g_{\min}}\right).
 \label{up-eq:deterministic-error}
\end{equation}
\end{corollary}

Here $\Gamma_b=32(1+\Ckm)R_b(1+R_b)$, with $R_b=\max_k n_k/n_{\min}$, and $\Gamma_b\le C(1+\Ckm)\Lambda^2$. The two terms in \eqref{up-eq:deterministic-error} have different roles. The first counts observations with $f_{k\ell,i}<\zeta g_{k\ell}$ for some $\ell\ne k$, and the second is proportional to $\budget=\{D(\bu)-P(\Zstar)\}/2$, which measures the magnitudes of negative margins. Taking $\zeta$ small makes the events counted by the first term close to the events of a negative margin. The price is the factor $\zeta^{-2}$ in the second term. We will choose $\zeta$ so that this factor does not affect the leading error exponent. Since both terms are sums over individual observations, their expectations can be bounded using only the marginal distributions of the margins, even though the SDP itself is a joint optimization problem over all observations.

\subsection{Conditional Gaussian Distributions of the Margins}\label{up-sec:margins}
In this subsection, we derive the probabilistic bounds needed for the deterministic error bound in Section~\ref{up-sec:deterministic}. We first obtain the Gaussian distribution of the margins conditional on the empirical cluster centers. We then control the standardized conditional means and bound the expected number of observations with small margins and the expected sum of the corrections. The same calculation gives a second moment bound used to establish dual feasibility. Conditioning on the empirical centers is important for capturing the contribution of center estimation to the error exponent.

Write $\Fmean:=\sigma(\overline{\bX}_1,\ldots,\overline{\bX}_K)$ and $\bP_k:=\bI_{n_k}-\frac{\be_k\be_k^\top}{n_k}$. The Gaussian residuals $\widetilde{\bvarepsilon}_i=\bX_i-\overline{\bX}_k$ for $i\in G_k$ are jointly independent of the empirical cluster means. For $i,j\in G_k$, their covariance is $\sigma^2(1\{i=j\}-\frac{1}{n_k})\bI_p$. Hence \eqref{up-eq:margin-decomposition} yields the following conditional law.
\begin{lemma}[Conditional Gaussian distribution of the margins]
\label{up-lem:margin-law}
Let $\lambda$ be deterministic. For every $k\ne\ell$,
the classification margin vector $\boldf_{k\ell}\in\R^{n_k}$
satisfies
\begin{equation}
 (\boldf_{k\ell}-g_{k\ell}\be_k)\mid\Fmean
 \sim N(\bzero,\sigma^2H_{k\ell}\bP_k).
 \label{up-eq:margin-law}
\end{equation}
If $n_{\min}\ge2$ and all $H_{k\ell}>0$, define the scalars
\[
\begin{aligned}
 v_{k\ell}^2
 :=\sigma^2H_{k\ell}\left(1-\frac{1}{n_k}\right),
 \quad 
 x_{k\ell}
 :=\frac{g_{k\ell}}{v_{k\ell}},\quad 
 x_{\min}
 :=\min_{k\ne\ell}x_{k\ell},
 \quad 
 v_{\max}
 :=\max_{k\ne\ell}v_{k\ell}.
\end{aligned}
\]
Then, for every $i\in G_k$,
\begin{equation}
 f_{k\ell,i}\mid\Fmean
 \sim N(g_{k\ell},v_{k\ell}^2).
 \label{up-eq:scalar-margin-law}
\end{equation}
\end{lemma}

The proof is given in Section~\ref{up-sec:margin-law} of the supplement. In particular, the conditional variance of $f_{k\ell,i}$ depends on the estimated center difference through $H_{k\ell}$. To see why the conditional mean divided by the conditional standard deviation is close to $\rho_{k\ell}$, note that
\[
 \E H_{k\ell}=\Delta_{k\ell}^2+\frac{2p\sigma^2}{m_{k\ell}},\qquad
 \E g_{k\ell}=\frac{\Delta_{k\ell}^2}{2}+\frac{p\sigma^2-\lambda}{m_{k\ell}}.
\]
The choice $\lambda=p\sigma^2$ cancels the mean noise contribution to $g_{k\ell}$. We add a small positive shift to ensure positive semidefiniteness, taking $\lambda=p\sigma^2+\delta m_{\min}\Delta_{\min}^2$, with $\delta$ chosen below. Put $\tup=\rho_*^2$ and let $\Emean$ be the simultaneous center concentration event defined in Section~\ref{up-sec:standardized-margins} of the supplement. Lemma~\ref{up-lem:mean-event} there shows that $\Prob(\Emean^c)\le CK^2e^{-\tup}$ and, uniformly over pairs, on $\Emean$,
\[
 (1-\eta_n)\rho_{k\ell}\le x_{k\ell}\le (1+\eta_n)\rho_{k\ell},\qquad
 \eta_n=C_L(\delta+m_{\min}^{-1/2}),
\]
provided $\delta+m_{\min}^{-1/2}$ is sufficiently small. This explains the harmonic-size term in the exponent. With known centers, the margin has mean $\frac{\Delta_{k\ell}^2}{2}$ and variance $\sigma^2\Delta_{k\ell}^2$. Here, after the adjustment by $\frac{\lambda}{m_{k\ell}}$, the mean is still close to $\frac{\Delta_{k\ell}^2}{2}$, whereas the leading conditional variance is $\sigma^2(\Delta_{k\ell}^2+\frac{2p\sigma^2}{m_{k\ell}})$. Their ratio (mean divided by standard deviation) is therefore close to $\rho_{k\ell}$. 
For $x_{k\ell}>0$, the conditional bounds on
$\Prob(f_{k\ell,i}<0\mid\Fmean)$ and
$\E[(-f_{k\ell,i})_+\mid\Fmean]$ share the exponential factor
$e^{-x_{k\ell}^2/2}$, with an additional factor $v_{k\ell}$
in the second bound. For $\delta=o(1)$, the preceding estimate
gives $-\frac{x_{k\ell}^2}{2}=-\frac{1}{2}(1+o(1))\rho_{k\ell}^2$ on $\Emean$.
When the contribution from estimating the centers is negligible,
we thus recover the known-center exponent
$-\frac{\Delta_{k\ell}^2}{8\sigma^2}$.

The deterministic error bound requires only the probability that a margin falls below $\zeta g_{k\ell}$ and the first moment of its negative part. By a union bound over competing clusters and the conditional Gaussian law, we obtain the following bounds.
\begin{lemma} \label{up-lem:conditional-moments}
Assume $n_{\min}\ge2$. For empirical cluster means with $g_{\min}>0$
and $H_{k\ell}>0$ for every $k\ne\ell$, the following bounds hold
conditional on $\Fmean$ for $0<\zeta<1$:
\begin{align}
 \E[\Nbad\mid\Fmean]
 &\le n(K-1)e^{-(1-\zeta)^2x_{\min}^2/2},
 \label{up-eq:count-moment}\\
 \E[\budget\mid\Fmean]
 &\le n(K-1)v_{\max}e^{-x_{\min}^2/2}.
 \label{up-eq:first-moment}
\end{align}
\end{lemma}

The first inequality follows by summing the probabilities $\Prob(f_{k\ell,i}<\zeta g_{k\ell}\mid\Fmean)$; the second follows from $h_{k,i}\le\sum_{\ell\ne k}(-f_{k\ell,i})_+$ and the Gaussian positive-part moment bound in Lemma~\ref{up-lem:scalar-tail}. Details, including a second moment bound used for dual feasibility, are given in Section~\ref{up-sec:repair-moments}.

\subsection{Dual Feasibility}\label{up-sec:psd}
In this subsection, we establish positive semidefiniteness of the dual slack matrix with sufficiently high probability. We first derive a deterministic sufficient condition in terms of two operator norms. We then choose $\lambda$ so that this condition holds while preserving the leading term of the standardized margins.

There is a trade-off in choosing $\lambda$: increasing it makes positive semidefiniteness easier to establish for the noise term, but decreases the classification margins in \eqref{up-eq:margin-decomposition}. To preserve the sharp exponent, we therefore seek a value close enough to $p\sigma^2$ while still ensuring dual feasibility with sufficiently high probability. The choice of diagonal blocks in \eqref{up-eq:diagonal-repair} is particularly useful here. The diagonal correction has no effect on the orthogonal complement of the cluster indicators by \eqref{up-eq:repair-invisible}. On this subspace, the center terms in the data matrix also vanish. To control the remaining off-diagonal terms, write $\bE=(\bvarepsilon_1,\ldots,\bvarepsilon_n)$ and define the symmetric $K\times K$ matrix
\begin{equation}
 M_{kk}:=0,\qquad
 M_{k\ell}:=
 \frac{\norm{\bP_k\bq_{k\ell}}\,\norm{\bP_\ell \bq_{\ell k}}}{t_{k\ell}}
 \quad(k\ne\ell).
 \label{up-eq:interaction-matrix}
\end{equation}
The entries of $\bM$ bound the contributions of the off-diagonal blocks of $\bB$ to the quadratic form of $\bW$ on the orthogonal complement of the cluster indicator vectors. This reduces the positive semidefiniteness condition to a bound on the operator norms of $\bM$ and the noise matrix $\bE$.
\begin{lemma}[A sufficient condition for dual feasibility]\label{up-lem:psd-criterion}
For the construction of Lemma~\ref{up-lem:certificate}, if all $t_{k\ell}>0$ and
\begin{equation}
 \lambda\ge\norm{\bE}_{\op}^2+\norm{\bM}_{\op},
 \label{up-eq:psd-criterion}
\end{equation}
then $\bW\succeq\bzero$.
\end{lemma}
\begin{proof}
Let
\[
 \Gamma:=\{\bv=(\bv_1,\ldots,\bv_K):\be_k^\top \bv_k=0\text{ for every }k\}.
\]
The kernel condition and symmetry of $\bW$ imply that its quadratic form on
$\R^n$ is determined by its restriction to $\Gamma$. For $\bv\in\Gamma$,
\[
 \bX\bv=\sum_k\bmu_k(\be_k^\top \bv_k)+\bE\bv=\bE\bv,\qquad
 \bone_n^\top \bv=0,\qquad \bv_k^\top \bC_k\bv_k=0.
\]
Therefore
\begin{equation}
 \bv^\top \bW\bv
 =\lambda\norm{\bv}^2-\norm{\bE\bv}^2
 -2\sum_{k<\ell}
   \frac{(\bv_k^\top \bq_{k\ell})(\bv_\ell^\top \bq_{\ell k})}{t_{k\ell}}.
 \label{up-eq:quadratic-form}
\end{equation}
In each factor, $\bq_{k\ell}$ can be replaced by $\bP_k\bq_{k\ell}$.
For $x_k:=\norm{\bv_k}$, the absolute value of the last term is at most
\[
 2\sum_{k<\ell}M_{k\ell}x_kx_\ell
 =\bx^\top \bM\bx\le\norm{\bM}_{\op}\norm{\bv}^2.
\]
Also $\norm{\bE\bv}^2\le\norm{\bE}_{\op}^2\norm{\bv}^2$.
Condition~\eqref{up-eq:psd-criterion} makes \eqref{up-eq:quadratic-form} nonnegative.
\end{proof}

Thus we need only bound the operator norms of $\bM$ and $\bE$. Define
\[
 \epsproof=\frac{\Lambda}{\rho_*^2}+\frac{K}{m_{\min}}=o(1).
\]
The estimates in Section~\ref{up-app:feasibility} of the supplement show that, for each fixed sufficiently small deterministic $\delta$, there is an event $\Egood(\delta)\subseteq\Emean$ with probability at least $1-CK^2e^{-\tup}$, on which
\[
 \frac{\norm{\bM}_{\op}}{m_{\min}\Delta_{\min}^2}\le C_L\epsproof,\qquad
 \frac{\norm{\bE}_{\op}^2-p\sigma^2}{m_{\min}\Delta_{\min}^2}\le C_L(\sqrt{\epsproof}+\epsproof).
\]
The first estimate controls the contributions of both the corrections and the original margins to the operator norm of $\bM$. Since $\epsproof\to0$, we can choose a shift that covers both estimates without changing the leading standardized margins. Take
\begin{equation}
 \delta:=\epsproof^{1/4},
 \qquad
 \lambda=p\sigma^2+m_{\min}\Delta_{\min}^2\epsproof^{1/4}.
 \label{up-eq:proof-parameters}
\end{equation}
This choice depends only on the population parameters. Since
$\epsproof^{1/4}\to0$ and
$\frac{\sqrt{\epsproof}+\epsproof}{\epsproof^{1/4}}
 =\epsproof^{1/4}+\epsproof^{3/4}\to0$,
it gives the required slack. Also $\frac{1}{m_{\min}}\le\frac{\epsproof}{2}$ because
$K\ge2$, so $\delta+m_{\min}^{-1/2}\to0$ and the choice is in the
range of Lemma~\ref{up-lem:mean-event} for sufficiently large $n$.
In particular, its quantitative error bound yields
\begin{equation}
 \eta_n=C_L(\delta+m_{\min}^{-1/2})\le C'_L\epsproof^{1/4}
 \label{up-eq:specialized-margin-error}
\end{equation}
The preceding estimates and Lemma~\ref{up-lem:psd-criterion} then yield the following conclusion.
\begin{proposition}[Dual feasibility on $\Egood(\delta)$]
\label{up-prop:feasibility}
For the deterministic choice \eqref{up-eq:proof-parameters},
the certificate satisfies $\bW\succeq\bzero$ on the corresponding event
$\Egood(\delta)$ for all sufficiently large $n$.
\end{proposition}

\subsection{Completion of the Proof}\label{up-sec:expectation}
We complete the proof of Theorem~\ref{thm:upper} by combining the deterministic error bound with the conditional Gaussian tail and moment estimates on the event of dual feasibility. We control the contribution of its complement using the probability bound in Section~\ref{up-sec:psd}.

\begin{proof}[Completion of the proof of Theorem~\ref{thm:upper}]\label{up-prf:main-completion}
We set $\zeta:=\tup^{-1}\in(0,1)$ for sufficiently large $n$, where
$\tup=\rho_*^2$ as in \eqref{up-eq:concentration-level}. This choice makes the margin threshold sufficiently close to zero to retain the leading constant in the exponent of the Gaussian tail probability, while keeping the factor $\zeta^{-2}$ in \eqref{up-eq:deterministic-error} polynomial in $\rho_*$.
In this proof $\Egood$ denotes $\Egood(\delta)$ for the deterministic
choice \eqref{up-eq:proof-parameters}, and $\xlower$ is evaluated
at the same choice.
By Proposition~\ref{up-prop:feasibility}, we may apply
\eqref{up-eq:deterministic-error} on $\Egood$.
On $\Emean$, we have $x_{\min}\ge\xlower=(1-\eta_n)\sqrt{\tup}$
by \eqref{up-eq:x-lower}, and
$\frac{v_{\max}}{g_{\min}}\le \frac{C_L}{\sqrt{\tup}}$
by \eqref{up-eq:mean-rough-bounds}. Substituting these bounds
into \eqref{up-eq:count-moment} and \eqref{up-eq:first-moment}
gives, on $\Emean$,
\begin{align}
 \frac{1}{n}\E[\Nbad\mid\Fmean]
 &\le (K-1)\exp\left(-\frac{(1-\tup^{-1})^2\xlower^2}{2}\right),
 \label{up-eq:expected-count}\\
 \frac{\E[\budget\mid\Fmean]}{n\zeta^2g_{\min}}
 &\le C_L(K-1)\tup^{3/2}e^{-\xlower^2/2}.
 \label{up-eq:expected-linear}
\end{align}
In both estimates the factor $n$ from summing over observations
cancels against the normalization in \eqref{up-eq:deterministic-error}.
The remaining factor in the bound for the expected sum of the corrections satisfies
$\frac{v_{\max}}{g_{\min}\zeta^2}\le C_L\tup^{3/2}$.

Since $\Egood\subseteq\Emean$ and $\Emean$ is $\Fmean$-measurable,
we can integrate the conditional bounds using the indicator of
$\Emean$. For example, with $\frac{1_{\Emean}}{g_{\min}}$ defined
as zero outside $\Emean$, nonnegativity of $\budget$ gives
\[
 \E\!\left[\frac{1_{\Egood}\budget}{g_{\min}}\right]
 \le
 \E\!\left[\frac{1_{\Emean}}{g_{\min}}\,
            \E[\budget\mid\Fmean]\right],
\]
where the integrand on the left is also defined as zero outside
$\Egood$. The same argument applies to $\Nbad$ without the denominator.
Thus the conditional Gaussian estimates use only $\Fmean$.
Combining \eqref{up-eq:expected-count} and \eqref{up-eq:expected-linear},
and using $\err\le1$ on $\Egood^c$ with \eqref{up-eq:full-event},
gives the quantitative bound
\begin{align}
 \E\err(\widehat{\bz},\bz^\star)
 &\le C_L\Gamma_b(K-1)(1+\tup^{3/2})
       \exp\left(-\frac{(1-\tup^{-1})^2\xlower^2}{2}\right)
       +CK^2e^{-\tup}.
 \label{up-eq:explicit-risk}
\end{align}

To absorb the prefactors, use $\Lambda=o(\tup)$,
$K\le2\Lambda$ and $\Gamma_b\le C(1+\Ckm)\Lambda^2$.
For all sufficiently large $n$, $\Lambda\le\tup$ and $\tup\ge2$.
The first prefactor is then bounded by a constant times $\tup^{9/2}$
and the second by $C\tup^2$. The constants depend only on $L$
and the fixed rounding factor. By \eqref{up-eq:specialized-margin-error},
$\eta_n\le C'_L\epsproof^{1/4}$, and $\xlower=(1-\eta_n)\sqrt{\tup}$, so
\[
 (1-\tup^{-1})^2\xlower^2
 \ge \tup\left(1-C_L(\epsproof^{1/4}+\tup^{-1})\right)
\]
when $\epsproof$ is sufficiently small. Absorbing the two
prefactors and the factor from summing the terms yields
\[
 \E\err(\widehat{\bz},\bz^\star)
 \le
 \exp\left(-\frac{\tup}{2}
     +C_{L,\Ckm}\bigl(\tup\epsproof^{1/4}+\log\tup\bigr)\right).
\]
The error in the exponent is $o(\tup)$ under
\eqref{up-eq:main-assumptions}, proving \eqref{up-eq:main-result}.
\end{proof}

\section{Proof of Theorem~\ref{thm:lower}}
\label{sec:lower-proof}

In this section, we prove the minimax lower bound in Theorem~\ref{thm:lower}. The main difficulty is to account for the uncertainty in estimating cluster centers while retaining
the sharp constant in the error exponent.

First, in Section~\ref{low-sec:reduction}, we reduce the minimax clustering risk to the Bayes error of predicting one unobserved label with all other labels revealed. Second, in Section~\ref{low-sec:centers}, we construct priors that concentrate the uncertainty in the two smallest clusters and satisfy the size and separation constraints with sufficiently high probability. We use fixed centers in low dimensions and a Gaussian prior on the center difference in high dimensions. Third, in Section~\ref{low-sec:oracle}, we analyze the resulting testing problem. The weighted centering of the two components gives the desired
dependence on the harmonic cluster size. Under the Gaussian prior,
it also leads to different posterior predictive variances when
$\nu_1\ne\nu_2$. We derive a testing lower bound that controls the contribution of this variance difference. Finally, in Section~\ref{low-sec:finish}, we combine the testing bound with the bounds on the prior probability of violating the parameter constraints to obtain the desired exponent. The supporting calculations are given in Section~\ref{app:lower} of the supplement.

Constants $C_{R_\nu}$ depend only on the fixed size-ratio
bound $R_\nu$ and may change from line to line.
The lower bound construction concentrates the uncertainty
in the labels of clusters $1$ and $2$, which have the two
smallest given sizes. Recall that $N=\nu_1+\nu_2$, and put
\(
 \omega:=\frac{\nu_1}{N},
 ~
 c_\nu:=\frac1{1+R_\nu}.
\)
In this notation, $\rho^2$ in \eqref{low-eq:profile-rho} reads
\[
 \rho^2
 =
 \frac{\Delta^4}
 {4\sigma^2\bigl(\Delta^2+\frac{\sigma^2p}{N\omega(1-\omega)}\bigr)}.
\]

\subsection{Reduction to a Single-Label Testing Problem}\label{low-sec:reduction}
In this subsection, we reduce clustering loss, which is defined up to a permutation of the labels, to the error of predicting a single label. We first specify the distribution of the labels under the prior, then introduce the oracle information and account for the permutation and parameter class constraints. Revealing all but one label isolates the difficulty of classifying an observation when the centers are unknown: even with the cluster memberships of the other observations available, the centers must still be estimated from noisy data. This is the lower bound counterpart of the conditional margin calculation in Section~\ref{up-sec:margins}.

We fix $[N]$ as the active set and draw independent $B_1,\ldots,B_N\sim\mathrm{Bernoulli}(\omega)$, with label 1 when $B_i=1$
and label 2 otherwise. For each $k\ge3$, we fix a disjoint set of observations of size $\nu_k$ outside $[N]$. Thus, we have \(n_1=\sum_{i=1}^N B_i,~ n_2=N-n_1,~
 n_k=\nu_k~(k\ge3).\)
The unrestricted prior $\Piraw$ draws centers independently of these labels and
then draws observations from \eqref{eq:model}. The Gaussian mixtures drawn from this prior need not satisfy the parameter class restrictions in \eqref{low-eq:separation-class}.

Then we choose $I$ independently and uniformly from $[N]$.
Consider the problem of predicting $B_I$ from the
oracle information
\[
 \mathcal O:=(I,(\bX_j)_{j=1}^n,(z_j)_{j\ne I}).
\]
Thus the oracle observes all the data and all labels
except the label of observation $I$.
It knows the prior distribution, including any centers
chosen deterministically. When centers are drawn at
random, their realized values are not revealed.
The actual counts $n_1,n_2$ are also unknown (indeed,
knowing either count together with the revealed labels
would determine $B_I$). 

To restrict the prior to $\Theta_{\mathrm{sep}}$,
we impose the cluster-size and separation constraints
through two events. Define the center-only event
\[
 \Acenter:=\bigl\{\Delta\le\norm{\bmu_k-\bmu_\ell}\le L\Delta
                 \text{ for all }1\le k<\ell\le K\bigr\},
\]
and further
define the size-only event $\Asize$ and the joint event $\Avalid$ by
\[
 \Asize:=\{|n_1-\nu_1|\le h\},
 \qquad
 \Avalid:=\Asize\cap\Acenter.
\]
Since $n_1+n_2=N=\nu_1+\nu_2$ and the remaining
memberships are fixed, we have
\(n_2-\nu_2=-(n_1-\nu_1),
 ~
 n_k=\nu_k~(\forall k\ge3).\)
Thus $\Asize$ ensures $|n_k-\nu_k|\le h$ for every
$k$, and $\Avalid$ ensures all the constraints
defining $\Theta_{\mathrm{sep}}$. 

Whenever $\Piraw(\Avalid)>0$, define $\Pivalid:=\Piraw(\,\cdot\mid\Avalid)$
and the two optimal test errors by
\begin{align}
 \qraw&:=\inf_\psi\Prob_{\Piraw}\{\psi(\mathcal O)\ne B_I\},
 \label{low-eq:raw-oracle-risk}\\
 \qvalid&:=\inf_\psi\Prob_{\Piraw}
             \{\psi(\mathcal O)\ne B_I\mid\Avalid\}.\notag
\end{align} 
Under $\Piraw$,
we have \(
 \Prob_{\Piraw}\!\left(
 B_I=1 \,\middle|\, I,(\bX_j,z_j)_{j\ne I}
 \right)=\omega.
\)

To compare the oracle error with the permutation-invariant clustering risk, the oracle aligns the estimated labels with the true names using only the revealed labels. This alignment cannot depend on the unobserved label. Lemmas~\ref{low-lem:alignment} and~\ref{low-lem:restriction} in Section~\ref{low-app:reduction} of the supplement establish the following reduction.
\begin{proposition}\label{low-prop:master}
Assume \eqref{low-eq:profile}, $\nu_{\min}>4$, and $0<h\le \frac{\nu_{\min}}{2}$.
If $\Piraw(\Avalid)>0$ and $\Pivalid$ is supported on a class $\Theta$
with the given count windows, then
\[
 \mathcal R^*(\Theta)\ge\frac{2}{17R_\nu K}\qvalid
 \ge\frac{2}{17R_\nu K}
         [\qraw-\Piraw(\Avalid^c)]_+.
\]
\end{proposition}

The first inequality follows by bounding the worst-case risk from below by the Bayes risk under $\Pivalid$ and applying the observable alignment bound. The second follows by comparing testing risks under the original and restricted priors. Moreover, Hoeffding's inequality gives
\[
 \Piraw(\Asize^c)\le 2e^{-2h^2/N}.
\]
It remains to construct a prior on the centers for which $\qraw$ has the desired exponent and $\Piraw(\Acenter^c)$ is sufficiently small.

\subsection{Admissible Priors}\label{low-sec:centers}
We construct priors for two dimension ranges. In low dimensions, fixed centers suffice because the contribution of center estimation to the effective signal is negligible. In high dimensions, we use a Gaussian prior on the difference between the two centers of the smallest clusters, with the remaining centers fixed. We also bound the probability that the size and separation constraints fail under these priors.

Write $\epsilon:=N^{-1/8}$ and assume $K\le\rho^2$.
For $p\le\sqrt N\,\rho^2$,
$\frac{\Delta^2}{\sigma^2}\ge4\rho^2$ implies
\begin{equation}
 \frac{\sigma^2p}{N\omega(1-\omega)\Delta^2}
 \le\frac1{4c_\nu(1-c_\nu)\sqrt N}
 \qquad(p\le\sqrt N\,\rho^2).
 \label{low-eq:profile-low-dimension}
\end{equation}
For $p>\sqrt N\,\rho^2$, taking $d:=p-K+2$ gives
\begin{equation}
 \frac{p-d}{p}=\frac{K-2}{p}\le N^{-1/2},\qquad
 d\ge \frac{p}{2}>\frac12\sqrt N\,\rho^2
 \qquad(p>\sqrt N\,\rho^2)
 \label{low-eq:profile-dimension-budget}
\end{equation}
for sufficiently large $N$. Thus $d\ge1$ and the nuisance coordinates
exist in this case. 

\noindent {\bf Fixed centers in low dimensions.}  
Since $\Theta_{\mathrm{sep}}\ne\varnothing$, there exist
centers $\widetilde{\bmu}_1,\ldots,\widetilde{\bmu}_K\in\R^p$
whose pairwise distances lie in $[\Delta,L\Delta]$.
We relabel these centers so that
$\widetilde{\bmu}_1,\widetilde{\bmu}_2$ form a closest pair,
and set $\widetilde\Delta:=\norm{\widetilde{\bmu}_1-\widetilde{\bmu}_2}$ and
$\bmu_k:=(\Delta/\widetilde\Delta)\widetilde{\bmu}_k$ for $k\in[K]$.
The rescaled centers satisfy $\norm{\bmu_1-\bmu_2}=\Delta$ and
$\Delta\le\norm{\bmu_k-\bmu_\ell}\le L\Delta$ for all $k<\ell$.
Indeed, the smallest distance becomes $\Delta$, and
the largest remains at most $L\Delta$ because
$\Delta/\tilde{\Delta}\le1$.
Under fixed centers, conditional on $I=i$, all other observations and labels are independent of $(B_i,\bX_i)$. Thus the oracle tests two Gaussian distributions with known centers separated by $D=\Delta$. The equal-variance case of Lemma~\ref{low-lem:overlap} gives $\qraw\ge c_\nu e^{-r_D^2/2-r_D}$, where $r_D=\frac{D}{2\sigma}$. By \eqref{low-eq:profile-low-dimension}, $r_D^2/\rho^2\le 1+C_{R_\nu}N^{-1/2}$, and hence
\begin{equation}
 \qraw\ge Q_N:=
 c_\nu\exp\left(-\frac{\rho^2}{2}
       -C_{R_\nu}(N^{-1/8}\rho^2+\rho)\right),
 \qquad \Piraw(\Acenter^c)=0.
 \label{low-eq:profile-QN}
\end{equation}
This argument also covers $p<K-1$ whenever $\Theta_{\mathrm{sep}}$ is nonempty.

\noindent {\bf A weighted Gaussian prior in high dimensions.}
We now consider $p>\sqrt N\,\rho^2$, where we will put
a Gaussian prior on the difference between the first
two centers. With $d=p-K+2$, we write
$\R^p=\R^d\oplus\R^{K-2}$ and set
\begin{equation}
 \bmu_1:=((1-\omega)\btheta,\bzero),
 \qquad
 \bmu_2:=(-\omega\btheta,\bzero),
 \qquad
 \bmu_j:=(\bzero,\bv_j)\quad(j\ge3),
 \label{low-eq:weighted-centers}
\end{equation}
where $\btheta\in\R^d$ is random and
$\bv_3,\ldots,\bv_K\in\R^{K-2}$ are fixed.
Thus the first two centers vary in the first $d$
coordinates, while the remaining centers lie in the
orthogonal coordinate subspace.
The first two centers have weighted mean zero, since their label probabilities are $\omega$ and $1-\omega$. Choose the nuisance centers using Lemma~\ref{low-lem:separation-geometry} in the supplement and let
\begin{equation}
 \epsilon:=N^{-1/8},\qquad
 \tau^2:=\frac{\Delta^2(1+\epsilon)^2}{d},\qquad
 \btheta\sim N(\bzero,\tau^2\bI_d),
 \label{low-eq:profile-radial-prior}
\end{equation}
independently of the labels. Since $\epsilon=N^{-1/8}\to0$,
Lemma~\ref{low-lem:separation-geometry} gives, for all sufficiently large $N$,
\begin{equation}
 \{\Delta\le\|\btheta\|\le(1+2\epsilon)\Delta\}\subseteq\Acenter.
 \label{low-eq:profile-center-event}
\end{equation}
The chi-square concentration calculation in Section~\ref{low-app:center-prior-proof} gives
\[
 \Piraw(\Acenter^c)\le2e^{-d\epsilon^2/8}
 \le2e^{-N^{1/4}\rho^2/16}.
\]
Under the unrestricted prior, the first $d$ coordinates of the active observations follow the model \eqref{low-eq:weighted-model} below. The remaining coordinates and the observations outside $[N]$ are independent of these active data and labels. Consequently the full oracle has the same error probability as the oracle based on the active data alone. We next analyze this testing problem.

\subsection{Testing with Unequal Predictive Variances}\label{low-sec:oracle}
In this subsection, we derive the sharp testing lower bound for the Gaussian prior constructed above. We first compute the posterior distribution of the center difference and the predictive distributions under the two labels. We then establish a testing inequality for Gaussian distributions with unequal variances and use it to obtain the desired exponent after averaging over the oracle information.

For this auxiliary calculation take $d\ge1$, $\tau>0$, and
$c\le\omega\le1-c$, with fixed $c\in\bigl(0,\frac{1}{2}\bigr]$, and consider
\begin{equation}
 \bY_j=(B_j-\omega)\btheta+\bxi_j,\qquad
 \btheta\sim N(\bzero,\tau^2 \bI_d),\qquad
 \bxi_j\stackrel{\mathrm{iid}}\sim N(\bzero,\sigma^2 \bI_d).
 \label{low-eq:weighted-model}
\end{equation}
The labels $B_j\stackrel{\mathrm{iid}}\sim\mathrm{Bernoulli}(\omega)$,
the random vector $\btheta$, and the noises are independent under
$\Piraw$. The centering in \eqref{low-eq:weighted-model} is chosen to make the center difference difficult to estimate even with the labels revealed. To see why, consider centers $(1-a)\btheta$ and $-a\btheta$ for a fixed scalar $a$. The expected information about $\btheta$ in an observation with its label revealed is $\E[(B_j-a)^2]\bI_d/\sigma^2$, which is minimized at $a=\omega$. This gives the two centers in \eqref{low-eq:weighted-model}, whose weighted mean is zero. The expected contribution of each observation with a revealed label to the posterior precision of $\btheta$ is then $\omega(1-\omega)/\sigma^2$. Since $N\omega(1-\omega)=(1/\nu_1+1/\nu_2)^{-1}$, this centering gives the desired harmonic cluster size dependence. Fix $i\in[N]$. Here $\qraw$ is the minimum error for
predicting $B_i$ given $(\bY_j)_{j=1}^N$ and the revealed labels
$(B_j)_{j\ne i}$. Section~\ref{low-sec:centers} relates this error
to \eqref{low-eq:raw-oracle-risk}. Define
\begin{equation}
 J_i:=\sum_{j\ne i}(B_j-\omega)^2,\qquad
 \bT_i:=\sum_{j\ne i}(B_j-\omega)\bY_j,\qquad
 \mathcal T_i:=\sigma((B_j,\bY_j):j\ne i).
 \label{low-eq:weighted-statistics}
\end{equation} 
By Gaussian conjugacy,
\begin{equation}
 \btheta\mid\mathcal T_i\sim N(\widehat{\btheta}_i,v_{J_i}\bI_d),
 \qquad
 v_J:=\frac{\sigma^2\tau^2}{\sigma^2+\tau^2J},
 \qquad
 \widehat{\btheta}_i:=\frac{v_{J_i}}{\sigma^2}\bT_i.
 \label{low-eq:weighted-posterior}
\end{equation}
Section~\ref{low-app:gaussian-details} gives the explicit completed-square
identity and normalization.
Since the unobserved label $B_i$ is independent of $(\btheta,\mathcal T_i)$, the posterior distribution of $\btheta$ is the same under either label. The two posterior predictive distributions are therefore
\begin{align*}
 \bY_i\mid\mathcal T_i,B_i=1
 &\sim N((1-\omega)\widehat{\btheta}_i,s_+^2\bI_d),
 &s_+^2&:=\sigma^2+(1-\omega)^2v_{J_i},
 \\
 \bY_i\mid\mathcal T_i,B_i=0
 &\sim N(-\omega\widehat{\btheta}_i,s_-^2\bI_d),
 &s_-^2&:=\sigma^2+\omega^2v_{J_i}.
\end{align*}
In particular, their variances differ whenever $\omega\ne1/2$. Write $\bB_{-i}:=(B_j)_{j\ne i}$. For the posterior mean, the conditional second-moment identity is
\begin{equation}
 \E\bigg[\frac{\|\widehat{\btheta}_i\|^2}{4\sigma^2}
                  \,\bigg|\,\bB_{-i}\bigg]
 =F(J_i),\qquad
 F(J):=\frac{d\tau^4J}{4\sigma^2(\sigma^2+\tau^2J)}.
 \label{low-eq:weighted-energy}
\end{equation}
Section~\ref{low-app:gaussian-details} gives the detailed derivation of this identity. The factor $\tau^2 J/(\sigma^2+\tau^2J)$ in $F(J)$ is the fraction of the prior variance of the center difference explained by its posterior mean given the revealed labels. If the centers were known, the corresponding squared signal would have expectation $\frac{d\tau^2}{4\sigma^2}$. Uncertainty about the centers reduces the separation between the two predictive means, and this reduction is reflected in $F(J)$.
The conditional Bayes error is the integral of $\min\{\omega f_1,(1-\omega)f_0\}$, where $f_1,f_0$ denote the two predictive densities. Even if the relative difference between the predictive variances is small, its contribution to the log-likelihood ratio accumulates over the $d$ coordinates. The following lemma separates the contribution of the mean difference from that of the variance difference, allowing us to show that the latter is negligible at the scale of the desired error exponent.
\begin{lemma}[Overlap of spherical Gaussian laws]\label{low-lem:overlap}
Let $f_1,f_0$ be the densities of $N(\ba_1,s_+^2\bI_d)$ and
$N(\ba_0,s_-^2\bI_d)$, where $s_+^2,s_-^2\ge\sigma^2>0$, and suppose
$c\le\omega\le1-c$. Put
\[
 A:=s_+^2+s_-^2,\qquad
 e:=\frac{s_+^2-s_-^2}{A},\qquad
 U:=\frac{\|\ba_1-\ba_0\|^2}{4\sigma^2}.
\]
If $|e|\le\frac{1}{2}$, the optimal weighted testing error satisfies
\begin{equation}
 \int\min\{\omega f_1,(1-\omega)f_0\}
 \ge c\exp\left(
 -\left(\frac12+|e|\right)U-de^2-\sqrt U-\sqrt{de^2}\right).
 \label{low-eq:overlap-bound}
\end{equation}
\end{lemma}
\begin{proof}
For two Gaussian distributions with equal variances, the region near the midpoint of their means determines the leading testing exponent. We use a change of measure based on the geometric mean of the two densities, which is centered at this midpoint in the equal-variance case. Under this measure, the affinity determines the main exponential term, while fluctuations of the log-likelihood ratio determine the remaining terms. Set
$H:=\int\sqrt{f_1f_0}$, $dQ:=H^{-1}\sqrt{f_1f_0}\,d\bx$, and
$L(\bx):=\log(f_1(\bx)/f_0(\bx))$. Then
\[
 \int\min\{\omega f_1,(1-\omega)f_0\}
 \ge cH\E_Q e^{-|L|/2}
 \ge c\exp\{\log H-\tfrac12\E_Q|L|\}.
\]
For the two Gaussian densities, direct integration gives
\[
 -\log H=\frac{\|\ba_1-\ba_0\|^2}{4A}-\frac d4\log(1-e^2).
\]
Thus the variance discrepancy contributes a term of order $de^2$ to the negative log affinity. The first two moments of $L$ under $Q$ can also be computed explicitly; bounding $\E_Q|L|$ by these moments yields \eqref{low-eq:overlap-bound}. The details are given in Section~\ref{low-app:overlap-proof}.
\end{proof} 

In \eqref{low-eq:overlap-bound}, the term $de^2$ is the accumulated contribution of unequal variances. Even if $|e|$ is small, it cannot be discarded solely on that basis when the dimension grows. The following proposition shows that this term is of smaller order than the effective signal in our weighted-center construction.
\begin{proposition}[Lower bound for the error of predicting $B_i$]
\label{low-prop:weighted-oracle}
In \eqref{low-eq:weighted-model}, let
\begin{equation}
 \bar J:=(N-1)\omega(1-\omega),\qquad
 r_{\mathrm{pr}}^2
 :=\frac{d\tau^4\bar J}{4\sigma^2(\sigma^2+\tau^2\bar J)}
 =\frac{(d\tau^2)^2}
 {4\sigma^2\bigl(d\tau^2+\frac{\sigma^2d}{\bar J}\bigr)}.
 \label{low-eq:weighted-prior-signal}
\end{equation}
If $N\ge2$ and $c^2(N-1)\ge1$, then the minimum probability
of incorrectly predicting $B_i$ satisfies
\begin{equation}
 \qraw\ge c\exp\left(
 -\left(\frac12+\frac3{c^2N}\right)r_{\mathrm{pr}}^2
 -2r_{\mathrm{pr}}\right).
 \label{low-eq:weighted-oracle-bound}
\end{equation}
\end{proposition}
\begin{proof}
Condition on $\mathcal T_i$ and apply Lemma~\ref{low-lem:overlap} to the predictive densities. Their mean difference is $\widehat{\btheta}_i$.
Given the revealed labels, $J:=J_i$ and
\(
 e_J:=\frac{(1-2\omega)v_J}
 {2\sigma^2+\{(1-\omega)^2+\omega^2\}v_J}
\)
are fixed. Each summand in $J$ is at least $c^2$, so
\[
 J\ge c^2(N-1)\ge1,\qquad
 |e_J|\le\frac{v_J}{2\sigma^2}\le\frac1{2J},\qquad
 de_J^2\le\frac{d\tau^4}{4(\sigma^2+\tau^2J)^2}
          \le\frac{F(J)}J.
\]
The last inequality bounds the contribution of the unequal variances relative to the effective signal, uniformly in $d$. 

Set $U:=\frac{\|\widehat{\btheta}_i\|^2}{4\sigma^2}$. Conditional on the revealed labels $\bB_{-i}$,
Jensen's inequality for the convex exponential and
$\E[\sqrt U\mid \bB_{-i}]\le\sqrt{F(J)}$ yield
\begin{align}
 &\E\left[\int\min\{\omega f_1,(1-\omega)f_0\}
                    \,\middle|\,\bB_{-i}\right]\notag\\
 &\quad\ge c\exp\left(
 -\left(\frac12+\frac3{2J}\right)F(J)
 -\left(1+\frac1{\sqrt J}\right)\sqrt{F(J)}\right)\notag\\
 &\quad\ge c\exp\left(
 -\left(\frac12+\frac3{c^2N}\right)F(J)-2\sqrt{F(J)}\right).
 \label{low-eq:weighted-conditional-oracle}
\end{align}
The last line uses $N-1\ge \frac{N}{2}$ and $J\ge1$.
Direct differentiation gives
\(
 F'(J)=\frac{d\tau^4}{4(\sigma^2+\tau^2J)^2}>0,~
 F''(J)=-\frac{d\tau^6}{2(\sigma^2+\tau^2J)^3}<0.
\)
Consequently $\E F(J)\le F(\E J)=r_{\mathrm{pr}}^2$ and
$\E\sqrt{F(J)}\le r_{\mathrm{pr}}$. A second Jensen application for the
exponential in \eqref{low-eq:weighted-conditional-oracle} proves
\eqref{low-eq:weighted-oracle-bound}. Exchangeability over the active indices identifies this fixed-$i$ error with that for the observed uniform index $I$.
\end{proof}

The factor $\bar J=(N-1)\omega(1-\omega)$ in the effective signal is the source of the harmonic-size dependence. Under \eqref{low-eq:profile-radial-prior}, $d\tau^2=\Delta^2(1+\epsilon)^2$ and $\frac{d}{p}\ge1-N^{-1/2}$. Substitution into \eqref{low-eq:weighted-prior-signal} gives
\[
 \frac{r_{\mathrm{pr}}^2}{\rho^2}
 \le(1+\epsilon)^4\frac pd
 \le\frac{(1+N^{-1/8})^4}{1-N^{-1/2}}
 \le1+CN^{-1/8},
 \qquad
 r_{\mathrm{pr}}\le2\rho.
\]
The proposition therefore implies $\qraw\ge Q_N$ for sufficiently large $N$, with $Q_N$ as in \eqref{low-eq:profile-QN}, after increasing $C_{R_\nu}$ if needed.

\subsection{Completion of the Proof}\label{low-sec:finish}
We apply the reduction in Section~\ref{low-sec:reduction} to the testing bounds for the two priors and subtract the probability of violating the parameter constraints. The latter probability is negligible relative to the testing error under the assumptions of the theorem.

For either prior, $\Piraw(\Avalid)>0$: the binomial count has positive probability at $\nu_1$ and the Gaussian annulus in \eqref{low-eq:profile-center-event} has positive probability (or the centers are fixed and admissible). Independence of labels and centers gives positivity for the intersection. By the testing bound and the size and center tail bounds, Proposition~\ref{low-prop:master} gives
\[
 \mathcal R^*(\Theta_{\mathrm{sep}})
 \ge\frac{2}{17R_\nu K}\left[
 c_\nu\exp\left(
   -\frac{\rho^2}{2}
   -C_{R_\nu}(N^{-1/8}\rho^2+\rho)
 \right)
 -2e^{-2h^2/N}
 -2e^{-N^{1/4}\rho^2/16}
 \right]_+.
\]

Under \eqref{low-eq:profile-assumptions}, both subtracted terms are $o(Q_N)$: the first follows from $\liminf \frac{h^2}{N\rho^2}>\frac{1}{4}$ and the second from $N\to\infty$. Since $K\le\rho^2$, we have $\log K=o(\rho^2)$. Taking logarithms yields
\[
 \liminf \frac{\log\mathcal R^*(\Theta_{\mathrm{sep}})}{\rho^2}\ge-\frac12,
\]
as desired. The proof of the matching assertion \eqref{eq:matching-risk} is given in Section~\ref{low-sec:profile-matching} of the supplement.

\section{Conclusion}\label{sec:conclusion}

We have established sharp partial recovery guarantees in isotropic Gaussian mixture models with unknown, unequal cluster sizes and a growing number of components.
For approximately specified cluster sizes and under some conditions, the minimax lower bound and the worst-case risk of the SDP estimator have matching exponents.
The upper bound analysis modifies the exact recovery dual certificate of \citet{chen2021cutoff} to obtain a dual-feasible certificate whose primal-dual gap at $\Zstar$ is determined by the negative parts of the classification margins $f_{k\ell,i}$ in \eqref{eq:intro-margin}. This connects the error of the SDP estimator to individual classification events, allowing us to account for center estimation in the sharp error exponent.
The lower bound analysis reduces clustering to a binary testing problem and, in high dimensions, uses a Gaussian prior on the center difference to account for the uncertainty in estimating the centers.
Several questions remain open.
First, our results identify the sharp leading exponent of the
misclassification risk. It would be interesting to obtain matching
upper and lower bounds beyond this exponential scale, with more
precise dependence on the cluster sizes and the number of cluster
pairs whose effective signals are close to $\rho_*$.
More specifically, while we establish minimax optimal misclassification rates
over $\Theta_{\mathrm{sep}}$, a finer theory could, for instance, characterize
these rates over subsets of $\Theta_{\mathrm{sep}}$.
Second, it is of interest to analyze other clustering methods, including spectral clustering based on the hollowed Gram matrix and Lloyd's algorithm.
In particular, one may ask under what conditions these methods attain the same sharp error exponent as the SDP estimator when the cluster sizes are unequal and the number of components grows.

\subsection*{Acknowledgment and Disclosure of AI Usage}
This project began in September 2025 when JC was a Novikov
Postdoctoral Fellow in Mathematics at the University of Maryland.
The authors developed the original research idea and the proof strategies,
including the primal-dual analysis for the upper bound and the testing-based
argument for the lower bound. Since August 2026, the authors have used OpenAI's \textsc{ChatGPT} (GPT-6.3 and earlier
models) to assist with some mathematical arguments and to generate code for
the numerical simulations. The authors have independently verified every
AI-assisted argument included in this manuscript and carefully revised the
material. They take full responsibility for the results.



\clearpage

\setcounter{page}{1}
\renewcommand{\thepage}{S.\arabic{page}}
\setcounter{section}{0}
\setcounter{subsection}{0}
\setcounter{subsubsection}{0}
\renewcommand{\thesection}{S.\arabic{section}}
\numberwithin{equation}{section}
\makeatletter
\@for\yycounter:=theorem,lemma,proposition,corollary,remark,definition,assumption,claim,lem,pro,coro,rem,fact,con,question\do{%
  \@ifundefined{c@\yycounter}{}{%
    \setcounter{\yycounter}{0}%
    \@addtoreset{\yycounter}{section}%
    \expandafter\edef\csname the\yycounter\endcsname{\noexpand\thesection.\noexpand\arabic{\yycounter}}%
    \@ifundefined{theH\yycounter}{}{\expandafter\edef\csname theH\yycounter\endcsname{supp.\noexpand\arabic{section}.\noexpand\arabic{\yycounter}}}%
  }%
}
\makeatother
\renewcommand{\theHsection}{supp.\arabic{section}}
\setcounter{figure}{0}
\setcounter{table}{0}
\renewcommand{\thefigure}{S.\arabic{figure}}
\renewcommand{\thetable}{S.\arabic{table}}
\etocdepthtag.toc{supp}
\begin{center}
{\LARGE\bfseries Supplementary materials to ``Sharp Partial Recovery Guarantees in High-Dimensional Gaussian Mixture Models with a Growing Number of Components''\par}
\medskip
Junren Chen and Yun Yang
\end{center}
\bigskip
This supplement contains the auxiliary results for the partial recovery upper bound (Section~\ref{app:upper}), the testing reduction and additional calculations for the lower bound (Section~\ref{app:lower}), and the proof of the exact recovery theorem (Section~\ref{up-sec:exact-proof}). Section and equation references without the prefix S refer to the main paper.

\etocsettagdepth{main}{none}
\etocsettagdepth{supp}{subsection}
\etocsettocstyle{\section*{Contents}}{}
\makeatletter
\renewcommand*\l@section{\@dottedtocline{1}{0em}{2.8em}}
\renewcommand*\l@subsection{\@dottedtocline{2}{2.8em}{3.7em}}
\makeatother
\tableofcontents
\bigskip

\section{Supporting Results for Theorem~\ref{thm:upper}}\label{app:upper}
This section provides the rounding argument, the Gaussian estimates for the margins, and the concentration bounds needed to establish dual feasibility.

\subsection{Rounding and the Frobenius Norm Bound}\label{up-sec:rounding}\label{up-app:rounding}
We relate the permutation-invariant Hamming loss after rounding to the sum of the entries of the SDP solution outside the true diagonal blocks. This gives the last step in the deterministic error bound of Section~\ref{up-sec:deterministic}.

\begin{lemma} \label{up-lem:rounding}
Let
\[
 R_b:=\frac{\max_k n_k}{n_{\min}},\qquad
 \Gamma_b:=32(1+\Ckm)R_b(1+R_b).
\]
For every $\bZ\in\mathcal C_K$, any row rounding satisfying
\eqref{up-eq:rounding} with $\bZ$ in place of $\Zhat$ obeys
\begin{equation}
 \err(\widehat{\bz},\bz^\star)\le\Gamma_b\frac{\Coff(\bZ)}n.
 \label{up-eq:rounding-bound}
\end{equation}
In particular, $R_b\le2\Lambda$ and
$\Gamma_b\le C(1+\Ckm)\Lambda^2$.
\end{lemma}
This subsection proves the deterministic row-rounding bound for an arbitrary
$\bZ\in\mathcal C_K$. Recall the off-diagonal block sum and minimum
block size from \eqref{up-eq:cross-mass} and \eqref{up-eq:sizes}:
\[
 C_{k\ell}(\bZ)=\sum_{i\in G_k,\,j\in G_\ell}Z_{ij},\qquad
 \Coff(\bZ)=\sum_{k<\ell}C_{k\ell}(\bZ),\qquad n_{\min}=\min_k n_k.
\]
Also, the row rounding satisfies the constant-factor squared-Euclidean
$K$-means requirement \eqref{up-eq:rounding}, with $\bZ$ in place of $\Zhat$.


Using only feasibility $\bZ\in\mathcal C_K$, the next lemma bounds the
Frobenius error by off-diagonal block sum.
\begin{lemma}[The off-diagonal block sum controls Frobenius error]\label{up-lem:frobenius} 
For every $\bZ\in\mathcal C_K$,
\[
 \norm{\bZ-\Zstar}_{\mathrm{F}}^2
 \le2\sum_{k<\ell}\left(\frac1{n_k}+\frac1{n_\ell}\right)C_{k\ell}(\bZ)
 \le\frac{4\Coff(\bZ)}{n_{\min}}.
\]
\end{lemma}
\begin{proof}
Since $Z_{ij}\ge0$ and $\bZ\bone_n=\bone_n$, we have
$\sum_{j=1}^n Z_{ij}=1$ for every $i$.
Let $\gamma$ be an eigenvalue of $\bZ$ with eigenvector
$\bv\ne\bzero$, and choose $i$ such that
$|v_i|=\max_j|v_j|>0$. Then
\[
 |\gamma|\,|v_i|
 =\left|\sum_{j=1}^n Z_{ij}v_j\right|
 \le\sum_{j=1}^n Z_{ij}|v_j|
 \le |v_i|\sum_{j=1}^n Z_{ij}
 =|v_i|.
\]
Dividing by $|v_i|$ gives $|\gamma|\le1$.
Since $\bZ$ is symmetric and positive semidefinite,
all its eigenvalues lie in $[0,1]$. Therefore,
\[
 \operatorname{tr}(\bZ^2)
 =\sum_{i=1}^n\lambda_i(\bZ)^2
 \le\sum_{i=1}^n\lambda_i(\bZ)
 =\operatorname{tr}(\bZ)
 =K.
\]
For block $k$, the sum of its diagonal-block entries is
$n_k-\sum_{\ell\ne k}C_{k\ell}(\bZ)$, interpreting
$C_{\ell k}=C_{k\ell}$ when reversing the indices. Therefore
\begin{align*}
 \lrangle{\bZ}{\Zstar}
 =\sum_k\frac1{n_k}\sum_{i,j\in G_k}Z_{ij}=K-\sum_{k<\ell}\left(\frac1{n_k}+\frac1{n_\ell}\right)C_{k\ell}(\bZ).
\end{align*}
Since $\Zstar$ is a rank-$K$ projection,
\[
 \norm{\bZ-\Zstar}_{\mathrm{F}}^2
 =\tr(\bZ^2)+K-2\lrangle{\bZ}{\Zstar}
 \le2\sum_{k<\ell}\left(\frac1{n_k}+\frac1{n_\ell}\right)C_{k\ell}(\bZ).
\]
Finally, we notice $\frac{1}{n_k}+\frac{1}{n_\ell}\le\frac{2}{n_{\min}}$ to complete the proof.
\end{proof}

We now prove Lemma~\ref{up-lem:rounding}.
We first flag rows whose total squared distance to their
true center and assigned fitted center is large.
The unflagged rows allow us to match fitted groups to
true clusters. Every true cluster containing no unflagged
row consists entirely of flagged rows. Counting these
clusters will bound the number of fitted groups left
unmatched and their contribution to the label error.

\begin{proof}[Proof of Lemma~\ref{up-lem:rounding}]
\label{up-prf:rounding}
Let
\[
 n_{\max}:=\max_k n_k,\qquad
 \bc_k^\star:=\frac1{n_k}\bone_{G_k}^\top\in\R^n,
 \qquad
 d_0:=\sqrt{\frac2{n_{\max}}}.
\]
For every $i\in G_k$, the $i$th row of $\Zstar$ equals
$\bc_k^\star$. Its coordinates are
\[
 (\bc_k^\star)_j=
 \begin{cases}
  \frac{1}{n_k},&j\in G_k,\\
  0,&j\notin G_k.
 \end{cases}
\]
For $k\ne\ell$, the sets $G_k$ and $G_\ell$ are
disjoint, so the nonzero coordinates of $\bc_k^\star$
and $\bc_\ell^\star$ occur at different indices.
Consequently,
\[
 \norm{\bc_k^\star-\bc_\ell^\star}^2
 =
 \sum_{j\in G_k}\frac1{n_k^2}
 +\sum_{j\in G_\ell}\frac1{n_\ell^2}
 =
 \frac1{n_k}+\frac1{n_\ell}
 \ge\frac2{n_{\max}}
 =d_0^2.
\]

The centers $\bc_1^\star,\ldots,\bc_K^\star$, together
with the assignments $i\mapsto z_i^\star$, form a
feasible choice for the row $K$-means problem.
The approximation guarantee \eqref{up-eq:rounding}
therefore gives
\[
\begin{aligned}
 \sum_{i=1}^n
 \norm{\bZ_{i\cdot}-\widehat{\bc}_{\widehat z_i}}^2
 \le
 \Ckm\sum_{i=1}^n
 \norm{\bZ_{i\cdot}-\bc_{z_i^\star}^\star}^2=\Ckm\norm{\bZ-\Zstar}_{\mathrm{F}}^2.
\end{aligned}
\]

\textit{Mark rows with a large approximation error.}
For this rounding proof only, call row $i$ flagged if
\begin{equation}
 \norm{\bZ_{i\cdot}-\bc_{z_i^\star}^\star}^2
 +\norm{\bZ_{i\cdot}-\widehat{\bc}_{\widehat z_i}}^2\ge \frac{d_0^2}{16}.
 \label{up-eq:flagged-row}
\end{equation}
The criterion \eqref{up-eq:flagged-row} uses the two squared
row approximation errors. The sets $\mathcal B_k$ in
\eqref{up-eq:bad-margins} use the classification margins $f_{k\ell,i}$.
Let $b$ be their number. Summing \eqref{up-eq:flagged-row} gives
\begin{equation}
 b\le\frac{16\Big(\norm{\bZ-\Zstar}_{\mathrm{F}}^2+\sum_i\norm{\bZ_{i\cdot}-\widehat{\bc}_{\widehat z_i}}^2\Big)}{d_0^2}
   \le8n_{\max}(1+\Ckm)\norm{\bZ-\Zstar}_{\mathrm{F}}^2.
 \label{up-eq:flagged-count}
\end{equation}
For an unflagged row, the triangle inequality and
$(a+b)^2\le2(a^2+b^2)$ give
\[
 \norm{\widehat{\bc}_{\widehat z_i}-\bc_{z_i^\star}^\star}
 <\frac{d_0}{\sqrt{8}}<\frac{d_0}{2}.
\]
Thus no fitted center can receive unflagged rows from two different true
clusters, since otherwise those two true centers would be at distance less
than $d_0$.

\textit{Resolve the permutation without assuming equal sizes.}
Let $r$ be the number of true clusters containing at
least one unflagged row. We call these clusters
\emph{represented}; each of the remaining $K-r$ true
clusters consists entirely of flagged rows.
For each represented true cluster, choose one fitted
group containing an unflagged row from that cluster. These groups are
distinct because no fitted group contains unflagged rows from two true
clusters. Match them to their true names and extend the matching to a
permutation of all $K$ fitted labels.

There are at most $K-r$ unselected fitted groups. Each contains at most
$n_{\max}$ unflagged rows, since all of its unflagged rows come from
one true cluster. Hence this permutation mislabels at most
$n_{\max}(K-r)$ unflagged rows.
Each of the $K-r$ unrepresented true clusters has at least $n_{\min}$ rows,
all flagged. Thus $(K-r)n_{\min}\le b$, and
\begin{equation}
 n\err(\widehat{\bz},\bz^\star)
 \le b+n_{\max}(K-r)
 \le b\left(1+\frac{n_{\max}}{n_{\min}}\right).
 \label{up-eq:matching-count}
\end{equation}
The loss minimizes over permutations, so it is no larger than the error for
this constructed permutation. Empty fitted groups cause no difficulty when
the matching is extended.

\textit{Substitute the Frobenius estimate.}
Combining \eqref{up-eq:flagged-count}, \eqref{up-eq:matching-count}, and
Lemma~\ref{up-lem:frobenius} yields
\[
 \err(\widehat{\bz},\bz^\star)
 \le32(1+\Ckm)\frac{n_{\max}}{n_{\min}}
            \left(1+\frac{n_{\max}}{n_{\min}}\right)\frac{\Coff(\bZ)}n.
\]
This is \eqref{up-eq:rounding-bound}.
\end{proof}
\subsection{Gaussian Concentration Inequalities}\label{up-app:gaussian}
The following lemma collects the Gaussian concentration bounds needed in our analysis.
\begin{lemma}[see, e.g., {\citep[Proposition~5.34, Theorem~5.32]{vershynin_2012}, \citep[Lemmas~VIII.1--VIII.2]{supp-chen2021cutoff}}]\label{up-lem:gaussian-inputs}
Let $u>0$.
If $\bG$ is a vector of independent standard Gaussian variables and a real
function $F$ is $D$-Lipschitz for Euclidean distance, then
\begin{equation}
 \Prob\{F(\bG)>\E F(\bG)+D\sqrt{2u}\}\le e^{-u}.
 \label{up-eq:lipschitz-input}
\end{equation}
For a matrix argument, Euclidean distance means Frobenius distance.
In particular, for $\bg\sim N(\bzero,\bI_d)$,
\begin{equation}
 \Prob\{\norm{\bg}>\sqrt d+\sqrt{2u}\}\le e^{-u},\qquad
 \Prob\{|G_1|>\sqrt{2u}\}\le2e^{-u}.
 \label{up-eq:gaussian-norm-input}
\end{equation}
If $V\sim\chi_d^2$, then
\begin{equation}
 \Prob\{V>d+2\sqrt{du}+2u\}\le e^{-u},\qquad
 \Prob\{V<d-2\sqrt{du}\}\le e^{-u}.
 \label{up-eq:chisquare-input}
\end{equation}
If $\bG\in\R^{p\times n}$ has independent standard Gaussian entries, then
\begin{equation}
 \Prob\{\norm{\bG}_{\op}>\sqrt p+\sqrt n+\sqrt{2u}\}\le e^{-u}.
 \label{up-eq:matrix-input}
\end{equation}
\end{lemma}


\subsection{Gaussian Moment Bounds and the Noise Norm}
\label{up-app:spectral-support}

In Section~\ref{up-app:overshoots}, we derive Gaussian moment bounds
used to control the expected sum of the corrections and their contribution
to $\norm{\bM}_{\op}$. In Section~\ref{up-app:noise-proof}, we bound
$\norm{\bE}_{\op}^2$, the other term in the dual feasibility condition
\eqref{up-eq:psd-criterion}.

\subsubsection{Gaussian Positive-Part Moments}\label{up-app:overshoots}

The following bounds control the moments of the negative parts of the individual margins
in \eqref{up-eq:individual-deficit}. The first moment is used
for the sum of the corrections in Lemma~\ref{up-lem:conditional-moments}
and the second for the norm of the correction vector in
Lemma~\ref{up-lem:repair-norm}.
\begin{lemma}[Gaussian tail and positive-part moment bounds]\label{up-lem:scalar-tail}
Let $G\sim N(0,1)$, and let $\Phibar(x):=\Prob(G\ge x)$.
For every $x\ge0$,
\[
 \Phibar(x)\le\tfrac12e^{-x^2/2},\qquad
 \E[(G-x)_+]\le\frac1{\sqrt{2\pi}}e^{-x^2/2},\qquad
 \E[(G-x)_+^2]\le\tfrac12e^{-x^2/2}.
\]
\end{lemma}
\begin{proof}
For $j=1,2$, change variables from $z$ to $x+y$:
\[
 \E[(G-x)_+^j]
 =\frac{e^{-x^2/2}}{\sqrt{2\pi}}
   \int_0^\infty y^j e^{-xy-y^2/2}\,dy
 \le e^{-x^2/2}\E[(G_+)^j].
\]
Here $\E[G_+]=\frac{1}{\sqrt{2\pi}}$ and $\E[G_+^2]=\frac{1}{2}$.
The same integral with $y^j$ replaced by $1$ gives the bound for
$\Phibar(x)$.
\end{proof}

\subsubsection{The Noise-Norm Estimate}\label{up-app:noise-proof}

We prove Lemma~\ref{up-lem:noise} by grouping the sample-size and tail-level
contributions in the Gaussian matrix bound. We use $\tup=\rho_*^2$
from \eqref{up-eq:concentration-level}, the signal bounds
\eqref{up-eq:scale-identities}, and $\epsproof$ from
\eqref{up-eq:spectral-scale}.
\begin{proof}[Proof of Lemma~\ref{up-lem:noise}]
On the same event \eqref{up-eq:noise-event},
\[
 \norm{\bE}_{\op}\le\sigma(\sqrt p+\sqrt n+\sqrt{2\tup}),
 \qquad \sqrt n+\sqrt{2\tup}\le2\sqrt{n+\tup}.
\]
Squaring this grouped bound and subtracting $p\sigma^2$ gives
\[
 \norm{\bE}_{\op}^2-p\sigma^2
 \le C\sigma^2\left[n+\tup+\sqrt{p(n+\tup)}\right].
\]
Divide by $m_{\min}\Delta_{\min}^2$. The bounds
\eqref{up-eq:scale-identities} and $\tup=\rho_*^2$ imply
\begin{align*}
 \frac{\sigma^2(n+\tup)}{m_{\min}\Delta_{\min}^2}
 &\le\frac{L^4}{4}
       \left(\frac{\Lambda}{\rho_*^2}+\frac{1}{m_{\min}}\right)
 \le C_L\epsproof,\\
 \frac{\sigma^4p(n+\tup)}{m_{\min}^2\Delta_{\min}^4}
 &\le\frac{L^4}{8}
       \left(\frac{\Lambda}{\rho_*^2}+\frac{1}{m_{\min}}\right)
 \le C_L\epsproof,
\end{align*}
where the last inequalities also use $\frac{1}{m_{\min}}\le\frac{\epsproof}{2}$.
Taking the square root of the second bound in the grouped estimate yields
\[
 \norm{\bE}_{\op}^2-p\sigma^2
 \le C_Lm_{\min}\Delta_{\min}^2(\epsproof+\sqrt{\epsproof}),
\]
which is \eqref{up-eq:noise-bound}.
\end{proof}

\subsection{Derivation of the Conditional Gaussian Distribution of the Margins}\label{up-sec:margin-law}
The true partition and centers remain fixed throughout.
For $i\in G_k$, define
\(
 \bar{\bvarepsilon}_k
 :=\frac1{n_k}\sum_{j\in G_k}\bvarepsilon_j,\) \(
 \widetilde{\bvarepsilon}_i
 :=\bvarepsilon_i-\bar{\bvarepsilon}_k
 =\bX_i-\overline{\bX}_k. 
\)
Thus $\widetilde{\bvarepsilon}_i$ is the deviation of
observation $i$ from its empirical cluster mean.
Recall that 
\(
 \be_k=\bone_{n_k}\in\R^{n_k},
 ~
 \bP_k=\bI_{n_k}-\frac{\be_k\be_k^\top}{n_k}
 \in\R^{n_k\times n_k},
\) and we define the $\sigma$-field
\(
 \Fmean:=\sigma(\overline{\bX}_1,\ldots,\overline{\bX}_K).\) 
For deterministic $\lambda$, the quantities
\[
\begin{aligned}
 \bd_{k\ell}
 =\overline{\bX}_k-\overline{\bX}_\ell\in\R^p,\quad 
 H_{k\ell}
 &=\norm{\overline{\bX}_k-\overline{\bX}_\ell}^2\in\R_{\ge0},\quad g_{k\ell}
 &=\frac12\norm{\overline{\bX}_k-\overline{\bX}_\ell}^2
   -\frac{\lambda}{m_{k\ell}}\in\R.
\end{aligned}
\]
are $\Fmean$-measurable. For the classification margins in \eqref{eq:intro-margin}, the decomposition \eqref{up-eq:margin-decomposition} is
\(
 f_{k\ell,i}
 =g_{k\ell}
  +\lrangle{\bd_{k\ell}}{\widetilde{\bvarepsilon}_i}.\)
Under this conditioning, the remaining randomness
therefore comes from $\widetilde{\bvarepsilon}_i$.
\begin{proof}[Proof of Lemma~\ref{up-lem:margin-law}]
We first show that conditioning on the empirical means
does not change the joint distribution of
$(\widetilde{\bvarepsilon}_i)_{i\in G_k}$.
For each $i\in G_k$,
\[
\begin{aligned}
 \operatorname{Cov}
   (\bar{\bvarepsilon}_k,\widetilde{\bvarepsilon}_i)
 =
 \operatorname{Cov}(\bar{\bvarepsilon}_k,\bvarepsilon_i)
 -
 \operatorname{Cov}(\bar{\bvarepsilon}_k,\bar{\bvarepsilon}_k)=
 \frac{\sigma^2}{n_k}\bI_p
 -
 \frac{\sigma^2}{n_k}\bI_p
 =\bzero.
\end{aligned}
\]
For $a\ne k$, we also have
$\operatorname{Cov}
(\bar{\bvarepsilon}_a,\widetilde{\bvarepsilon}_i)=\bzero$,
because the noises in $G_a$ and $G_k$ are independent.
These vectors are jointly Gaussian, so
$(\widetilde{\bvarepsilon}_i)_{i\in G_k}$, taken jointly,
is independent of
$(\bar{\bvarepsilon}_1,\ldots,\bar{\bvarepsilon}_K)$.
Since $\overline{\bX}_a=\bmu_a+\bar{\bvarepsilon}_a$ with fixed
$\bmu_a$, it is also independent of $\Fmean$.
In particular, we have
\(
 \E[\widetilde{\bvarepsilon}_i\mid\Fmean]=\bzero.\)

For $i,j\in G_k$, this independence gives
\[
\begin{aligned}
 \operatorname{Cov}
   (\widetilde{\bvarepsilon}_i,\widetilde{\bvarepsilon}_j
    \mid\Fmean)
 &=
 \operatorname{Cov}
   (\bvarepsilon_i-\bar{\bvarepsilon}_k,
    \bvarepsilon_j-\bar{\bvarepsilon}_k)\\
 &=
 \left(
   \sigma^2\,1\{i=j\}
   -\frac{\sigma^2}{n_k}
   -\frac{\sigma^2}{n_k}
   +\frac{\sigma^2}{n_k}
 \right)\bI_p =
 \sigma^2\left(1\{i=j\}-\frac1{n_k}\right)\bI_p.
\end{aligned}
\]
Thus subtracting the common empirical mean introduces
dependence between the vectors $\widetilde{\bvarepsilon}_i$,
even though their joint distribution is unchanged by
conditioning on $\Fmean$.

Conditional on $\Fmean$, the vector $\bd_{k\ell}$ is fixed.
The margin decomposition therefore makes $\boldf_{k\ell}$
jointly Gaussian with mean $g_{k\ell}\be_k$, and
\[
\begin{aligned}
 \operatorname{Cov}
   (f_{k\ell,i},f_{k\ell,j}\mid\Fmean)
 &=
 \bd_{k\ell}^\top
 \operatorname{Cov}
   (\widetilde{\bvarepsilon}_i,\widetilde{\bvarepsilon}_j
    \mid\Fmean)
 \bd_{k\ell}=
 \sigma^2H_{k\ell}
 \left(1\{i=j\}-\frac1{n_k}\right).
\end{aligned}
\]
These are exactly the entries of
$\sigma^2H_{k\ell}\bP_k$, proving
\eqref{up-eq:margin-law}.
Taking $i=j$ gives
\[
 \operatorname{Var}(f_{k\ell,i}\mid\Fmean)
 =\sigma^2H_{k\ell}\left(1-\frac{1}{n_k}\right)
 =v_{k\ell}^2,
\]
which proves \eqref{up-eq:scalar-margin-law}.
\end{proof}
For the later concentration argument, we also provide
a matrix representation. Collecting the vectors
$\widetilde{\bvarepsilon}_i$ as columns gives
\(
 (\widetilde{\bvarepsilon}_i)_{i\in G_k}
 =(\bvarepsilon_i)_{i\in G_k}\bP_k
 \in\R^{p\times n_k}.\)
Since this matrix is independent of $\Fmean$, its
conditional distribution can be represented as
\(
 (\widetilde{\bvarepsilon}_i)_{i\in G_k}\mid\Fmean
 \stackrel{d}{=}\sigma\bG_k\bP_k,\)
where the auxiliary matrices
$\bG_k\in\R^{p\times n_k}$ have independent
$N(0,1)$ entries and are independent of $\Fmean$
and of one another. 

\subsection{Concentration of the Empirical Centers and Standardized Margins}
We first control the deviations of the empirical pairwise center separations and then use these bounds to compare the standardized conditional margins with the population effective signals. These estimates are used in the probability and moment bounds in Section~\ref{up-sec:margins} and in the choice of the dual multiplier.

\subsubsection{Empirical Center Concentration}
\label{up-sec:center-concentration}

Write $\bar{\bvarepsilon}_k=n_k^{-1}\sum_{i\in G_k}\bvarepsilon_i$.
The vectors $\bar{\bvarepsilon}_k$ are independent and
$\bar{\bvarepsilon}_k\sim N(\bzero,\frac{\sigma^2}{n_k}\bI_p)$. For $k\ne\ell$,
write $\bxi_{k\ell}:=\bar{\bvarepsilon}_k-\bar{\bvarepsilon}_\ell$.
Since $\frac{1}{n_k}+\frac{1}{n_\ell}=\frac{2}{m_{k\ell}}$, we have
\begin{equation}
 \bd_{k\ell}=\bmu_k-\bmu_\ell+\bxi_{k\ell},
 \qquad
 \bxi_{k\ell}\sim N\!\left(\bzero,\frac{2\sigma^2}{m_{k\ell}}\bI_p\right).
 \label{dkell}
\end{equation}
Taking the expectation of $H_{k\ell}=\|\bd_{k\ell}\|^2$ gives
\[
 \E H_{k\ell}=\Delta_{k\ell}^2+\frac{2p\sigma^2}{m_{k\ell}},
 \qquad
 \E g_{k\ell}
 =\frac{\Delta_{k\ell}^2}{2}+\frac{p\sigma^2-\lambda}{m_{k\ell}}.
\]
Thus $p\sigma^2$ is the baseline for $\lambda$ that cancels the
mean noise contribution to $g_{k\ell}$. To cover the spectral error
in the feasibility criterion of Lemma~\ref{up-lem:psd-criterion},
we allow a shift above the baseline and write
\begin{equation}
 \lambda:=p\sigma^2+\delta\,m_{\min}\Delta_{\min}^2
 \label{up-eq:relative-shift}
\end{equation}
with a deterministic $\delta\ge0$.
Increasing $\delta$ reduces the standardized margins
$x_{k\ell}=\frac{g_{k\ell}}{v_{k\ell}}$. We first derive the margin and
spectral bounds for a small $\delta$ and choose its value
after the spectral estimates.

To quantify the fluctuations of $H_{k\ell}$, expand the
squared norm using \eqref{dkell}:
\[
 H_{k\ell}
 -\Delta_{k\ell}^2-\frac{2\sigma^2p}{m_{k\ell}}
 =
 2\lrangle{\bmu_k-\bmu_\ell}{\bxi_{k\ell}}
 +\norm{\bxi_{k\ell}}^2-\frac{2\sigma^2p}{m_{k\ell}}.
\]
For each fixed pair, the Gaussian and chi-square inequalities in
Section~\ref{up-app:gaussian} therefore give, for every
$u>0$, with probability at least $1-Ce^{-u}$,
\begin{equation}
 \left|
 H_{k\ell}-\Delta_{k\ell}^2-\frac{2\sigma^2p}{m_{k\ell}}
 \right|
 \le
 C\left[
 \sigma\Delta_{k\ell}\sqrt{\frac{u}{m_{k\ell}}}
 +\frac{\sigma^2(\sqrt{pu}+u)}{m_{k\ell}}
 \right].
 \label{up-eq:center-deviation}
\end{equation}

\subsubsection{Uniform Approximation of the Standardized Margins}
\label{up-sec:standardized-margins}

The conditional Gaussian law expresses the probability of
a small margin in terms of the random standardized margin
$x_{k\ell}$. We now compare it with the deterministic
pairwise signal $\rho_{k\ell}$. Recall that
\[
\begin{aligned}
 x_{k\ell}
 =\frac{g_{k\ell}}{v_{k\ell}}
 =\frac{\frac{H_{k\ell}}{2}-\frac{\lambda}{m_{k\ell}}}
        {\sigma\sqrt{H_{k\ell}}\sqrt{1-\frac{1}{n_k}}},
\quad \rho_{k\ell}
 =\frac{\frac{\Delta_{k\ell}^2}{2}}
        {\sigma\sqrt{\Delta_{k\ell}^2
                     +\frac{2\sigma^2p}{m_{k\ell}}}}.
\end{aligned}
\]
Here $x_{k\ell}$ is the conditional mean of the margin
measured in conditional standard-deviation units.
We need $\frac{x_{k\ell}}{\rho_{k\ell}}\to1$ uniformly over pairs because
$\frac{x_{k\ell}^2}{2}$ determines the Gaussian error exponent.

The general deviation inequality \eqref{up-eq:center-deviation}
allows us to choose the concentration level when forming the
simultaneous event. Set
\begin{equation}
 \tup:=\rho_*^2.
 \label{up-eq:concentration-level}
\end{equation}
Let $\Emean\in\Fmean$ be the event that \eqref{up-eq:center-deviation}
holds at $u=\tup$ for every pair $k<\ell$.
On $\Emean$, we may apply Lemma~\ref{up-lem:margin-law} conditional
on $\Fmean$.
Since $K\le2\Lambda=o(\tup)$ under \eqref{up-eq:main-assumptions},
we have $\log K=o(\tup)$. The resulting failure bound $CK^2e^{-\tup}$
is therefore negligible on the target risk scale $e^{-\rho_*^2/2}$.
We use the same level for the remaining concentration estimates.

The pairwise signal definition gives
\[
 \frac1{\rho_*^2}
 =
 \max_{k<\ell}
 \bigg\{
   \frac{4\sigma^2}{\Delta_{k\ell}^2}
   +\frac{8\sigma^4p}{m_{k\ell}\Delta_{k\ell}^4}
 \bigg\}.
\]
Using $\Delta_{k\ell}\ge\Delta_{\min}$,
$m_{k\ell}\ge m_{\min}$, and the fixed separation ratio
$\Delta_{\max}\le L\Delta_{\min}$, we obtain
\begin{equation}
 \begin{gathered}
 \frac1{\rho_*^2}
 \le
 \frac{4\sigma^2}{\Delta_{\min}^2}
 +\frac{8\sigma^4p}{m_{\min}\Delta_{\min}^4}
 \le
 \frac{L^4}{\rho_*^2},\qquad
 \frac{\sigma^2\tup}{\Delta_{\min}^2}
 \le\frac{L^4}{4},
 \qquad
 \frac{\sigma^4p\tup}{m_{\min}\Delta_{\min}^4}
 \le\frac{L^4}{8}.
 \end{gathered}
 \label{up-eq:scale-identities}
\end{equation}

\begin{lemma}[Bounds for the standardized margins on $\Emean$]
\label{up-lem:mean-event}
Under the assumptions of Theorem~\ref{thm:upper}, the event $\Emean$
is $\Fmean$-measurable and satisfies
\begin{equation}
 \Prob(\Emean^c)\le CK^2e^{-\tup}.
 \label{up-eq:mean-event-prob}
\end{equation}
There are constants $c_L,C_L>0$ depending only on $L$.
For every fixed deterministic $\delta\ge0$ with
$\delta+m_{\min}^{-1/2}\le c_L$, let
$\eta_n:=C_L(\delta+m_{\min}^{-1/2})\le\frac{1}{2}$. On $\Emean$,
the margins for \eqref{up-eq:relative-shift} satisfy
\begin{equation}
 (1-\eta_n)\rho_{k\ell}
 \le x_{k\ell}
 \le(1+\eta_n)\rho_{k\ell}
 \qquad(k\ne\ell).
 \label{up-eq:x-approx}
\end{equation}
On the same event, the following expansions hold uniformly
over pairs:
\begin{align}
 H_{k\ell}
 &=
 \Delta_{k\ell}^2+\frac{2\sigma^2p}{m_{k\ell}}
 +O_L(m_{\min}^{-1/2}\Delta_{k\ell}^2),
 \label{up-eq:H-approx}\\
 g_{k\ell}
 &=
 \frac12\Delta_{k\ell}^2
 -\delta\frac{m_{\min}}{m_{k\ell}}\Delta_{\min}^2
 +O_L(m_{\min}^{-1/2}\Delta_{k\ell}^2).
 \label{up-eq:g-approx}
\end{align}
Moreover,
\begin{equation}
\begin{gathered}
 g_{\min}\ge c\Delta_{\min}^2,
 \quad
 H_{\max}:=\max_{k<\ell}H_{k\ell}
 \le C_L\left(\Delta_{\min}^2+\frac{\sigma^2p}{m_{\min}}\right),\quad 
 \frac{v_{\max}}{g_{\min}}\le\frac{C_L}{\rho_*}.
\end{gathered}
 \label{up-eq:mean-rough-bounds}
\end{equation}
\end{lemma}

\begin{proof}
Measurability follows because $\Emean$ is defined only through
the empirical means. Applying \eqref{up-eq:center-deviation} at
$u=\tup$ and taking a union bound over pairs gives
\eqref{up-eq:mean-event-prob}.

\textit{Proof of \eqref{up-eq:H-approx}.}
To compare the deviations with $\Delta_{k\ell}^2$,
we bound the three terms separately.
Using $m_{k\ell}\ge m_{\min}$,
$\Delta_{k\ell}\ge\Delta_{\min}$, and 
\eqref{up-eq:scale-identities}, we obtain
\[
\begin{gathered}
 \frac{\sigma}{\Delta_{k\ell}}
       \sqrt{\frac{\tup}{m_{k\ell}}}
 \le
 \frac1{\sqrt{m_{\min}}}
 \sqrt{\frac{\sigma^2\tup}{\Delta_{\min}^2}}
 \le C_Lm_{\min}^{-1/2},\qquad
 \frac{\sigma^2\sqrt{p\tup}}
      {m_{k\ell}\Delta_{k\ell}^2}
 \le
 \frac1{\sqrt{m_{\min}}}
 \sqrt{\frac{\sigma^4p\tup}{m_{\min}\Delta_{\min}^4}}
 \le C_Lm_{\min}^{-1/2},\\
 \frac{\sigma^2\tup}
      {m_{k\ell}\Delta_{k\ell}^2}
 \le
 \frac{1}{m_{\min}}\frac{\sigma^2\tup}{\Delta_{\min}^2}
 \le \frac{C_L}{m_{\min}}.
\end{gathered}
\]
Since $m_{\min}\to\infty$, this proves
\eqref{up-eq:H-approx} uniformly over pairs.

\textit{Proof of \eqref{up-eq:g-approx}.}
Substituting \eqref{up-eq:relative-shift} into
$g_{k\ell}=\frac{H_{k\ell}}{2}-\frac{\lambda}{m_{k\ell}}$ gives
\[
 g_{k\ell}
 =\frac12\left(H_{k\ell}-\frac{2\sigma^2p}{m_{k\ell}}\right)
 -\delta\frac{m_{\min}}{m_{k\ell}}\Delta_{\min}^2.
\]
Using \eqref{up-eq:H-approx} proves \eqref{up-eq:g-approx}.
Since $\frac{m_{\min}}{m_{k\ell}}\le1$ and
$\frac{\Delta_{\min}^2}{\Delta_{k\ell}^2}\le1$, we also have
\[
 \left|\frac{2g_{k\ell}}{\Delta_{k\ell}^2}-1\right|
 \le 2\delta+C_Lm_{\min}^{-1/2}.
\]

\textit{Proof of \eqref{up-eq:x-approx}.} We next compare the conditional standard deviation
with the denominator in $\rho_{k\ell}$.
Equation~\eqref{up-eq:H-approx} gives
\[
 \left|
 \frac{H_{k\ell}}
      {\Delta_{k\ell}^2+\frac{2\sigma^2p}{m_{k\ell}}}
 -1
 \right|
 \le
 C_Lm_{\min}^{-1/2}
 \frac{\Delta_{k\ell}^2}
      {\Delta_{k\ell}^2+\frac{2\sigma^2p}{m_{k\ell}}}
 \le C_Lm_{\min}^{-1/2}.
\]
The finite-cluster correction also vanishes uniformly in view of
\(
 \frac1{n_k}\le\frac{1}{n_{\min}}\le\frac{2}{m_{\min}}.\)
Combining these pieces we obtain
\[
\begin{aligned}
 \frac{x_{k\ell}}{\rho_{k\ell}}
 &=
 \frac{2g_{k\ell}}{\Delta_{k\ell}^2}
 \left(
 \frac{H_{k\ell}}
      {\Delta_{k\ell}^2+\frac{2\sigma^2p}{m_{k\ell}}}
 \right)^{-1/2}
 \left(1-\frac1{n_k}\right)^{-1/2}\\
 &=
 \bigl[1+O_L(\delta+m_{\min}^{-1/2})\bigr]
 \bigl[1+O_L(m_{\min}^{-1/2})\bigr]
 \bigl[1+O(m_{\min}^{-1})\bigr]\\
 &=
 1+O_L(\delta+m_{\min}^{-1/2}).
\end{aligned}
\]

The constants in these comparisons depend only on $L$.
Choose $C_L$ to bound the relative error by
$\eta_n=C_L(\delta+m_{\min}^{-1/2})$, and then take $c_L$ small
enough that $\eta_n\le\frac{1}{2}$. This proves \eqref{up-eq:x-approx}.

\textit{Proof of \eqref{up-eq:mean-rough-bounds}.}
By the relative bound on $g_{k\ell}$, taking $c_L$ smaller if needed
ensures $g_{\min}\ge\frac{\Delta_{\min}^2}{4}$ throughout the stated range.
Also, \eqref{up-eq:H-approx} and
$\Delta_{\max}\le L\Delta_{\min}$ yield
\[
 H_{\max}
 \le C\Delta_{\max}^2+\frac{2\sigma^2p}{m_{\min}}
 \le C_L\left(\Delta_{\min}^2+\frac{\sigma^2p}{m_{\min}}\right).
\]
Since
$v_{k\ell}^2=\sigma^2H_{k\ell}\bigl(1-\frac{1}{n_k}\bigr)
\le\sigma^2H_{\max}$, these bounds imply
\[
\begin{aligned}
 \left(\frac{v_{\max}}{g_{\min}}\right)^2
 &\le
 \frac{\sigma^2H_{\max}}{g_{\min}^2}\le
 C_L\left(
 \frac{\sigma^2}{\Delta_{\min}^2}
 +\frac{\sigma^4p}{m_{\min}\Delta_{\min}^4}
 \right)\le\frac{C_L}{\rho_*^2},
\end{aligned}
\]
where the last inequality uses
\eqref{up-eq:scale-identities}.
Taking square roots proves the remaining bound in
\eqref{up-eq:mean-rough-bounds}.
\end{proof}

For a fixed deterministic $\delta$ in the range of
Lemma~\ref{up-lem:mean-event}, we define
\begin{equation}
 \xlower:=(1-\eta_n)\rho_*.
 \label{up-eq:x-lower}
\end{equation}
On $\Emean$, we have $x_{\min}\ge\xlower\ge\frac{\rho_*}{2}$.
The relative error $\eta_n$ will determine the precision of the
Gaussian exponent after the shift is chosen.

\subsection{Conditional Margin Moments}\label{up-sec:repair-moments}
We derive the conditional bounds used in Section~\ref{up-sec:margins} by applying the scalar Gaussian estimates to each margin and summing over observations and competing clusters.

\begin{proof}[Derivation of \eqref{up-eq:count-moment} and \eqref{up-eq:first-moment}]
For $i\in G_k$, a union bound over competitors and
Lemma~\ref{up-lem:margin-law} give
\[
 \Prob(i\in\mathcal B_k\mid\Fmean)
 \le\sum_{\ell\ne k}\Phibar((1-\zeta)x_{k\ell})
 \le(K-1)e^{-(1-\zeta)^2x_{\min}^2/2}.
\]
We sum over all $n$ points to obtain \eqref{up-eq:count-moment}.

For the negative part of an individual margin, Gaussian symmetry and
Lemma~\ref{up-lem:scalar-tail} give, for $j=1,2$,
\begin{equation}
 \E[(-f_{k\ell,i})_+^j\mid\Fmean]
 \le v_{k\ell}^j e^{-x_{k\ell}^2/2}
 \le v_{\max}^j e^{-x_{\min}^2/2}.
 \label{up-eq:individual-deficit}
\end{equation}
Since $h_{k,i}\le\sum_{\ell\ne k}(-f_{k\ell,i})_+$, summation proves
\eqref{up-eq:first-moment}.
The bound with $j=2$ will be used to control the norms of the correction vectors.
\end{proof}

\subsection{Concentration for Dual Feasibility}\label{up-app:feasibility}
Fix a deterministic $\delta$ in the range of
Lemma~\ref{up-lem:mean-event} and use the multiplier
\eqref{up-eq:relative-shift}. By Lemma~\ref{up-lem:psd-criterion},
dual feasibility will follow if
\[
 (\norm{\bE}_{\op}^2-p\sigma^2)+\norm{\bM}_{\op}
 \le\delta\,m_{\min}\Delta_{\min}^2.
\]
We bound the left-hand side before choosing $\delta$.
The first moment of $\budget$ controls the contribution of the primal-dual gap to the expected loss. To establish dual feasibility, we use the second moment bound for the negative parts of the margins in \eqref{up-eq:individual-deficit} to control the Euclidean norms
of $\bh_k$. Only the centered part $\bP_k\bh_k$ enters the numerator of $M_{k\ell}$ through $\bP_k\bq_{k\ell}$.

\subsubsection{Concentration of Residuals and Correction Vectors}

To bound $\norm{\bM}_{\op}$, with $\bM$ defined in
\eqref{up-eq:interaction-matrix}, we need to control
  $\|\bP_k\bq_{k\ell}\|$.
Since $\bP_k\be_k=\bzero$, \eqref{up-eq:corrected-marginal} gives
\(
 \bP_k\bq_{k\ell}
 =n_\ell(\bP_k\boldf_{k\ell}+\bP_k\bh_k),\) and
consequently 
\[
 \norm{\bP_k\bq_{k\ell}}
 \le n_\ell\bigl(\norm{\bP_k\boldf_{k\ell}}+\norm{\bh_k}\bigr),
\]
where we used $\norm{\bP_k\bh_k}\le\norm{\bh_k}$.
We therefore seek high-probability bounds for the residual
vector $\bP_k\boldf_{k\ell}\in\R^{n_k}$ and the correction vector
$\bh_k\in\R^{n_k}$, where we recall that 
\(
 \bP_k\boldf_{k\ell}=\boldf_{k\ell}-g_{k\ell}\be_k,
 ~
 h_{k,i}=\max_{\ell\ne k}(-f_{k\ell,i})_+.\) This is accomplished in the following lemma. 
 

\begin{lemma} \label{up-lem:repair-norm}
Assume $n_{\min}\ge2$. We condition on
$\Fmean=\sigma(\overline{\bX}_1,\ldots,\overline{\bX}_K)$ and consider
values of the empirical means for which $g_{\min}>0$
and $H_{k\ell}>0$ for every $k\ne\ell$. 
For every $u>0$ and every fixed ordered pair $k\ne\ell$,
\begin{equation}
 \mathbb{P}\bigg(\norm{\bP_k\boldf_{k\ell}}
 \le
 \sigma\sqrt{H_{k\ell}}
 \big(\sqrt{n_k-1}+\sqrt{2u}\big) \,\Big|\,\Fmean\bigg)\ge 1-e^{-u}.
 \label{up-eq:residual-norm}
\end{equation} 
For every fixed block $k$,
\begin{equation}
 \mathbb{P}\bigg(\norm{\bh_k}
 \le
 \sigma\sqrt{H_{\max}}
 \big(
   \sqrt{n_k(K-1)}e^{-x_{\min}^2/4}
   +\sqrt{2u}
 \big)\,\Big|\,\Fmean\bigg) \ge 1-e^{-u}.
 \label{up-eq:repair-norm}
\end{equation}
All these bounds hold simultaneously over the blocks
and ordered pairs with conditional failure probability
at most $CK^2e^{-u}$.
\end{lemma}

\begin{proof}We first establish (\ref{up-eq:residual-norm}).
Since $\bP_k$ is an orthogonal projection of rank $n_k-1$,
the conditional Gaussian vector in
\eqref{up-eq:margin-law} is supported on $\be_k^\perp$,
and
\[
 \frac{\norm{\bP_k\boldf_{k\ell}}^2}{\sigma^2H_{k\ell}}
 \,\bigg|\,\Fmean
 \sim\chi^2_{n_k-1}.
\]
Equivalently, its norm is distributed as
$\sigma\sqrt{H_{k\ell}}$ times the norm of a standard
Gaussian vector in $\R^{n_k-1}$.
The Gaussian norm inequality
\eqref{up-eq:gaussian-norm-input} therefore proves
\eqref{up-eq:residual-norm}.

Next, we establish (\ref{up-eq:repair-norm}). 
The correction vector $\bh_k$ is not itself Gaussian, but its Euclidean norm is a Lipschitz function
of the underlying Gaussian matrix.
We first bound the conditional mean of its norm using the second moments of the negative parts of individual margins, and then apply Gaussian concentration. 
Use the conditional representation
\[
 (\widetilde{\bvarepsilon}_i)_{i\in G_k}
 \mid\Fmean
 \stackrel{d}{=}\sigma\bG_k\bP_k,
\]
where $\bG_k\in\R^{p\times n_k}$ has independent
standard Gaussian entries and is independent of $\Fmean$.
For $\bG\in\R^{p\times n_k}$, with columns indexed
by the observations $i\in G_k$, define
\[
 h_{k,i}(\bG)
 :=
 \max_{\ell\ne k}
 \bigl[
   -g_{k\ell}
   -\sigma\lrangle{\bd_{k\ell}}{(\bG\bP_k)_{\cdot i}}
 \bigr]_+,
 \qquad
 \bh_k(\bG):=(h_{k,i}(\bG))_{i\in G_k}
 \in\R^{n_k}.
\]
Conditional on $\Fmean$, the vector $\bh_k$ has the same
distribution as $\bh_k(\bG_k)$.
The same matrix $\bG_k$ is used for every competitor
$\ell$, preserving the dependence among the margins. Taking positive parts and maxima cannot increase the
largest change among the corresponding affine terms.
Hence, for $\bG,\bG'\in\R^{p\times n_k}$,
\[
\begin{aligned}
 |h_{k,i}(\bG)-h_{k,i}(\bG')|
 &\le
 \sigma\max_{\ell\ne k}
 \left|
 \lrangle{\bd_{k\ell}}
         {((\bG-\bG')\bP_k)_{\cdot i}}
 \right|\le
 \sigma\sqrt{H_{\max}}
 \norm{((\bG-\bG')\bP_k)_{\cdot i}}.
\end{aligned}
\]
Squaring and summing over the columns gives
\[
\begin{aligned}
 \norm{\bh_k(\bG)-\bh_k(\bG')}
 &\le
 \sigma\sqrt{H_{\max}}
 \norm{(\bG-\bG')\bP_k}_{\mathrm{F}}\le
 \sigma\sqrt{H_{\max}}
 \norm{\bG-\bG'}_{\mathrm{F}},
\end{aligned}
\]
where the last inequality uses
$\norm{\bP_k}_{\op}=1$.
The reverse triangle inequality then yields
\[
\begin{aligned}
 \left|
 \norm{\bh_k(\bG)}-\norm{\bh_k(\bG')}
 \right|
 &\le
 \norm{\bh_k(\bG)-\bh_k(\bG')}\le
 \sigma\sqrt{H_{\max}}
 \norm{\bG-\bG'}_{\mathrm{F}}.
\end{aligned}
\]
Thus $\bG\mapsto\norm{\bh_k(\bG)}$ is
$\sigma\sqrt{H_{\max}}$-Lipschitz for Frobenius distance.
Taking the maximum over competitors introduces no
additional factor of $K-1$ in this Lipschitz bound.

We next bound the conditional mean.
Since the square of a maximum of nonnegative numbers
is bounded by the sum of their squares,
\[
\begin{aligned}
 \E[\norm{\bh_k}^2\mid\Fmean]
 &=
 \sum_{i\in G_k}
 \E\!\left[
   \max_{\ell\ne k}(-f_{k\ell,i})_+^2
   \,\middle|\,\Fmean
 \right]\le
 \sum_{i\in G_k}\sum_{\ell\ne k}
 \E[(-f_{k\ell,i})_+^2\mid\Fmean]\\
 &\le
 \sum_{i\in G_k}\sum_{\ell\ne k}
 v_{k\ell}^2e^{-x_{k\ell}^2/2}\le
 n_k(K-1)\sigma^2H_{\max}e^{-x_{\min}^2/2}.
\end{aligned}
\]
The second inequality uses \eqref{up-eq:individual-deficit}
with $j=2$, and the last uses
$v_{k\ell}^2\le\sigma^2H_{\max}$ and
$x_{k\ell}\ge x_{\min}>0$. 
Jensen's inequality therefore gives
\begin{align}\label{condimean}
 \E[\norm{\bh_k}\mid\Fmean]
  \le
 \left(\E[\norm{\bh_k}^2\mid\Fmean]\right)^{1/2}\le
 \sigma\sqrt{H_{\max}}\,
 \sqrt{n_k(K-1)}e^{-x_{\min}^2/4}.
\end{align}

With the empirical means fixed, the entries of
$\bG_k$ remain independent standard Gaussian
variables. Applying the Gaussian Lipschitz inequality
\eqref{up-eq:lipschitz-input} to
$\bG_k\mapsto\norm{\bh_k(\bG_k)}$ gives
\[
 \Prob\!\left\{
   \norm{\bh_k}>
   \E[\norm{\bh_k}\mid\Fmean]
   +\sigma\sqrt{H_{\max}}\sqrt{2u}
   \,\middle|\,\Fmean
 \right\}
 \le e^{-u}.
\]
Substituting (\ref{condimean}) proves
\eqref{up-eq:repair-norm}.

There are $K(K-1)$ residual bounds and $K$ bounds on the correction vectors,
so a union bound gives conditional failure probability
at most $K^2e^{-u}$ for their simultaneous validity.
\end{proof}

For sufficiently large $n$, the assumptions of
Lemma~\ref{up-lem:repair-norm} hold on $\Emean$, and we
apply its bounds with $u=\tup$.   Also, by \eqref{up-eq:matrix-input}, we have 
\begin{equation}
\mathbb{P}\bigg(\norm{\bE}_{\op}
 \le\sigma\big(\sqrt p+\sqrt n+\sqrt{2\tup}\big)\bigg)\ge 1-e^{-\tup}.
 \label{up-eq:noise-event}
\end{equation}

For this fixed $\delta$, let $\Egood(\delta)$ be the intersection of
$\Emean$ and the events on which the norm bounds in
\eqref{up-eq:residual-norm} and \eqref{up-eq:repair-norm}
hold at $u=\tup$ for all ordered pairs and blocks, respectively,
and the norm bound in \eqref{up-eq:noise-event} holds.
The bounds on the residuals and correction vectors are conditional on $\Fmean$.
The bound for $\norm{\bE}_{\op}$ is unconditional.
Using $\Emean\in\Fmean$, the tower property and a union
bound give
\[
\begin{aligned}
 \Prob(\Egood(\delta)^c)
 &\le
 \Prob(\Emean^c)+
 \E\!\left[
   1_{\Emean}
   \Prob\{
     \text{a residual or correction-vector bound fails}
     \mid\Fmean
   \}
 \right]\\
 &\quad+
 \Prob\!\left\{
   \norm{\bE}_{\op}>
   \sigma\left(\sqrt p+\sqrt n+\sqrt{2\tup}\right)
 \right\}\le CK^2e^{-\tup}.
\end{aligned}
\] 
The event controlling the correction vectors may depend on $\delta$ through $\bh_k$, while
the definition of $\Emean$ does not depend on $\delta$. Thus for each
fixed deterministic $\delta$ in the stated range, we have 
\begin{equation}
 \Egood(\delta)\subseteq\Emean,
 \qquad
 \Prob(\Egood(\delta)^c)\le CK^2e^{-\tup}.
 \label{up-eq:full-event}
\end{equation}

To simplify the bound on the correction vectors, use $\xlower\ge\frac{\rho_*}{2}$ from
Lemma~\ref{up-lem:mean-event} and \eqref{up-eq:x-lower}.
Since $K\le2\Lambda=o(\tup)$,
\begin{equation}
 (K-1)e^{-\xlower^2/2}
 \le (K-1)e^{-\tup/8}
 \to0.
 \label{up-eq:rare-repair}
\end{equation}
On $\Emean$, the bound $x_{\min}\ge\xlower$ therefore
implies
\[
\begin{aligned}
 \sqrt{n_k(K-1)}e^{-x_{\min}^2/4}
 &\le
 \sqrt{n_k}
 \left((K-1)e^{-\xlower^2/2}\right)^{1/2}=o(\sqrt{n_k}),
\end{aligned}
\]
uniformly over $k$ and the empirical cluster means for which
$\Emean$ holds.
Thus, on $\Egood(\delta)$, we have
\(
 \norm{\bh_k}
 \le
 \sigma\sqrt{H_{\max}}
 \left(o(\sqrt{n_k})+\sqrt{2\tup}\right).\)
The conditional-mean contribution is negligible relative
to the $\sqrt{n_k}$ scale of the residual bound.
The $\sqrt{\tup}$ deviation term, however, must still
be retained in the bound for $\norm{\bM}_{\op}$ below.

\subsubsection{Bounding the Operator Norm of $\bM$}

Recall from \eqref{up-eq:interaction-matrix} that the
matrix $\bM\in\R^{K\times K}$ is symmetric
and entrywise nonnegative, with
\[
 M_{kk}=0,\qquad
 M_{k\ell}
 =\frac{\norm{\bP_k\bq_{k\ell}}\norm{\bP_\ell \bq_{\ell k}}}
        {t_{k\ell}}
 \quad(k\ne\ell).
\]
We now combine the bounds on the centered row and column sums of $\bB_{k\ell}$
with a lower bound on the sum of all entries $t_{k\ell}$.
The resulting entrywise estimate factors into a term
depending on $k$ and a term depending on $\ell$,
which allows us to control $\norm{\bM}_{\op}$.

\begin{lemma}[Bounds for the centered row sums and $\norm{\bM}_{\op}$]
\label{up-lem:interaction}
For each fixed deterministic $\delta$ in the range of
Lemma~\ref{up-lem:mean-event}, on $\Egood(\delta)$ we have,
for sufficiently large $n$,
\begin{align}
 \norm{\bP_k\bq_{k\ell}}
 &\le
 Cn_\ell\sigma\sqrt{H_{\max}}
       \left(\sqrt{n_k}+\sqrt{\tup}\right),
 \label{up-eq:q-norm}\\
 \norm{\bM}_{\op}
 &\le
 C_L\sigma^2
 \left(1+\frac{\sigma^2p}{m_{\min}\Delta_{\min}^2}\right)
 (n+K\tup).
 \label{up-eq:interaction-bound}
\end{align}
\end{lemma}

\begin{proof}
The constant correction in \eqref{up-eq:corrected-marginal}
vanishes after centering:
\[
 \bP_k\bq_{k\ell}
 =n_\ell(\bP_k\boldf_{k\ell}+\bP_k\bh_k).
\]
The average corrections $a_k,a_\ell$ in \eqref{up-eq:marginal-total}
increase the denominator of $M_{k\ell}$.
Using $\norm{\bP_k\bh_k}\le\norm{\bh_k}$, the bounds
\eqref{up-eq:residual-norm} and \eqref{up-eq:repair-norm},
and the scaling condition
\eqref{up-eq:rare-repair}, we obtain
\[
\begin{aligned}
 \norm{\bP_k\bq_{k\ell}}
 &\le
 n_\ell\left(\norm{\bP_k\boldf_{k\ell}}+\norm{\bh_k}\right)\le
 Cn_\ell\sigma\sqrt{H_{\max}}
       \left(\sqrt{n_k}+\sqrt{\tup}\right).
\end{aligned}
\]
This proves \eqref{up-eq:q-norm}.

We now establish an upper bound on the entries of $\bM$. 
By \eqref{up-eq:marginal-total} and 
\eqref{up-eq:mean-rough-bounds}, we have
\(
 t_{k\ell}
 \ge n_kn_\ell g_{k\ell}
 \ge c n_kn_\ell\Delta_{\min}^2.\) 
Combining this lower bound with
\eqref{up-eq:q-norm} gives, for $k\ne\ell$,
\begin{align}
 M_{k\ell}
 &=
 \frac{\norm{\bP_k\bq_{k\ell}}\norm{\bP_\ell \bq_{\ell k}}}
      {t_{k\ell}}
 \notag\\
 &\le
 \frac{C n_kn_\ell\sigma^2H_{\max}}
      {c n_kn_\ell\Delta_{\min}^2}
 \left(\sqrt{n_k}+\sqrt{\tup}\right)
 \left(\sqrt{n_\ell}+\sqrt{\tup}\right)
 \notag\\
 &\le
 C_L\sigma^2
 \left(1+\frac{\sigma^2p}{m_{\min}\Delta_{\min}^2}\right)
 \left(\sqrt{n_k}+\sqrt{\tup}\right)
 \left(\sqrt{n_\ell}+\sqrt{\tup}\right),
 \label{up-eq:entrywise-majorant}
\end{align}
where the last inequality uses
$H_{\max}\le C_L\left(\Delta_{\min}^2+\frac{\sigma^2p}{m_{\min}}\right)$.
Define $\bw:=(w_1,\ldots,w_K)^\top\in\R^K$ by
\(w_k:=\sqrt{n_k}+\sqrt{\tup},\) then 
(\ref{up-eq:entrywise-majorant}) gives
\[ M_{k\ell} \le C_L\sigma^2
 \left(1+\frac{\sigma^2p}{m_{\min}\Delta_{\min}^2}\right)w_kw_\ell \]

Since $\bM$ is symmetric and entrywise nonnegative,
for every $\bx\in\R^K$ we have
\[
\begin{aligned}
 |\bx^\top \bM\bx|
 &\le |\bx|^\top \bM|\bx|\le
 C_L\sigma^2
 \left(1+\frac{\sigma^2p}{m_{\min}\Delta_{\min}^2}\right)
 \left(\sum_{k=1}^K w_k|x_k|\right)^2\\
 &\le C_L\sigma^2
 \left(1+\frac{\sigma^2p}{m_{\min}\Delta_{\min}^2}\right)
 \norm{\bw}^2\norm{\bx}^2,
\end{aligned}
\]
where $|\bx|$ denotes coordinatewise absolute values
and the last inequality is Cauchy-Schwarz.
Moreover,
\[
 \norm{\bw}^2
 =\sum_{k=1}^K\left(\sqrt{n_k}+\sqrt{\tup}\right)^2
 \le2\sum_{k=1}^K(n_k+\tup)
 =2n+2K\tup.
\]
Taking the supremum over $\norm{\bx}=1$ proves
\eqref{up-eq:interaction-bound}.
\end{proof}

To compare \eqref{up-eq:interaction-bound} with the scale
$m_{\min}\Delta_{\min}^2$ of the shift in \eqref{up-eq:relative-shift},
divide by this scale and use \eqref{up-eq:scale-identities}:
\[
 \frac{\norm{\bM}_{\op}}{m_{\min}\Delta_{\min}^2}
 \le C_L\left(
       \frac{\sigma^2}{\Delta_{\min}^2}
       +\frac{\sigma^4p}{m_{\min}\Delta_{\min}^4}
     \right)\frac{n+K\tup}{m_{\min}}
 \le C_L\frac{n+K\tup}{m_{\min}\tup}.
\]
This normalized bound gives the quantity
\begin{equation}
 \epsproof:=\frac{n+K\tup}{m_{\min}\tup}
   =\frac{\Lambda}{\rho_*^2}+\frac{K}{m_{\min}}.
 \label{up-eq:spectral-scale}
\end{equation}
The two growth conditions in \eqref{up-eq:main-assumptions}
give $\epsproof\to0$.

\subsubsection{Bounds on the Noise Matrix}

Squaring the operator-norm bound in \eqref{up-eq:noise-event}
gives the following estimate, proved in Section~\ref{up-app:noise-proof}.

\begin{lemma}
\label{up-lem:noise}
On the event $\{\norm{\bE}_{\op}\le\sigma(\sqrt p+\sqrt n+\sqrt{2\tup})\}$
in \eqref{up-eq:noise-event}, we have
\begin{equation}
 \norm{\bE}_{\op}^2-p\sigma^2
 \le
 C_Lm_{\min}\Delta_{\min}^2
 \left(\sqrt{\epsproof}+\epsproof\right).
 \label{up-eq:noise-bound}
\end{equation}
\end{lemma}
\begin{proof}
 The proof is given in Section~\ref{up-app:noise-proof}.   
\end{proof}

The choice of shift in \eqref{up-eq:proof-parameters} satisfies the feasibility condition on $\Egood(\delta)$ as shown in Section~\ref{up-sec:psd}.

\subsection{Extension to the Penalized SDP}\label{up-app:penalized}
We justify the partial recovery extension in Remark~\ref{rem:penalized-sdp}. Let $\widehat K$ be the nearest integer to $\tr(\widehat{\bZ}_\lambda)$, with ties broken arbitrarily, and apply the row rounding procedure \eqref{up-eq:rounding} with $\widehat K$ in place of $K$ to obtain $\widehat{\bz}_\lambda$. Define the loss to be $\err(\widehat{\bz}_\lambda,\bz^\star)$ when $\widehat K=K$ and one otherwise.

For fixed $\lambda$, the dual of the penalized problem has the same feasibility conditions as in Section~\ref{up-sec:certificate}, with objective $\balpha^\top\bone_n$. The proof of Lemma~\ref{up-lem:gap} therefore gives
\[
 \lrangle{\bW}{\widehat{\bZ}_\lambda}+\lrangle{\bB}{\widehat{\bZ}_\lambda}
 \le \lrangle{\bB}{\Zstar}=2\budget.
\]
In particular, Lemma~\ref{up-lem:mass} still applies because its proof only uses the bound on $\lrangle{\bB}{\widehat{\bZ}_\lambda}$, symmetry, nonnegativity and the unit row sums. Moreover, the estimates in Section~\ref{up-sec:psd} and the proof of Lemma~\ref{up-lem:psd-criterion} give
\[
 \bW\succeq\frac{\delta m_{\min}\Delta_{\min}^2}{2}(\bI_n-\Zstar)
\]
on $\Egood(\delta)$ for all sufficiently large $n$, since $\delta\ge\epsproof^{1/4}$ and $\sqrt{\epsproof}+\epsproof=o(\delta)$. Write
\[
 a:=K-\lrangle{\widehat{\bZ}_\lambda}{\Zstar},\quad
 b:=\lrangle{\widehat{\bZ}_\lambda}{\bI_n-\Zstar}.
\]
As in the proof of Lemma~\ref{up-lem:frobenius}, $0\le a\le 2\Coff(\widehat{\bZ}_\lambda)/n_{\min}$, and positive semidefiniteness gives $b\ge0$. The preceding gap and slack bounds yield $b\le \frac{4\budget}{\delta m_{\min}\Delta_{\min}^2}$ on $\Egood(\delta)$. Since $\bzero\preceq\widehat{\bZ}_\lambda\preceq\bI_n$,
\[
 |\tr(\widehat{\bZ}_\lambda)-K|=|b-a|\le a+b,\quad
 \norm{\widehat{\bZ}_\lambda-\Zstar}_{\mathrm F}^2\le a+b.
\]
Consequently, $1\{\widehat K\ne K\}\le2(a+b)$, and on $\{\widehat K=K\}$ the rounding argument in Section~\ref{up-app:rounding}, through \eqref{up-eq:matching-count}, gives
\[
 \err(\widehat{\bz}_\lambda,\bz^\star)
 \le\frac{8n_{\max}(1+\Ckm)(1+R_b)}{n}(a+b).
\]
To finish, use Lemma~\ref{up-lem:mass} with $\zeta=\rho_*^{-2}$ and the conditional moment bounds \eqref{up-eq:count-moment}--\eqref{up-eq:first-moment}, as in Section~\ref{up-sec:expectation}. On $\Emean$, $g_{\min}\asymp\Delta_{\min}^2$ by \eqref{up-eq:g-approx} and \eqref{up-eq:mean-rough-bounds}. Thus the additional term $b$ is controlled by the same first moment of $\budget$, and its prefactor, after normalization as in \eqref{up-eq:expected-linear}, is at most polynomial in $\rho_*^2$: indeed, $\frac{
n}{n_{\min}}\le2\Lambda$, $\frac{n}{m_{\min}}=\Lambda$ and $\delta^{-1}\le\epsproof^{-1/4}\le(\frac{\rho_*^2}{\Lambda})^{1/4}$. The margin error is $O_L(\delta+m_{\min}^{-1/2})=o(1)$, and $\Prob(\Egood(\delta)^c)\le CK^2e^{-\rho_*^2}$. Absorbing the polynomial factors into the exponent as before gives
\[
 \Prob(\widehat K\ne K)+
 \E[\err(\widehat{\bz}_\lambda,\bz^\star);\ \widehat K=K]
 \le\exp\left(-\frac{1-o(1)}2\rho_*^2\right),
\]
where the restricted expectation is evaluated only on the event $\{\widehat K=K\}$.

\section{Supporting Results for Theorem~\ref{thm:lower}}\label{app:lower}
We provide the details of the reduction from clustering to testing, including the restriction to the parameter class and the permutation alignment. We then verify the separation constraints for the Gaussian prior, derive the testing and posterior moment calculations, and verify the matching upper bound.

\subsection{Details of the One-Label Testing Reduction}\label{low-app:reduction}
We show how to pass from the testing risk under the original prior to that under the prior restricted to the parameter class, and establish the inequalities needed for the reduction in Section~\ref{low-sec:reduction}.

\begin{lemma}[Restriction at the testing level]\label{low-lem:restriction}
If $\epsilon_{\mathrm{out}}:=\Piraw(\Avalid^c)<1$, then
\[
 \qvalid\ge\frac{\qraw-\epsilon_{\mathrm{out}}}
                   {1-\epsilon_{\mathrm{out}}},
 \qquad \qvalid\ge[\qraw-\epsilon_{\mathrm{out}}]_+.
\]
\end{lemma}\begin{proof}
Let $\psi$ be any test that predicts $B_I$ from $\mathcal O$.
Splitting the error probability according to $\Avalid$ gives
\[
\begin{aligned}
 \qraw
 &\le \Prob_{\Piraw}\{\psi(\mathcal O)\ne B_I\}\\
 &=\Prob_{\Piraw}\{\psi(\mathcal O)\ne B_I,\ \Avalid\}
   +\Prob_{\Piraw}\{\psi(\mathcal O)\ne B_I,\ \Avalid^c\}\\
 &\le
 (1-\epsilon_{\mathrm{out}})
 \Prob_{\Pivalid}\{\psi(\mathcal O)\ne B_I\}
 +\epsilon_{\mathrm{out}}.
\end{aligned}
\]
Taking the infimum over $\psi$ yields \(\qraw\le
 (1-\epsilon_{\mathrm{out}})\qvalid+\epsilon_{\mathrm{out}}.\)
Rearranging proves the first inequality.
The second follows from $\qvalid\ge0$ and
$0<1-\epsilon_{\mathrm{out}}\le1$.
\end{proof}


To relate the clustering loss to the error of testing $B_I$,
we first match the estimated cluster labels to the true
label names using $(z_j)_{j\ne I}$.
This matching must not use the unobserved label $z_I$.
A related argument appears in the proof of 
\cite[Theorem~2]{gao2018community}, where labels are fixed on
a subset of observations before reducing the clustering
problem to single-label testing.
Here the oracle uses the revealed labels to choose
\[
 \pi_{-I}\in\argmin_{\pi\in\mathfrak S_K}
 \sum_{j\ne I} 1\{\pi(\widehat z_j)\ne z_j\}.
\]
The following lemma bounds the error of the resulting
test in terms of the permutation-invariant clustering loss.

\begin{lemma} 
\label{low-lem:alignment}
Suppose that, under $\Pivalid$, the first $N$ true labels lie
in $\{1,2\}$ and every true cluster has at least $\frac{\nu_{\min}}{2}$
observations, where $\nu_{\min}>4$. Let $I$ be independently uniform
on $[N]$. Then every clustering estimator $\widehat{\bz}$ satisfies
\[
 \qvalid
 \le n\left(\frac1N+\frac8{\nu_{\min}}\right)
       \E_{\Pivalid}\err(\widehat{\bz},\bz)
 \le \frac{17R_\nu K}{2}
       \E_{\Pivalid}\err(\widehat{\bz},\bz).
\]
\end{lemma}

\begin{proof}
See Section~\ref{low-app:alignment-proof}.
\end{proof}
\begin{proof}[Proof of Proposition~\ref{low-prop:master}]
On $\Avalid$ all block sizes are at least $\nu_k-h\ge \frac{\nu_{\min}}{2}$, and the index
remains independent. For every estimator, its supremum risk over $\Theta$
dominates its Bayes risk under $\Pivalid$, which
Lemma~\ref{low-lem:alignment} bounds below by $\frac{2\qvalid}{17R_\nu K}$ (as Lemma~\ref{low-lem:alignment} applies to any estimator $\widehat{\bz}$).
We then take the infimum over estimators and apply
Lemma~\ref{low-lem:restriction} to complete the proof. 
\end{proof}

\subsection{Observable Permutation Alignment}
\label{low-app:alignment-proof}

We prove Lemma~\ref{low-lem:alignment} with $N$ active observations,
all having labels in $\{1,2\}$, and every true block of size at least
$\frac{\nu_{\min}}{2}$, where $\nu_{\min}>4$. Recall that the independent index $I$ is uniform on $[N]$, and the clustering estimator itself receives neither $I$ nor the revealed labels.

\begin{proof}[Proof of Lemma~\ref{low-lem:alignment}] All probabilities and expectations in this proof are taken
under $\Pivalid$.
Use a fixed ordering of permutations to resolve ties. Define the
analytical full-data alignment and its error count by
\[
 \pi_{\mathrm{full}}\in\argmin_{\pi\in\mathfrak S_K}
        d_H(\pi\circ\widehat{\bz},\bz),\qquad
 e:=d_H(\pi_{\mathrm{full}}\circ\widehat{\bz},\bz)=n\err(\widehat{\bz},\bz),
\]
where $d_H$ is unnormalized Hamming distance. The full alignment does not
depend on $I$, but is unavailable to the oracle. The observable alignment is
\[
 \pi_{-I}\in\argmin_{\pi\in\mathfrak S_K}
       \sum_{j\ne I} 1\{\pi(\widehat z_j)\ne z_j\}.
\]
Since $\pi_{\mathrm{full}}$ is a candidate, restoring the omitted coordinate gives
\[
 d_H(\pi_{-I}\circ\widehat{\bz},\bz)\le e+1.
\]
For any permutation,
$d_H(\pi\circ\widehat{\bz},\bz)=d_H(\widehat{\bz},\pi^{-1}\circ\bz)$.
If the two permutations differ, their inverses differ on at least two
true label names. Each occurs at least $\frac{\nu_{\min}}{2}$ times, so
\[
 d_H(\pi_{-I}^{-1}\circ\bz,\pi_{\mathrm{full}}^{-1}\circ\bz)\ge \nu_{\min}.
\]
The triangle inequality through $\widehat{\bz}$ instead gives
\begin{align*}
 d_H(\pi_{-I}^{-1}\circ\bz,\pi_{\mathrm{full}}^{-1}\circ\bz)
 &\le d_H(\pi_{-I}^{-1}\circ\bz,\widehat{\bz})
       +d_H(\widehat{\bz},\pi_{\mathrm{full}}^{-1}\circ\bz) \le 2e+1.
\end{align*}
When $e<\frac{\nu_{\min}}{8}$ and $\nu_{\min}>4$, one has $2e+1<\nu_{\min}$. Consequently
\begin{equation}
 e<\frac{\nu_{\min}}{8}\quad\Longrightarrow\quad
 \pi_{-I}=\pi_{\mathrm{full}}\quad\text{for every }I.
 \label{low-eq:alignment-stability}
\end{equation}

Map aligned names $1,2$ to bits $1,0$, and every other output to a fixed
bit. When $e<\frac{\nu_{\min}}{8}$, \eqref{low-eq:alignment-stability} gives
$\pi_{-I}=\pi_{\mathrm{full}}$. An incorrect prediction of $B_I$
then implies $\pi_{\mathrm{full}}(\widehat z_I)\ne z_I$.
The constructed oracle test therefore has error at most
\(
 \Prob\{\pi_{\mathrm{full}}(\widehat z_I)\ne z_I\}
       +\Prob\bigl\{e\ge \frac{\nu_{\min}}{8}\bigr\}.\)
Since $\Prob\{I=i\mid\bz,\widehat{\bz},\pi_{\mathrm{full}}\}=\frac{1}{N}$ for every $i\in[N]$, we have
\[
 \Prob\{\pi_{\mathrm{full}}(\widehat z_I)\ne z_I\}
 =\frac{1}{N}\E\left[\sum_{i=1}^N 1\{\pi_{\mathrm{full}}(\widehat z_i)\ne z_i\}\right]
 \le\frac{\E e}{N}.
\]
Markov's inequality gives
$\Prob\bigl\{e\ge\frac{\nu_{\min}}{8}\bigr\}\le\frac{8\E e}{\nu_{\min}}$.
The optimal oracle is no worse than this constructed test, and thus
\[
 \qvalid
 \le n\left(\frac1N+\frac8{\nu_{\min}}\right)
       \E_{\Pivalid}\err(\widehat{\bz},\bz)
 \le \frac{17R_\nu K}{2}
       \E_{\Pivalid}\err(\widehat{\bz},\bz).
\]
The last inequality uses $\frac{n}{N}\le \frac{R_\nu K}{2}$ and $\frac{n}{\nu_{\min}}\le R_\nu K$.
For a randomized estimator, the oracle simulates its independent seed.
\end{proof}

\subsection{Pairwise Distances and the Center Constraint}
\label{low-app:center-prior-proof}

Write $q:=K-2$ and use the orthogonal splitting
$\R^p=\R^d\oplus\R^q$ from Section~\ref{low-sec:centers}.
When $K=2$, omit nuisance vectors and take $d=p$.

\begin{lemma}[Pairwise distances between the centers]\label{low-lem:separation-geometry}
Suppose $d=p-K+2\ge1$ and set $a_\omega:=\min\{\omega,1-\omega\}$.
For the centers in \eqref{low-eq:weighted-centers} with $K>2$,
choose fixed vectors $\bv_3,\ldots,\bv_K\in\R^{K-2}$ with Gram matrix
\[
 \Delta^2\left[\frac12 \bI_{K-2}
       +\left(\frac12-a_\omega^2\right)
                     \bone_{K-2}\bone_{K-2}^{\top}\right].
\]
It is positive definite. Their norms and distances satisfy
$\|\bv_j\|^2=(1-a_\omega^2)\Delta^2$ and
$\|\bv_j-\bv_\ell\|^2=\Delta^2$ for $j\ne\ell$. If
$\Delta\le\|\btheta\|\le(1+2\epsilon)\Delta$, every mixed distance satisfies
\[
 \Delta^2\le
 \|\bmu_k-\bmu_j\|^2
 \le(1+2\epsilon)^2(1+|1-2\omega|)\Delta^2
 \le(1+2\epsilon)^2\frac{2R_\nu}{1+R_\nu}\Delta^2
 \quad(k\in\{1,2\},\,j\ge3).
\]
Under this condition on $\btheta$, all pairwise distances for $K>2$
lie in $[\Delta,L\Delta]$ whenever
\[
 0<\epsilon\le\frac12\left(L\sqrt{\frac{1+R_\nu}{2R_\nu}}-1\right).
\]
The upper bound is positive under \eqref{low-eq:separation-geometry}.
For $K=2$, omit the vectors $\bv_j$. The same conclusion holds for
$0<\epsilon\le\frac{L-1}{2}$. Thus in both cases the permitted upper
bound on $\epsilon$ depends only on the fixed $R_\nu$ and $L$.
\end{lemma}

\begin{lemma}[Relative Gaussian norm bound]\label{low-lem:chi-square}
If $V\sim\chi_d^2$ and $0<t<1$, then
\[
 \Prob\left\{\left|\frac{V}{d}-1\right|>t\right\}\le2e^{-dt^2/8}.
\]
\end{lemma}
\begin{proof}
In \eqref{up-eq:chisquare-input}, take $u:=\frac{dt^2}{8}$.
Then $2\sqrt{du}+2u=dt\bigl(\frac{1}{\sqrt{2}}+\frac{t}{4}\bigr)\le dt$ and
$2\sqrt{du}=\frac{dt}{\sqrt{2}}\le dt$. Adding the two input tails proves the claim.
\end{proof}

\begin{proof}[Proof of Lemma~\ref{low-lem:separation-geometry}]
Put $a_\omega=\min\{\omega,1-\omega\}\le\frac{1}{2}$.
The proposed nuisance Gram matrix is
\[
 \bG:=\Delta^2\left[\frac12\bI_q+
             \left(\frac12-a_\omega^2\right)\bone_q\bone_q^\top\right].
\]
For $q\ge1$ its eigenvalues are $\frac{\Delta^2}{2}$ on the orthogonal
complement of $\bone_q$, and
$\Delta^2\bigl\{\frac{1}{2}+q\bigl(\frac{1}{2}-a_\omega^2\bigr)\bigr\}>0$ in its direction.
Thus the positive square root gives fixed vectors with this Gram matrix.
Its diagonal and off-diagonal entries imply
\(
 \norm{\bv_j}^2=(1-a_\omega^2)\Delta^2,~
 \norm{\bv_j-\bv_\ell}^2=\Delta^2~~(j\ne\ell).\)
For the weighted active centers in \eqref{low-eq:weighted-centers}, the
active distance is $\norm{\btheta}$, and either mixed squared distance is
\(
 b^2\norm{\btheta}^2+(1-a_\omega^2)\Delta^2,
 ~ b\in\{\omega,1-\omega\}.\)

On $\Delta\le\norm{\btheta}\le(1+2\epsilon)\Delta$, this is at least
$\Delta^2$, because $b\ge a_\omega$. Its upper bound is
\begin{align*}
 &(1+2\epsilon)^2\{(1-a_\omega)^2+1-a_\omega^2\}\Delta^2\\
 &\hspace{10mm}=(1+2\epsilon)^2(1+|1-2\omega|)\Delta^2
 \le(1+2\epsilon)^2\frac{2R_\nu}{1+R_\nu}\Delta^2.
\end{align*}
The distances between the fixed centers equal $\Delta$, and
$\|\bmu_1-\bmu_2\|=\|\btheta\|$. For $K>2$, the upper bound on
$\epsilon$ in Lemma~\ref{low-lem:separation-geometry} gives
$(1+2\epsilon)\sqrt{\frac{2R_\nu}{1+R_\nu}}\le L$. This bounds both the
mixed distances and $\|\btheta\|$ by $L\Delta$. For $K=2$, only
$\|\btheta\|$ remains, and $\epsilon\le\frac{L-1}{2}$ gives the same upper
bound. The vectors $\bv_j$ are fixed independently of $\btheta$.
\end{proof}

\noindent{\bf Probability of the center constraint.}
For the  prior in \eqref{low-eq:profile-radial-prior}, let
$\epsilon=N^{-1/8}$ and
$V:=\frac{\norm{\btheta}^2}{\tau^2}\sim\chi_d^2$. The annulus
in \eqref{low-eq:profile-center-event} is described by
\[
 (1+\epsilon)^{-2}\le \frac{V}{d}
 \le\left(\frac{1+2\epsilon}{1+\epsilon}\right)^2.
\]
For $0<\epsilon\le\frac{1}{4}$, we have $(1+\epsilon)^{-2}\le1-\epsilon$ and $\big(\frac{1+2\epsilon}{1+\epsilon}\big)^2\ge1+\epsilon.$ After multiplication by the positive denominators, the two differences
are $\epsilon-\epsilon^2-\epsilon^3\ge0$ and
$\epsilon+\epsilon^2-\epsilon^3\ge0$, respectively.
Since $\epsilon=N^{-1/8}$ tends to zero, Lemma~\ref{low-lem:separation-geometry}
gives \eqref{low-eq:profile-center-event} for all sufficiently large $N$.
Consequently, we have $\bigl\{\bigl|\frac{V}{d}-1\bigr|\le\epsilon\bigr\}\subseteq\Acenter$.
Applying Lemma~\ref{low-lem:chi-square} and using
\eqref{low-eq:profile-dimension-budget} gives
\(
 \Piraw(\Acenter^c)\le2e^{-d\epsilon^2/8}
 \le2e^{-N^{1/4}\rho^2/16}.\)
The annulus has positive probability under this nondegenerate
Gaussian law, so $\Piraw(\Acenter)>0$.

\subsection{Gaussian-Overlap Calculation}
\label{low-app:overlap-proof}

We prove Lemma~\ref{low-lem:overlap} by computing the Gaussian affinity
and the moments of the log likelihood ratio in
\eqref{low-eq:loglr-mean} and \eqref{low-eq:loglr-variance}.
\begin{proof}[Proof of Lemma~\ref{low-lem:overlap}]
Use its notation $A=s_+^2+s_-^2$, $e=\frac{s_+^2-s_-^2}{A}$,
$\bg:=\ba_1-\ba_0$, and $U=\frac{\norm{\bg}^2}{4\sigma^2}$.
Define
\[
 H:=\int\sqrt{f_1f_0},\qquad
 \frac{dQ}{d\bx}:=\frac{\sqrt{f_1f_0}}{H},\qquad
 L(\bx):=\log\frac{f_1(\bx)}{f_0(\bx)}.
\]
The exact identity $\min(f_1,f_0)=\sqrt{f_1f_0}\,e^{-|L|/2}$,
the lower bound $c$ on both prior weights, and Jensen's inequality give
\begin{align}
 \int\min\{\omega f_1,(1-\omega)f_0\}
 &\ge cH\E_Qe^{-|L|/2}\notag\\
 &\ge c\exp\{-(-\log H)-\tfrac12\E_Q|L|\}.
 \label{low-eq:tilted-overlap}
\end{align}
Completing the square in $\sqrt{f_1f_0}$ gives
\[
 Q=N(\bb_Q,v_Q\bI_d),\qquad
 \bb_Q:=\frac{s_-^2\ba_1+s_+^2\ba_0}{A},\qquad
 v_Q:=\frac{2s_+^2s_-^2}{A}.
\]
Integration gives, with $s_+,s_-$ the positive square roots of the variances,
\[
 H=\left(\frac{2s_+s_-}{A}\right)^{d/2}
       e^{-\norm{\bg}^2/(4A)},\qquad
 -\log H=\frac{\norm{\bg}^2}{4A}-\frac d4\log(1-e^2).
\]
For $\bG\sim N(\bzero,\bI_d)$, use $\bx=\bb_Q+\sqrt{v_Q}\bG$,
$\bb_Q-\ba_1=-\frac{s_+^2\bg}{A}$, and $\bb_Q-\ba_0=\frac{s_-^2\bg}{A}$.
Expanding the two Gaussian log densities yields
\[
 L(\bb_Q+\sqrt{v_Q}\bG)
 =-d\operatorname{arctanh}(e)-\frac{e\norm{\bg}^2}{2A}
       +e\norm{\bG}^2+\frac{2\sqrt{v_Q}}{A}\lrangle{\bg}{\bG}.
\]
The linear term is uncorrelated with $\norm{\bG}^2$ by Gaussian symmetry.
Since $\var(\norm{\bG}^2)=2d$, we obtain the exact moments
\begin{align}
 \E_QL&=d\{e-\operatorname{arctanh}(e)\}
                    -\frac{e\norm{\bg}^2}{2A},
                    \label{low-eq:loglr-mean}\\
 \var_Q(L)&=2de^2+\frac{2(1-e^2)\norm{\bg}^2}{A}.
                    \label{low-eq:loglr-variance}
\end{align}
For $|e|\le\frac{1}{2}$,
\[
 -\log(1-e^2)\le\frac43e^2,\qquad
 |\operatorname{arctanh}(e)-e|\le e^2.
\]
The first follows from $-\log(1-x)\le \frac{x}{1-x}$, and the second by
 integrating $\frac{t^2}{1-t^2}$ from $0$ to $|e|$.
Because $A\ge2\sigma^2$, we have \(-\log H\le \frac{U}{2}+\frac{de^2}{3}\), \( \tfrac12|\E_QL|\le \frac{de^2}{2}+\frac{|e|U}{2},\) and \( \tfrac12\sqrt{\var_Q(L)} \le\sqrt{de^2}+\sqrt U.\) 
Finally $\E_Q|L|\le|\E_QL|+\sqrt{\var_Q(L)}$. Adding the three bounds gives
\[
 -\log H+\tfrac12\E_Q|L|
 \le(\tfrac12+|e|)U+de^2+\sqrt U+\sqrt{de^2}.
\]
Substitution into \eqref{low-eq:tilted-overlap} proves the stated overlap
bound for all its hypotheses, including equal variances or coincident means.
\end{proof}

\subsection{Details of the Gaussian Posterior and Second-Moment Calculations}
\label{low-app:gaussian-details}

We use the model \eqref{low-eq:weighted-model} under $\Piraw$ and
the statistics in \eqref{low-eq:weighted-statistics}, with sums over
$j\in[N]\setminus\{i\}$.

\smallskip
\noindent{\bf (a) Gaussian posterior.}
We compute the conditional density of $\btheta$ given
$\mathcal T_i=\sigma((B_j,\bY_j):j\ne i)$.
Conditional on $\btheta$ and the revealed labels $\bB_{-i}$,
the observations $(\bY_j)_{j\ne i}$ are independent, with
\[
 \bY_j\mid\btheta,\bB_{-i}
 \sim N((B_j-\omega)\btheta,\sigma^2\bI_d).
\]
Their joint density, viewed as a function of $\btheta$
after observing $(B_j,\bY_j)_{j\ne i}$, is
\[
 L_i(\btheta)
 :=(2\pi\sigma^2)^{-(N-1)d/2}
 \exp\left(
 -\frac1{2\sigma^2}
 \sum_{j\ne i}\norm{\bY_j-(B_j-\omega)\btheta}^2
 \right).
\]

Under $\Piraw$, $\btheta$ is independent of $\bB_{-i}$,
so observing these labels leaves its prior density
unchanged:
\[
 \pi_0(\btheta)
 :=(2\pi\tau^2)^{-d/2}
 \exp\left\{-\frac{\norm{\btheta}^2}{2\tau^2}\right\}.
\]
Bayes' formula therefore gives
\[
 \pi(\btheta\mid\mathcal T_i)
 =
 \frac{L_i(\btheta)\pi_0(\btheta)}
      {\displaystyle
       \int_{\R^d}L_i(\bu)\pi_0(\bu)\,d\bu}.
\]
The denominator is determined by the observed data
and ensures that the posterior density integrates
to one.

To evaluate this expression, we expand the squared
residuals and use the definitions of $J_i$ and $\bT_i$
in \eqref{low-eq:weighted-statistics}:
\[
\begin{aligned}
 \sum_{j\ne i}\norm{\bY_j-(B_j-\omega)\btheta}^2
 &=
 \sum_{j\ne i}\left[
   \norm{\bY_j}^2
   -2(B_j-\omega)\lrangle{\bY_j}{\btheta}
   +(B_j-\omega)^2\norm{\btheta}^2
 \right]\\
 &=
 \sum_{j\ne i}\norm{\bY_j}^2
 +J_i\norm{\btheta}^2
 -2\lrangle{\bT_i}{\btheta}.
\end{aligned}
\]
The factor
\(
 \exp\big(
 -\frac1{2\sigma^2}\sum_{j\ne i}\norm{\bY_j}^2
 \big)
\)
does not depend on $\btheta$.
It therefore cancels between the numerator and
denominator in Bayes' formula, as do the constants
$(2\pi\sigma^2)^{-(N-1)d/2}$ and
$(2\pi\tau^2)^{-d/2}$.
Combining the remaining terms from the likelihood
and prior gives
\[
 \pi(\btheta\mid\mathcal T_i)
 =
 \frac{
 \exp\left\{
 -\frac12\left[
 \left(\frac{J_i}{\sigma^2}+\frac1{\tau^2}\right)
 \norm{\btheta}^2
 -\frac2{\sigma^2}\lrangle{\bT_i}{\btheta}
 \right]\right\}
 }{
 \displaystyle
 \int_{\R^d}
 \exp\left\{
 -\frac12\left[
 \left(\frac{J_i}{\sigma^2}+\frac1{\tau^2}\right)
 \norm{\bu}^2
 -\frac2{\sigma^2}\lrangle{\bT_i}{\bu}
 \right]\right\}\,d\bu
 }.
\]
With $v_{J_i}$ and $\widehat{\btheta}_i$ from
\eqref{low-eq:weighted-posterior}, completing the square means
\[
 \left(\frac{J_i}{\sigma^2}+\frac1{\tau^2}\right)\|\btheta\|^2
 -\frac2{\sigma^2}\lrangle{\bT_i}{\btheta}
 =\frac{\|\btheta-\widehat{\btheta}_i\|^2-\|\widehat{\btheta}_i\|^2}
       {v_{J_i}}.
\]
The second squared norm is constant with respect to $\btheta$ after
conditioning on $\mathcal T_i$. Therefore, the normalized posterior density is
\[
 \pi(\btheta\mid\mathcal T_i)
 =(2\pi v_{J_i})^{-d/2}
   \exp\left(-\frac{\|\btheta-\widehat{\btheta}_i\|^2}{2v_{J_i}}\right),
\]
which proves \eqref{low-eq:weighted-posterior}.

\smallskip
\noindent{\bf (b) Posterior second moment.}
Expanding around the posterior mean gives
\(
 \|\btheta\|^2=\|\widehat{\btheta}_i\|^2
 +2\lrangle{\widehat{\btheta}_i}{\btheta-\widehat{\btheta}_i}
 +\|\btheta-\widehat{\btheta}_i\|^2.\) By \eqref{low-eq:weighted-posterior},
$\E[\btheta-\widehat{\btheta}_i\mid\mathcal T_i]=\bzero$ and
$\E[\|\btheta-\widehat{\btheta}_i\|^2\mid\mathcal T_i]=d\,v_{J_i}$.
Thus the cross term has conditional mean zero and
\(
 \E[\|\btheta\|^2\mid\mathcal T_i]
 =\|\widehat{\btheta}_i\|^2+d\,v_{J_i}.\) Since $\sigma(\bB_{-i})\subseteq\mathcal T_i$, the tower property gives
\[
 d\tau^2
 =\E\!\left[\E[\|\btheta\|^2\mid\mathcal T_i]\mid \bB_{-i}\right]
 =\E[\|\widehat{\btheta}_i\|^2\mid \bB_{-i}]+d\,v_{J_i}.
\]
The left side uses independence of $\btheta$ and $\bB_{-i}$ under the raw
prior; $v_{J_i}$ depends only on those labels. Finally,
\[
 \tau^2-v_{J_i}
 =\tau^2-\frac{\sigma^2\tau^2}{\sigma^2+\tau^2J_i}
 =\frac{\tau^4J_i}{\sigma^2+\tau^2J_i}.
\]
Rearranging and dividing by $4\sigma^2$ yields
\eqref{low-eq:weighted-energy}, as a conditional expectation identity.

\subsection{Matching the Upper Bound}\label{low-sec:profile-matching}
We verify that Theorem~\ref{thm:upper} applies uniformly over
$\Theta_{\mathrm{sep}}$ under the assumptions of
Remark~\ref{rem:instance}, including
$K=o(\rho^2)$ and $\frac{h}{\nu_{\min}}\to0$.
\begin{proof}[Proof of \eqref{eq:matching-risk}]
Fix $\Ckm\ge1$ and a measurable estimator
$\widehat{\bz}_{\mathrm{SDP}}$ as in Remark~\ref{rem:instance}.
Set $\alpha:=\frac{h}{\nu_{\min}}\to0$ and define
$\bar m_{k\ell}:=\frac{2\nu_k\nu_\ell}{\nu_k+\nu_\ell}$, so
$\bar m_{\min}=\min_{k<\ell}\bar m_{k\ell}$ because $\nu_1\le\nu_2\le\nu_k$ for $k\ge 3$.
Since $(1-\alpha)\nu_k\le n_k(\bz)\le(1+\alpha)\nu_k$, monotonicity and
degree-one homogeneity of the harmonic cluster sizes give, uniformly on
$\Theta_{\mathrm{sep}}$,
\begin{equation}
 (1-\alpha)\bar m_{k\ell}\le m_{k\ell}(\bz)
                         \le(1+\alpha)\bar m_{k\ell}.
 \label{low-eq:harmonic-comparison}
\end{equation}
The function $\frac{D^4}{4\sigma^2\bigl(D^2+\frac{2\sigma^2p}{M}\bigr)}$ is increasing in
$D,M>0$; replacing $M$ by $aM$ for $0<a\le1$ reduces it by at most
a factor $a$. Thus \eqref{low-eq:harmonic-comparison} and the lower
distance constraint imply
\begin{equation}
 \rho_*^2
 \ge\frac{\Delta^4}
 {4\sigma^2\bigl(\Delta^2+\frac{2\sigma^2p}{(1-\alpha)\bar m_{\min}}\bigr)}
 \ge(1-\alpha)\rho^2.
 \label{eq:matching-signals}
\end{equation}
Moreover, $m_{\min}\ge(1-\alpha)\nu_{\min}$,
$\Lambda\le \frac{R_\nu K}{1-\alpha}$, and
$\Delta_{\max}\le L\Delta\le L\Delta_{\min}$.
The condition $\liminf \frac{h^2}{N\rho^2}>\frac{1}{4}$ in
\eqref{low-eq:profile-assumptions} gives a fixed $C$ such that
\[
 \rho^2\le C\frac{h^2}{N}
          \le\frac C2\alpha^2\nu_{\min}=o(\nu_{\min}).
\]
Since $K=o(\rho^2)$, it follows that $K=o(\nu_{\min})$.
Both growth conditions in Theorem~\ref{thm:upper} therefore
hold uniformly over $\Theta_{\mathrm{sep}}$:
\begin{equation}
 \frac{\Lambda}{\rho_*^2}
 \le\frac{R_\nu K}{(1-\alpha)^2\rho^2}\to0,\qquad
 \frac{K}{m_{\min}}\le\frac{K}{(1-\alpha)\nu_{\min}}\to0.
 \label{eq:matching-growth}
\end{equation}
To apply \eqref{up-eq:explicit-risk} uniformly, use
$\tup=\rho_*^2$ from \eqref{up-eq:concentration-level}
and set $T_n:=(1-\alpha)\rho^2$.
By \eqref{eq:matching-signals}, $\tup\ge T_n\to\infty$, and
\eqref{eq:matching-growth} bounds
$\epsproof$ in \eqref{up-eq:spectral-scale} by a sequence
tending to zero uniformly over $\Theta_{\mathrm{sep}}$.
Thus the specialized margin error in
\eqref{up-eq:specialized-margin-error} tends to zero uniformly, and
$\Lambda\le\tup$ holds uniformly for all sufficiently large $n$.
The prefactor bounds in Section~\ref{up-sec:expectation} now
give relative errors of order $\epsproof^{1/4}+\frac{\log \tup}{\tup}$
in the exponent. The second term is bounded by
$\frac{\log T_n}{T_n}$ for all sufficiently large $n$ because
$x\mapsto\frac{\log x}{x}$ is decreasing for $x>e$.
Thus \eqref{up-eq:explicit-risk} is bounded pointwise by
$\exp\bigl(-\frac{(1-o(1))\tup}{2}\bigr)$ with a common $o(1)$ term.
Taking the supremum and using $\tup\ge(1-\alpha)\rho^2$
gives
\[
\begin{aligned}
 \mathcal R^*(\Theta_{\mathrm{sep}})
 &\le
 \sup_{(\bmu,\bz)\in\Theta_{\mathrm{sep}}}
 \E_{\bmu,\bz}\err(\widehat{\bz}_{\mathrm{SDP}},\bz)\\
 &\le
 \exp\left(-\frac{1-o(1)}2(1-\alpha)\rho^2\right)\\
 &=\exp\left(-\frac{1-o(1)}2\rho^2\right).
\end{aligned}
\]
Combining this inequality with
\eqref{low-eq:profile-exponent} proves
\eqref{eq:matching-risk}.
\end{proof}

\section{Proof of Theorem \ref{thm:exact} (Exact Recovery Guarantee)}
\label{up-sec:exact-proof}

For Theorem~\ref{thm:exact}, the concentration level is logarithmic in the
sample size and every classification margin $f_{k\ell,i}$ is positive with high probability.
This is a separate proof under \eqref{up-eq:exact-assumptions}.
We reuse the deterministic certificate and PSD criterion
(Lemmas~\ref{up-lem:certificate} and \ref{up-lem:psd-criterion}),
the conditional Gaussian distribution of the margins for deterministic $\lambda$
(Lemma~\ref{up-lem:margin-law}), the empirical-center deviation inequality
\eqref{up-eq:center-deviation}, the pair-specific residual inequality
\eqref{up-eq:residual-norm}, and the unconditional Gaussian matrix inequality
\eqref{up-eq:matrix-input} in Section~\ref{up-app:gaussian}.
These concentration inequalities do
not require comparable center separations. 

\begin{proof}[Proof under \eqref{up-eq:exact-assumptions}]
\textit{Choice of the dual multiplier.}
For this proof only, define
\begin{equation}
 \begin{gathered}
 S:=\min_{k<\ell}m_{k\ell}\Delta_{k\ell}^2,\qquad
 \varepsilon_{\mathrm{ex}}:=\frac{\Lambda}{\rho_*^2},\qquad
 t_{\mathrm{ex}}:=3\log n,\qquad 
 \lambda:=p\sigma^2+S\varepsilon_{\mathrm{ex}}^{1/4}.
 \end{gathered}
 \label{up-eq:exact-parameters}
\end{equation}
The common scale $S$ satisfies $\frac{S}{m_{k\ell}}\le\Delta_{k\ell}^2$ for every
pair and also controls the spectral terms needed for feasibility.
Both $S$ and $\lambda$ depend only on fixed population parameters;
the scalar $\lambda$ proves existence of a certificate and is not a
tuning parameter supplied to the SDP.

Choose a pair $(a,b)$ attaining $S$. By \eqref{rhokell}, we have
\(
 \frac1{\rho_{ab}^2}
 =\frac{4\sigma^2}{\Delta_{ab}^2}
  +\frac{8\sigma^4p}{m_{ab}\Delta_{ab}^4}.\) 
Since $S=m_{ab}\Delta_{ab}^2$, this gives
\begin{equation}
 \frac{4\sigma^2n}{S}+\frac{8\sigma^4np}{S^2}
 =\frac{n}{m_{ab}\rho_{ab}^2}
 \le\frac{n}{m_{\min}\rho_*^2}
 =\varepsilon_{\mathrm{ex}},
 \label{up-eq:exact-scale-control}
\end{equation}
where we use $m_{ab}\ge m_{\min}$ and $\rho_{ab}\ge\rho_*$.
Both terms on the left of \eqref{up-eq:exact-scale-control} are
nonnegative, so
\[
 \frac{\sigma^2n}{S}\le\frac{\varepsilon_{\mathrm{ex}}}{4},\qquad
 \frac{\sigma^2\sqrt{np}}{S}
 \le\sqrt{\frac{\varepsilon_{\mathrm{ex}}}{8}},\qquad
 \frac{\sigma^4np}{S^2}\le\frac{\varepsilon_{\mathrm{ex}}}{8}.
\]
The theorem assumptions give
$0<\varepsilon_{\mathrm{ex}}\le \frac{c_\beta}{2+\beta}$.
Unlike $\epsproof$ in the partial proof, $\varepsilon_{\mathrm{ex}}$ need
not tend to zero; instead,
a sufficiently small fixed upper bound suffices.
The simple size comparisons $n_{\min}\le m_{\min}\le2n_{\min}$ and $K\le \frac{n}{n_{\min}}\le2\Lambda$ also give
\begin{equation}
 m_{\min}\ge\frac{n}{c_\beta\log n},\qquad
 n_{\min}\ge \frac{m_{\min}}{2},\qquad K\le2\Lambda\le2c_\beta\log n,\qquad
 t_{\mathrm{ex}}=o(n_{\min}).
 \label{up-eq:exact-sizes}
\end{equation}
Thus $m_{\min},n_{\min}\to\infty$ and $K=O(\log n)$.
Choose $\eta_0>0$ sufficiently small that $\eta_0<\frac{1}{12}$ and
\begin{equation}
 (1-3\eta_0)^2(2+\beta)>2+\frac{\beta}{2}.
 \label{up-eq:exact-slack}
\end{equation}
Choose $c_\beta$ so that
$\varepsilon_{\mathrm{ex}}^{1/4}\le\eta_0$ and the spectral comparison below
holds on the full allowed interval of $\varepsilon_{\mathrm{ex}}$.
These choices depend only on $\beta$ and numerical constants.
For sufficiently large $n$, we also have $C_\beta m_{\min}^{-1/2}\le\eta_0$,
with $C_\beta$ enlarged as needed below.

\textit{Probability of a nonpositive margin.}
Use \eqref{up-eq:center-deviation} at $u=t_{\mathrm{ex}}$:
\[
 \left|H_{k\ell}-\Delta_{k\ell}^2-\frac{2\sigma^2p}{m_{k\ell}}\right|
 \le C\left[
 \sigma\Delta_{k\ell}\sqrt{\frac{t_{\mathrm{ex}}}{m_{k\ell}}}
 +\frac{\sigma^2\sqrt{pt_{\mathrm{ex}}}}{m_{k\ell}}
 +\frac{\sigma^2t_{\mathrm{ex}}}{m_{k\ell}}\right].
\]
For each pair, the signal identity and the theorem assumptions give
\(
 \frac1{\rho_{k\ell}^2}
 =\frac{4\sigma^2}{\Delta_{k\ell}^2}
  +\frac{8\sigma^4p}{m_{k\ell}\Delta_{k\ell}^4}\) and \(
 \frac{t_{\mathrm{ex}}}{\rho_{k\ell}^2}\le\frac3{2+\beta}.\)
After division by $\Delta_{k\ell}^2$, the three terms in the deviation
bound are therefore at most constant multiples of
\(
 \sqrt{\frac{t_{\mathrm{ex}}}{4m_{k\ell}\rho_{k\ell}^2}},~
 \sqrt{\frac{t_{\mathrm{ex}}}{8m_{k\ell}\rho_{k\ell}^2}},~
 \frac{t_{\mathrm{ex}}}{4m_{k\ell}\rho_{k\ell}^2}.
\)
Since $m_{k\ell}\ge m_{\min}$, these are uniformly $O_\beta(m_{\min}^{-1/2})$.
By a union bound, \eqref{up-eq:center-deviation} holds
simultaneously for every pair at $u=t_{\mathrm{ex}}$ with failure
probability at most $CK^2n^{-3}$. This event is $\Fmean$-measurable
because it depends only on the empirical cluster means. On this event,
\[
 H_{k\ell}
 =\Delta_{k\ell}^2+\frac{2\sigma^2p}{m_{k\ell}}
       +O_\beta(m_{\min}^{-1/2}\Delta_{k\ell}^2).
\]
Substitute \eqref{up-eq:exact-parameters} into
$g_{k\ell}=\frac{H_{k\ell}}{2}-\frac{\lambda}{m_{k\ell}}$ from
\eqref{up-eq:normalized-margin}. The terms
$\frac{\sigma^2p}{m_{k\ell}}$ and $\frac{p\sigma^2}{m_{k\ell}}$ cancel, yielding
\begin{align}
 g_{k\ell}
 &=\frac{\Delta_{k\ell}^2}{2}
   -\frac{S}{m_{k\ell}}\varepsilon_{\mathrm{ex}}^{1/4}
   +O_\beta(m_{\min}^{-1/2}\Delta_{k\ell}^2)\ge\left(\frac12-\varepsilon_{\mathrm{ex}}^{1/4}
                    -C_\beta m_{\min}^{-1/2}\right)\Delta_{k\ell}^2.
 \label{up-eq:exact-mean}
\end{align}
The last step uses $S\le m_{k\ell}\Delta_{k\ell}^2$.
For sufficiently large $n$, the expansion of $H_{k\ell}$ gives
$H_{k\ell}\ge\frac{\Delta_{k\ell}^2}{2}>0$, and \eqref{up-eq:exact-mean}
gives $g_{k\ell}\ge\bigl(\frac{1}{2}-2\eta_0\bigr)\Delta_{k\ell}^2>0$.
Also, $n_{\min}\ge2$ by \eqref{up-eq:exact-sizes} for sufficiently large $n$.
The perturbation of $H_{k\ell}$ is $O_\beta(m_{\min}^{-1/2})$ relative to
$\Delta_{k\ell}^2+\frac{2\sigma^2p}{m_{k\ell}}$. Using
$v_{k\ell}^2=\sigma^2H_{k\ell}\bigl(1-\frac{1}{n_k}\bigr)$,
$x_{k\ell}=\frac{g_{k\ell}}{v_{k\ell}}$, and $1-\frac{1}{n_k}\le1$ in the denominator
gives
\begin{equation}
 \begin{aligned}
 x_{k\ell}
 &\ge(1-2\varepsilon_{\mathrm{ex}}^{1/4}-C_\beta m_{\min}^{-1/2})\rho_{k\ell}\ge(1-2\varepsilon_{\mathrm{ex}}^{1/4}-C_\beta m_{\min}^{-1/2})\rho_*.
 \end{aligned}
 \label{up-eq:exact-x}
\end{equation}
Take $n$ sufficiently large that $C_\beta m_{\min}^{-1/2}\le\eta_0$
in \eqref{up-eq:exact-x}. It follows from
\eqref{up-eq:exact-slack} and \eqref{up-eq:exact-assumptions} that
$x_{\min}\ge(1-3\eta_0)\rho_*\ge\sqrt{\bigl(2+\frac{\beta}{2}\bigr)\log n}>0$.
In particular, $x_{\min}^2\ge\bigl(2+\frac{\beta}{2}\bigr)\log n$.

For empirical cluster means satisfying the simultaneous
center-deviation condition at $u=t_{\mathrm{ex}}$, apply
Lemma~\ref{up-lem:margin-law} conditional on $\Fmean$ with the
deterministic $\lambda$ in \eqref{up-eq:exact-parameters}.
A union bound gives
\begin{align*}
 \Prob\{\exists k\ne\ell,\ i\in G_k:f_{k\ell,i}\le0\mid\Fmean\}
 &\le n(K-1)\Phibar(x_{\min})\le K n^{-\beta/4}=o(1).
\end{align*}
When $f_{k\ell,i}>0$ for all $k\ne\ell$ and $i\in G_k$, the
correction in \eqref{up-eq:repair-budget} vanishes and
\begin{equation}
 \begin{gathered}
 \bh_k=\bzero,\qquad \budget=0,\qquad \bq_{k\ell}=n_\ell \boldf_{k\ell}, \qquad 
 t_{k\ell}=n_kn_\ell g_{k\ell}>0,\qquad \bB_{kk}=\bzero.
 \end{gathered}
 \label{up-eq:exact-no-repair}
\end{equation}

\textit{Positive semidefiniteness of $\bW$.}
On the $\Fmean$-measurable event that \eqref{up-eq:center-deviation}
holds for every pair at $u=t_{\mathrm{ex}}$, apply
\eqref{up-eq:residual-norm} conditional on $\Fmean$ at the same level.
A conditional union bound over ordered pairs gives failure probability
at most $CK^2n^{-3}$. Separately, \eqref{up-eq:matrix-input} at
$u=t_{\mathrm{ex}}$ gives the following bound with unconditional
failure probability at most $n^{-3}$:
\[
 \norm{\bE}_{\op}\le\sigma(\sqrt p+\sqrt n+\sqrt{2t_{\mathrm{ex}}}).
\]
Intersect the simultaneous center-deviation condition at
$u=t_{\mathrm{ex}}$ with the condition that all margins are positive
and with the residual and operator-norm bounds at that level.
The tower property integrates the two conditional failure bounds over
the center-deviation event, and a union bound includes the center and
operator-norm failures. 
On this intersection, \eqref{up-eq:residual-norm},
$t_{\mathrm{ex}}=o(n_{\min})$ from \eqref{up-eq:exact-sizes},
and \eqref{up-eq:exact-no-repair} give the first bound below.
Equations \eqref{up-eq:exact-mean} and \eqref{up-eq:exact-no-repair}
give the second:
\(
 \norm{\bP_k\bq_{k\ell}}
 \le Cn_\ell\sigma\sqrt{n_kH_{k\ell}},~
 t_{k\ell}\ge c n_kn_\ell\Delta_{k\ell}^2.\)
The definition \eqref{up-eq:interaction-matrix} then yields
\begin{align*}
 M_{k\ell}
 &=\frac{\norm{\bP_k\bq_{k\ell}}\norm{\bP_\ell \bq_{\ell k}}}{t_{k\ell}}\le C\sigma^2\sqrt{n_kn_\ell}
          \frac{H_{k\ell}}{\Delta_{k\ell}^2}\\
 &\le C\sigma^2\sqrt{n_kn_\ell}
       \left(1+\frac{\sigma^2p}{m_{k\ell}\Delta_{k\ell}^2}\right)\le C\sigma^2\sqrt{n_kn_\ell}
       \left(1+\frac{\sigma^2p}{S}\right).
\end{align*}
For any real vector $\bz$, symmetry and entrywise nonnegativity give
\[
 \begin{aligned}
 |\bz^\top \bM\bz|
 &\le C\sigma^2\left(1+\frac{\sigma^2p}{S}\right)
       \left(\sum_k\sqrt{n_k}|z_k|\right)^2\le C\sigma^2n\left(1+\frac{\sigma^2p}{S}\right)\norm{\bz}^2.
 \end{aligned}
\]
Thus, by \eqref{up-eq:exact-scale-control},
\[
 \norm{\bM}_{\op}
 \le C\sigma^2n\left(1+\frac{\sigma^2p}{S}\right)
 \le CS\varepsilon_{\mathrm{ex}}.
\]

Since $t_{\mathrm{ex}}=o(n)$, the Gaussian matrix bound also yields
\[
 \norm{\bE}_{\op}^2-p\sigma^2
 \le C\sigma^2(n+\sqrt{np})
 \le CS(\varepsilon_{\mathrm{ex}}+\sqrt{\varepsilon_{\mathrm{ex}}}),
\]
where the last inequality again uses \eqref{up-eq:exact-scale-control}.
Consequently,
\[
 \norm{\bE}_{\op}^2+\norm{\bM}_{\op}
 \le p\sigma^2+CS
             (\varepsilon_{\mathrm{ex}}+\sqrt{\varepsilon_{\mathrm{ex}}}).
\]
Reduce $c_\beta$ further so that
$C(\varepsilon+\sqrt\varepsilon)<\varepsilon^{1/4}$
for every $0<\varepsilon\le \frac{c_\beta}{2+\beta}$.
This is possible since the ratio tends to zero as $\varepsilon\downarrow0$.
It follows that
\(
 \norm{\bE}_{\op}^2+\norm{\bM}_{\op}
 <p\sigma^2+S\varepsilon_{\mathrm{ex}}^{1/4}=\lambda,\)
so Lemma~\ref{up-lem:psd-criterion} proves $\bW\succeq\bzero$.

\textit{Every optimizer equals $\Zstar$.}
On the same intersection, Lemma~\ref{up-lem:certificate} gives
$\lrangle{\bB}{\Zhat}=0$ for every optimizer.
Every cross-block entry of $\bB$ is strictly positive by
\eqref{up-eq:rank-one-block} and \eqref{up-eq:exact-no-repair}.
Since $\Zhat\ge\bzero$, all its cross-block entries must be zero.
Each remaining diagonal block is symmetric, PSD, and row-stochastic. It has
eigenvalue one and hence trace at least one. The $K$ block traces sum to $K$,
so each block has trace exactly one and all remaining eigenvalues zero.
Its unit eigenvector for eigenvalue one is $\frac{\be_k}{\sqrt{n_k}}$, and the block is
$\frac{\be_k\be_k^\top}{n_k}$. Thus $\Zhat=\Zstar$ for every optimizer.
The total exceptional probability is at most
\[
 CK^2n^{-3}+K n^{-\beta/4}=o(1),
\]
using $K=O(\log n)$ from \eqref{up-eq:exact-sizes}.
\end{proof}

\begin{proof}[Separation formulation of Theorem~\ref{thm:exact}]
For a fixed pair and $x>0$, define
\[
 F_{k\ell}(x):=\frac{x^2}{4\sigma^2\bigl(x+\frac{2\sigma^2p}{m_{k\ell}}\bigr)}.
\]
The positive solution of $F_{k\ell}(x)=2\log n$ is
$x=\Delta_{\mathrm{harm},k\ell}^{\,2}$ in
\eqref{up-eq:pairwise-harmonic-cutoff}. For $c\ge1$,
\[
 c\le\frac{F_{k\ell}(cx)}{F_{k\ell}(x)}
 =c^2\frac{x+\frac{2\sigma^2p}{m_{k\ell}}}{cx+\frac{2\sigma^2p}{m_{k\ell}}}\le c^2.
\]
Monotonicity and \eqref{up-eq:pairwise-exact-separation} therefore give,
for every pair,
\[
 \rho_{k\ell}^2=F_{k\ell}(\Delta_{k\ell}^2)
 \ge(1+\alpha)F_{k\ell}(\Delta_{\mathrm{harm},k\ell}^{\,2})
 =(2+2\alpha)\log n.
\]
Taking the minimum over pairs gives the signal condition in
\eqref{up-eq:exact-assumptions} with $\beta=2\alpha$.
Apply the first part of Theorem~\ref{thm:exact}, choosing
$c_\alpha$ no larger than $c_{2\alpha}$.
\end{proof}

\clearpage

\end{document}

%% file: preamble.tex
\usepackage{amssymb,amsmath,amsfonts,latexsym}
\usepackage{amsmath,graphicx,bm,xcolor,url}
\usepackage[caption=false]{subfig} 
\usepackage{array}
\usepackage{booktabs,tabularx}
\usepackage{verbatim}
\usepackage{bm}
\usepackage{verbatim}
\usepackage{textcomp}
\usepackage{mathrsfs}
\usepackage{relsize}
\usepackage{subfig}
 \usepackage{amsthm}

\catcode`~=11 \def\UrlSpecials{\do\~{\kern -.15em\lower .7ex\hbox{~}\kern .04em}} \catcode`~=13 

\allowdisplaybreaks[3]

\newcommand{\norm}[1]{\left\Vert#1\right\Vert}

\newcommand{\ba}{\mathbf{a}}
\newcommand{\bA}{\mathbf{A}}
\newcommand{\bb}{\mathbf{b}}
\newcommand{\bB}{\mathbf{B}}
\newcommand{\bc}{\mathbf{c}}
\newcommand{\bC}{\mathbf{C}}
\newcommand{\bd}{\mathbf{d}}

\newcommand{\be}{\mathbf{e}}
\newcommand{\bE}{\mathbf{E}}
\newcommand{\boldf}{\mathbf{f}}

\newcommand{\bg}{\mathbf{g}}
\newcommand{\bG}{\mathbf{G}}
\newcommand{\bh}{\mathbf{h}}

\newcommand{\bI}{\mathbf{I}}

\newcommand{\bM}{\mathbf{M}}

\newcommand{\bP}{\mathbf{P}}
\newcommand{\bq}{\mathbf{q}}

\newcommand{\br}{\mathbf{r}}

\newcommand{\bT}{\mathbf{T}}
\newcommand{\bu}{\mathbf{u}}
\newcommand{\bU}{\mathbf{U}}
\newcommand{\bv}{\mathbf{v}}

\newcommand{\bw}{\mathbf{w}}
\newcommand{\bW}{\mathbf{W}}
\newcommand{\bx}{\mathbf{x}}
\newcommand{\bX}{\mathbf{X}}

\newcommand{\bY}{\mathbf{Y}}
\newcommand{\bz}{\mathbf{z}}
\newcommand{\bZ}{\mathbf{Z}}

\newcommand{\balpha}{\bm{\alpha}}

\newcommand{\btheta}{\bm{\theta}}

\newcommand{\bvarepsilon}{\bm{\varepsilon}}

\newcommand{\bmeta}{\bm{\eta}}
\newcommand{\bmu}{\bm{\mu}}
\newcommand{\bnu}{\bm{\nu}}

\newcommand{\bxi}{\bm{\xi}}

\newcommand{\bLambda}{\bm{\Lambda}}

\newcommand{\lrangle}[2]{\langle{#1},{#2}\rangle}

\DeclareMathOperator*{\argmax}{arg\,max}
\DeclareMathOperator*{\argmin}{arg\,min}

\DeclareMathOperator{\tr}{tr}

\DeclareMathOperator{\var}{\mathsf{Var}}

\newcommand{\bzero}{\mathbf{0}}
\newcommand{\bone}{\mathbf{1}}

\newtheorem{theorem}{Theorem} 
\newtheorem{lemma}{Lemma}
\newtheorem{proposition}{Proposition}

\newtheorem{corollary}{Corollary}

\newtheorem{remark}{Remark}

\newcommand{\qednew}{\nobreak \ifvmode \relax \else
      \ifdim\lastskip<1.5em \hskip-\lastskip
      \hskip1.5em plus0em minus0.5em \fi \nobreak
      \vrule height0.75em width0.5em depth0.25em\fi}

\newcommand{\R}{\mathbb R}
\newcommand{\E}{\mathbb E}
\newcommand{\Prob}{\mathbb P}
\newcommand{\err}{\operatorname{err}}
\newcommand{\Phibar}{\overline\Phi}
\newcommand{\Ckm}{C_{\mathrm{km}}}
\newcommand{\Zhat}{\widehat{\bZ}}
\newcommand{\Zstar}{\bZ^\star}

\newcommand{\op}{\mathrm{op}}
\newcommand{\Coff}{C_{\mathrm{off}}}
\newcommand{\Nbad}{N_{\mathrm{bad}}}
\newcommand{\budget}{\mathcal R_{\mathrm{rep}}}
\newcommand{\Fmean}{\mathcal F_{\mu}}
\newcommand{\Emean}{\mathcal E_{\mu}}
\newcommand{\Egood}{\mathcal E}
\newcommand{\epsproof}{\epsilon_{\mathrm{up}}}
\newcommand{\xlower}{x_-}
\newcommand{\tup}{t_{\mathrm{up}}}

\newcommand{\Asize}{\mathcal A_{\mathrm{size}}}
\newcommand{\Acenter}{\mathcal A_{\mathrm{center}}}
\newcommand{\Avalid}{\mathcal A_{\mathrm{valid}}}
\newcommand{\Piraw}{\Pi_{\mathrm{raw}}}
\newcommand{\Pivalid}{\Pi_{\mathrm{valid}}}
\newcommand{\qraw}{q_{\mathrm{raw}}}
\newcommand{\qvalid}{q_{\mathrm{valid}}}

%% file: main.bbl
\begin{thebibliography}{24}
\providecommand{\natexlab}[1]{#1}
\providecommand{\url}[1]{\texttt{#1}}
\expandafter\ifx\csname urlstyle\endcsname\relax
  \providecommand{\doi}[1]{doi: #1}\else
  \providecommand{\doi}{doi: \begingroup \urlstyle{rm}\Url}\fi

\bibitem[Abbe et~al.(2022)Abbe, Fan, and Wang]{abbe2022lp}
Emmanuel Abbe, Jianqing Fan, and Kaizheng Wang.
\newblock An lp theory of pca and spectral clustering.
\newblock \emph{The Annals of Statistics}, 50\penalty0 (4):\penalty0
  2359--2385, 2022.
\newblock arXiv:2006.14062.

\bibitem[Ahmadian et~al.(2020)Ahmadian, Norouzi-Fard, Svensson, and
  Ward]{ahmadian2020better}
Sara Ahmadian, Ashkan Norouzi-Fard, Ola Svensson, and Justin Ward.
\newblock Better guarantees for {$k$}-means and euclidean {$k$}-median by
  primal-dual algorithms.
\newblock \emph{SIAM Journal on Computing}, 49\penalty0 (4):\penalty0
  FOCS17--97--FOCS17--156, 2020.
\newblock \doi{10.1137/18M1171321}.
\newblock arXiv:1612.07925.

\bibitem[Bandeira(2018)]{bandeira2018random}
Afonso~S. Bandeira.
\newblock Random laplacian matrices and convex relaxations.
\newblock \emph{Foundations of Computational Mathematics}, 18\penalty0
  (2):\penalty0 345--379, 2018.

\bibitem[Bing et~al.(2026)Bing, Kong, and Li]{bing2026convergence}
Xin Bing, Dehan Kong, and Bingqing Li.
\newblock Convergence and optimality of the {EM} algorithm under
  multi-component gaussian mixture models.
\newblock \emph{Biometrika}, 113\penalty0 (3):\penalty0 asag047, 2026.
\newblock \doi{10.1093/biomet/asag047}.

\bibitem[Chen and Yang(2021)]{chen2021cutoff}
Xiaohui Chen and Yun Yang.
\newblock Cutoff for exact recovery of gaussian mixture models.
\newblock \emph{IEEE Transactions on Information Theory}, 67\penalty0
  (6):\penalty0 4223--4238, 2021.
\newblock arXiv:2001.01194.

\bibitem[Chen and Zhang(2024)]{chen2024achieving}
Xin Chen and Anderson~Ye Zhang.
\newblock Achieving optimal clustering in gaussian mixture models with
  anisotropic covariance structures.
\newblock \emph{Advances in Neural Information Processing Systems},
  37:\penalty0 113698--113741, 2024.
\newblock arXiv:2101.05402.

\bibitem[Davis et~al.(2025)Davis, D{\'{i}}az, and Wang]{davis2025clustering}
Damek Davis, Mateo D{\'{i}}az, and Kaizheng Wang.
\newblock Clustering a mixture of gaussians with unknown covariance.
\newblock \emph{Bernoulli}, 31\penalty0 (3):\penalty0 2105--2126, 2025.
\newblock \doi{10.3150/24-BEJ1798}.

\bibitem[Even et~al.(2024)Even, Giraud, and Verzelen]{even2024computation}
Bertrand Even, Christophe Giraud, and Nicolas Verzelen.
\newblock Computation-information gap in high-dimensional clustering.
\newblock In \emph{Proceedings of Thirty Seventh Conference on Learning
  Theory}, volume 247 of \emph{Proceedings of Machine Learning Research}, pages
  1646--1712. PMLR, 2024.

\bibitem[Even et~al.(2025)Even, Giraud, and Verzelen]{even2025computational}
Bertrand Even, Christophe Giraud, and Nicolas Verzelen.
\newblock Computational lower bounds in latent models: clustering,
  sparse-clustering, biclustering, 2025.
\newblock arXiv preprint arXiv:2506.13647.

\bibitem[Fei and Chen(2018)]{fei2018hidden}
Yingjie Fei and Yudong Chen.
\newblock Hidden integrality of sdp relaxations for sub-gaussian mixture
  models.
\newblock In \emph{Conference On Learning Theory}, pages 1931--1965. PMLR,
  2018.

\bibitem[Fei and Chen(2020)]{fei2020achieving}
Yingjie Fei and Yudong Chen.
\newblock Achieving the {Bayes} error rate in synchronization and block models
  by {SDP}, robustly.
\newblock \emph{IEEE Transactions on Information Theory}, 66\penalty0
  (6):\penalty0 3929--3953, 2020.

\bibitem[Gao and Zhang(2022)]{gao2022iterative}
Chao Gao and Anderson~Y Zhang.
\newblock Iterative algorithm for discrete structure recovery.
\newblock \emph{The Annals of Statistics}, 50\penalty0 (2):\penalty0
  1066--1094, 2022.

\bibitem[Giraud and Verzelen(2019)]{giraud2019partial}
Christophe Giraud and Nicolas Verzelen.
\newblock Partial recovery bounds for clustering with the relaxed $ k $-means.
\newblock \emph{Mathematical Statistics and Learning}, 1\penalty0 (3):\penalty0
  317--374, 2019.

\bibitem[Hajek et~al.(2016{\natexlab{a}})Hajek, Wu, and Xu]{hajek2016exact}
Bruce Hajek, Yihong Wu, and Jiaming Xu.
\newblock Achieving exact cluster recovery threshold via semidefinite
  programming.
\newblock \emph{IEEE Transactions on Information Theory}, 62\penalty0
  (5):\penalty0 2788--2797, 2016{\natexlab{a}}.

\bibitem[Hajek et~al.(2016{\natexlab{b}})Hajek, Wu, and
  Xu]{hajek2016extensions}
Bruce Hajek, Yihong Wu, and Jiaming Xu.
\newblock Achieving exact cluster recovery threshold via semidefinite
  programming: Extensions.
\newblock \emph{IEEE Transactions on Information Theory}, 62\penalty0
  (10):\penalty0 5918--5937, 2016{\natexlab{b}}.

\bibitem[Huang and Gu(2025)]{huang2025minimax}
Chengzhu Huang and Yuqi Gu.
\newblock Covariance projected spectral clustering for high-dimensional
  anisotropic mixtures: Practical algorithm and optimal rates.
\newblock \emph{arXiv preprint arXiv:2502.02580v4}, 2025.

\bibitem[L{\"o}ffler et~al.(2021)L{\"o}ffler, Zhang, and
  Zhou]{loffler2021optimality}
Matthias L{\"o}ffler, Anderson~Y Zhang, and Harrison~H Zhou.
\newblock Optimality of spectral clustering in the gaussian mixture model.
\newblock \emph{The Annals of Statistics}, 49\penalty0 (5):\penalty0
  2506--2530, 2021.
\newblock arXiv:1911.00538.

\bibitem[Lu and Zhou(2016)]{lu2016statistical}
Yu~Lu and Harrison~H Zhou.
\newblock Statistical and computational guarantees of lloyd's algorithm and its
  variants.
\newblock \emph{arXiv preprint arXiv:1612.02099}, 2016.

\bibitem[Ndaoud(2022)]{ndaoud2022sharp}
Mohamed Ndaoud.
\newblock Sharp optimal recovery in the two component gaussian mixture model.
\newblock \emph{The Annals of Statistics}, 50\penalty0 (4):\penalty0
  2096--2126, 2022.
\newblock arXiv:1812.08078.

\bibitem[Peng and Wei(2007)]{peng2007approximating}
Jiming Peng and Yu~Wei.
\newblock Approximating k-means-type clustering via semidefinite programming.
\newblock \emph{SIAM Journal on Optimization}, 18\penalty0 (1):\penalty0
  186--205, 2007.

\bibitem[Wainwright(2009)]{wainwright2009sharp}
Martin~J. Wainwright.
\newblock Sharp thresholds for high-dimensional and noisy sparsity recovery
  using $\ell_1$-constrained quadratic programming ({Lasso}).
\newblock \emph{IEEE Transactions on Information Theory}, 55\penalty0
  (5):\penalty0 2183--2202, 2009.

\bibitem[Zhang and Zhou(2024)]{zhang2024leave}
Anderson~Y Zhang and Harrison~Y Zhou.
\newblock Leave-one-out singular subspace perturbation analysis for spectral
  clustering.
\newblock \emph{The Annals of Statistics}, 52\penalty0 (5):\penalty0
  2004--2033, 2024.

\bibitem[Zhou(2026)]{zhou2026semidefinite}
Shuheng Zhou.
\newblock Semidefinite programming relaxations and debiasing for {MAXCUT}-based
  clustering.
\newblock \emph{Journal of Machine Learning Research}, 27\penalty0
  (239):\penalty0 1--61, 2026.

\bibitem[Zhuang et~al.(2023)Zhuang, Chen, and Yang]{zhuang2023likelihood}
Yubo Zhuang, Xiaohui Chen, and Yun Yang.
\newblock Likelihood adjusted semidefinite programs for clustering
  heterogeneous data.
\newblock In \emph{Proceedings of the 40th International Conference on Machine
  Learning}, volume 202 of \emph{Proceedings of Machine Learning Research},
  pages 43326--43346. PMLR, 2023.

\end{thebibliography}

\begin{thebibliography}{3}
\providecommand{\natexlab}[1]{#1}
\providecommand{\url}[1]{\texttt{#1}}
\expandafter\ifx\csname urlstyle\endcsname\relax
  \providecommand{\doi}[1]{doi: #1}\else
  \providecommand{\doi}{doi: \begingroup \urlstyle{rm}\Url}\fi

\bibitem[Chen and Yang(2021)]{supp-chen2021cutoff}
Xiaohui Chen and Yun Yang.
\newblock Cutoff for exact recovery of gaussian mixture models.
\newblock \emph{IEEE Transactions on Information Theory}, 67\penalty0
  (6):\penalty0 4223--4238, 2021.
\newblock arXiv:2001.01194.

\bibitem[Gao et~al.(2018)Gao, Ma, Zhang, and Zhou]{gao2018community}
Chao Gao, Zongming Ma, Anderson~Y. Zhang, and Harrison~H. Zhou.
\newblock Community detection in degree-corrected block models.
\newblock \emph{Annals of Statistics}, 46\penalty0 (5):\penalty0 2153--2185,
  2018.
\newblock \doi{10.1214/17-AOS1615}.

\bibitem[Vershynin(2012)]{vershynin_2012}
Roman Vershynin.
\newblock \emph{Introduction to the non-asymptotic analysis of random
  matrices}, page 210–268.
\newblock Cambridge University Press, 2012.

\end{thebibliography}
